\documentclass[11pt,a4paper]{article}

\usepackage{geometry} 
\usepackage{amsmath,amsfonts,amsthm,amssymb, mathtools, mathrsfs} 
\usepackage[dvipsnames]{color, xcolor}  
\usepackage{enumitem} 
\usepackage{graphicx, float, subfig, overpic} 
\usepackage{titlesec} 
\usepackage[none]{hyphenat} 
\usepackage[font=small,labelfont=bf,tableposition=top]{caption}
\usepackage{todonotes, comment} 
\usepackage{ulem}
\renewcommand{\emph}[1]{\textit{#1}}

\usepackage{hyperref} 
\hypersetup{
	colorlinks=true,
	linkcolor=blue,
	citecolor=blue,
}
\mathtoolsset{showonlyrefs}

\newtheorem{lemma}{Lemma}[section]
\newtheorem{corollary}[lemma]{Corollary}
\newtheorem{definition}[lemma]{Definition}
\newtheorem{remark}[lemma]{Remark}

\newtheorem{proposition}[lemma]{Proposition}
\newtheorem{theorem}[lemma]{Theorem}

\numberwithin{equation}{section}

\def\nut{\tilde\nu}
\def\sigmat{\tilde\sigma}

\def\phi{\varphi}

\def\R{\mathbb R}
\def\RR{\mathbb R}

\def\CC{\mathbb C}

\def\T{\mathbb T}

\def\Z{\mathbb Z}

\def\ZZ{\mathbb Z}

\def\NN{\mathbb N}

\def\LL{\mathcal L}

\def\CCC{\mathcal C}
\def\cU{\mathcal U}
\def\cI{\mathcal I}
\def\cS{\mathcal S}

\def\cD{\mathcal D}

\def\UU{\mathcal U}

\def\cF{\mathcal F}

\def\VV{\mathcal V}

\def\II{\mathcal I}
\def\cM{\mathcal M}

\def\RRR{\mathcal R}

\def\TT{\mathbb T}

\def\cT{\mathcal T}

\def\KK{\mathcal K}

\def\cH{\mathcal H}
\def\cV{\mathcal V}
\def\cK{\mathcal K}

\def\cB{\mathcal B}

\def\cG{\mathcal G}
\def\HH{\mathcal H}
\def\~{\tilde}

\def\de{\delta}

\def\la{\lambda}

\def\La{\Lambda}

\def\wt{\widetilde}

\def\wh{\widehat}

\def\pa{\partial}
\def\Id{\mathrm{Id}}

\def\OPS{\textrm{OPS}}

\def\cZ{\mathcal{Z}}
\def\cR{\mathcal{R}}

\def\cU{\mathcal{U}}
\newcommand{\bral}{[\![}
\newcommand{\brar}{]\!]}
\def\para{\cP}

\newcommand{\C}{\mathbb{C}}
\newcommand{\N}{\mathbb{N}}

\def\cF{\mathcal{F}}
\def\tk{{\tt k}}
\def\im{{\rm i}}

\def\bu{{\bf u}}
\def\OPS{{\rm OPS}}
\def\Id{{\rm Id}}
\def\RRR{{\cal R}}
\def\cC{\mathcal{C}}
\def\cB{\mathcal{B}}
\def\bm{{\bf m }}
\def\bx{{\bf x }}
\def\bj{{ j }}
\def\tR{{\tt R }}
\def\tN{{\mathtt N }}

\def\cS{\mathcal{S}}
\def\cO{\mathcal{O}}
\def\cV{\mathcal{V}}
\def\cT{\mathcal{T}}
\def\cP{\mathcal{P}}
\def\cR{\mathcal{R}}
\def\cZ{\mathcal{Z}}
\def\cU{\mathcal{U}}
\def\HS{HS^s}

\def\fl{\cF\ell}

\def\umkd{\cU^{(\bm,\beta)}}

\renewcommand{\Re}{\mathrm{Re\, }}
\renewcommand{\Im}{\mathrm{Im\,}}

\newcommand{\high}{{\rm H}}
\newcommand{\low}{{\rm L}}

\title{Growth of Sobolev norm for NLS with a multiplicative potential}
\author{Dario Bambusi\footnote{Dipartimento di Matematica ``Federigo Enriques'', Universit\`a degli Studi di Milano, Via Saldini 50, 20133
Milano, Italy 
 \textit{Email: } \texttt{dario.bambusi@unimi.it}}, Marcel Guardia\footnote{Departament de Matemàtiques i Informàtica, Universitat de Barcelona, Gran Via, 585, 08007 Barcelona, Spain \& Centre de Recerca Matemàtica, Edifici C, Campus Bellaterra, 08193 Bellaterra, Spain  \textit{Email: } \texttt{guardia@ub.edu}}, Beatrice Langella\footnote{ Università di Pisa, Dipartimento di Matematica, Largo Bruno Pontecorvo 5, 56127 Pisa, Italy \textit{Email: } \texttt{beatrice.langella@unipi.it}}}

\begin{document}

\maketitle
\begin{abstract}
	We consider the cubic nonlinear Schrödinger equation  with a smooth multiplicative potential on the 2-dimensional  torus. We construct solutions which undergo growth of Sobolev norms. More concretely, on the one hand,  for every $s>0$, $s\neq 1$ and any smooth potential, we construct solutions whose $H^s$ Sobolev norms grow by any prescribed factor. On the other hand, for $s\in (0,1)$, we construct solutions whose Sobolev norms go from arbitrarily small to arbitrarily large. We also provide estimates for the time needed to undergo the norm explosion. 
\end{abstract}
\tableofcontents
\section{Introduction}
 
We consider the nonlinear Schr\"odinger equation with a multiplicative potential
\begin{equation}\label{def:NLSwithPotential}
\im \pa_t \psi=	-\Delta \psi+V(x)\psi+|\psi|^2\psi,\qquad x\in\T^2,
\end{equation}
where $V:\T^2\to \R$ is $\CCC^\infty$.
The purpose of this paper is to construct solutions of this equation which  transfer  energy between characteristically different scales, what is usually called  the energy cascade phenomenon. We construct both  solutions whose energy moves from very high frequencies towards low frequencies
(backward or inverse cascade), as well as ones that exhibit cascade in
the opposite direction (forward or direct cascade).

{We remark that, although results of this kind are known for NLS
  without potential, with a convolution potential and on some
  irrational tori, essentially nothing is known on the dynamics of the
  equation \eqref{def:NLSwithPotential}, which is well known to be the
  physically relevant
  equation which describes the dynamics of a Bose Einstein condensate
  subject to the potential $V$. 

Before giving a precise statement, we recall that the cascade phenomenon has attracted a lot of attention in the past
decades and is actually
considered one of the fundamental problems in Hamiltonian PDEs for the
XXI century \cite{Bourgain00b}. This transfer of energy is usually
measured by the growth of $H^s$ Sobolev norms defined as usual, by
\[
\|\psi(t)\|_{H^s}=\left(\sum_{n\in\ZZ^2} \langle n\rangle^{2s}|\psi_n(t)|^2\right)^{1/2},\qquad \langle n\rangle= \sqrt{1+|n|^2},
\]
where $\psi_n$ are the Fourier coefficients of the solution, that is
\begin{equation}\label{def:Fourier}
\psi(t,x)=\sum_{n\in\ZZ^2}\psi_n(t) e^{\im n\cdot x}.
\end{equation}
Note that, taking the symplectic form $\Omega$ as in \eqref{omeg.1} below,  \eqref{def:NLSwithPotential} is Hamiltonian with respect to
\begin{equation}\label{eq:energy}
H(\psi)= \frac{1}{(2\pi)^2}\int_{\T^2}\left( \bar{\psi} (-\Delta + V) \psi
             +\frac12|\psi|^4\right)\,dx\,.
\end{equation}
Therefore $H$ is a first integral, and it provides global in time
bounds of the $H^1$ norm. A second global in time bound is
  provided by the  mass
\begin{equation}\label{eq:mass}
 M(\psi)=\frac{1}{(2\pi)^2} \int_{\T^2}|\psi(x)|^2\,dx.
\end{equation}

The following are the two main results of the present paper. The first deals with growth of Sobolev norms for any $s\in\RR$ with $s\neq 1$ and the second constructs solutions whose Sobolev norms goes from arbitrarily small to arbitrarily large (but restricting to $s\in (0,1)$). Note that both theorems apply to \emph{any} smooth potential.

\begin{theorem}\label{thm:main}
Let $s>0$, $s\neq 1$ and  $V$ a $\mathcal{C}^\infty$ potential. Fix $\cK\gg1$. Then, there exists a solution $\psi(t)$ of equation \eqref{def:NLSwithPotential} such that
\[
\|\psi(T)\|_{H^s}\geq \cK\|\psi(0)\|_{H^s}
\]
where $T$ satisfies
\[
T\leq e^{\cK^\iota},
\]
for some constant $\iota=\iota(s,V)>0$.

Moreover, there exists a constant $\eta=\eta(s,V)>0$ such that 
\[
\|\psi(t)\|_{L^2}\leq \cK^{-\eta}\qquad\text{for all}\quad\,t\in [0,T].
\]
\end{theorem}

\begin{theorem}\label{thm:main:smalllarge}
Let $s\in (0,1)$ and  $V$ a $\mathcal{C}^\infty$ potential. Fix $\cM\gg1$, $0<\mu\ll 1$. Then, there exists a solution $\psi(t)$ of equation \eqref{def:NLSwithPotential} such that
	\[
	\|\psi(0)\|_{H^s}\leq \mu\,, \qquad \|\psi(T)\|_{H^s}\geq \cM
	\]
	where $T$ satisfies
	\[
	T\leq e^{\left(\frac{\cM}{\mu}\right)^{\wt\iota}},
	\]
	for some constant $\wt\iota=\wt\iota(s,V)>0$.
\end{theorem}	
\subsection{Remarks on Theorems \ref{thm:main} and \ref{thm:main:smalllarge}}
\begin{enumerate}
\item It is widely expected that there should be solutions of \eqref{def:NLSwithPotential} whose $H^s$ Sobolev norms with $s>1$ transition from arbitrarily small to arbitrarily large, as it was proven in \cite{CKSTT} for the cubic NLS with no potential (equation \eqref{def:NLSwithPotential} with $V=0$). However this result does not seem available with the techniques of the present paper (note that the same difficulties are faced in \cite{Hani12} and \cite{guardia2018strong}).

\item  As anticipated above, the cubic NLS with a
  \emph{convolution potential} has been more thoroughly studied than
  \eqref{def:NLSwithPotential} and much more is known. Indeed,
  when the potential is in convolution form, the linear operator
  $-\Delta+V*$ is diagonal in Fourier space which makes the analysis
  of the nonlinear dynamics around the equilibrium simpler (although
  certainly not easy). For this model, there are both instability and
  stability results. Concerning stability, the existence of finite
  dimensional invariant quasiperiodic tori for ``typical'' potentials
  can be found in \cite{Bourgain98, Eliasson10, PX} whereas the
  existence of infinite dimensional almost periodic tori can be found
  in \cite{Cong2021}. Bambusi and Gr\'ebert \cite{BambusiG03,
    BambusiG06} constructed normal forms (again for typical potential)
  for small data, leading to the stability of Sobolev norms in
  polynomial time scales (see also \cite{FaouG13, BernierG22,
    BernierG25}). {Such results have been also extended to manifolds
    different from tori in \cite{BFLM,BBGI}.}  Normal forms can also be
  used close to invariant quasiperiodic tori (see
  \cite{he2021longtimestabilitykam}), to prove Lyapunov stability of
  those tori in Sobolev spaces on polynomial time scales.

 \item  As far as we know, there are no analogous
  results for \eqref{def:NLSwithPotential}.
  The reason why so little is known on
  the dynamics of \eqref{def:NLSwithPotential} is essentially that the spectral theory of $-\Delta+V$ on $\T^d$ is far
  from trivial since both the dependence of the eigenvalues on the
  potential and the structure of the eigenfunctions are very
  different from those  occurring in the cases studied
  previously. In particular these difficulties are not present in the case of
  NLS with a convolution potential (nor in the case of irrational tori), which can be regarded as a simplified
model whose understanding is essential for studying the dynamics of the
physically relevant equation \eqref{def:NLSwithPotential}. Indeed in
the present paper we use all the ideas developed in the previous
papers, which we complement with further tools recently developed for the study of
the linear Schr\"odinger operator  with a periodic potential in order
to get our result on equation \eqref{def:NLSwithPotential}. We
will discuss later on the main technical novelty of the present paper.
For the moment we emphasize that we think that the tools we
develop here will be useful also for the study of other
  dynamical properties of solutions, in particular
 almost global existence of \eqref{def:NLSwithPotential},
which at present is not known.

\item Bourgain provided in \cite{Bourgain96} upper bounds of the
  growth of Sobolev norms as $t\to+\infty$ for the cubic defocusing
  NLS with no potential (that is equation \eqref{def:NLSwithPotential}
  with $V=0$) of the form
\[
\|\psi(t)\|_s\leq C t^{2(s-1)+}\qquad\text{for all}\quad t\in\mathbb{R} \quad \text{and all } s > 1.
\]
where  $C>0$ is a constant depending on $\psi(0)$. The exponent has been improved, in some cases, in \cite{Zhong08,Sohinger10b,PlanchonTV17}. One should expect that the same upper bounds are true for  equation \eqref{def:NLSwithPotential} with any smooth potential.
\end{enumerate}
\subsection{Literature and previous results on growth of Sobolev norms}
The question of transfer of energy and growth of Sobolev norms in nonlinear Hamiltonian PDEs goes back to the seminal works by Bourgain, who provided the first polynomial upper bounds for growth of Sobolev norms \cite{Bourgain96} (see also \cite{Staffilani}), and Kuksin, who provided the first examples of growth of Sobolev norms solutions for a nonlinear Schr\"odinger equation \cite{Kuksin96, Kuksin97b} (in the large data regime).

The breakthrough in the small data regime (the one considered in the present paper) is the paper by Colliander, Keel, Takaoka, Tao and Staffilani \cite{CKSTT}, which constructs orbits of the defocusing cubic nonlinear Schr\"odinger equation (with no potential) whose Sobolev norms $H^s$, $s>1$, go from arbitrarily small to arbitrarily large. Note that even if not explicitly stated in  \cite{CKSTT}, the mechanism is also valid for $s\in (0,1)$.

The scheme developed in \cite{CKSTT} was refined later in
\cite{GuardiaK12} to provide time estimates for the growth. The same
approach has been successfully implemented in other Schr\"odinger
equations such as the cubic NLS with a convolution potential
\cite{Guardia14}, the NLS with any analytic gauge invariant
nonlinearity \cite{HausProcesi,GuardiaHP16} and the cubic NLS in
irrational tori \cite{GiulianiG22, Giuliani25}. It has also been
proven to take place for PDEs which can be transformed into
quasilinear NLS equations \cite{MR4939421} (see also
\cite{cacchio2026longtimestrongsobolev}).  Note that all of these
results deal with the equation on $\TT^2$ (the result trivially
extends to $\TT^d$, $d\geq 2$).  Solutions undergoing growth of
Sobolev norms have been also constructed close to invariant objects of
the equation such as plane waves \cite{Hani12} and finite gap
solutions (invariant tori) \cite{guardia2018strong} for the cubic
defocusing NLS.  In any of those settings, the original question by
Bourgain \cite{Bourgain00b} on the existence of solutions undergoing
unbounded growth as $t\to+\infty$ remains open. Note that it has been
solved in non-compact manifolds in \cite{HaniPTV15}.

Growth of Sobolev
norms has also been shown on other PDEs by different methods, see the infinite growth results
\cite{GerardG10,GerardG11, BiasiE22} for the Sz\"ego equation (and
related models), which rely on the presence of an integrable structure, and the finite but arbitrarily large growth results \cite{MR5000853} for quasilinear fractional NLS-like
equations and \cite{langella2026transferenergypuregravitywater} for
pure gravity waver waves equations with constant vorticity.

\subsection{Main steps of the proof}
As it has already been mentioned, the proofs of Theorems \ref{thm:main} and \ref{thm:main:smalllarge} rely on an adaptation of the scheme of \cite{CKSTT} for equation \eqref{def:NLSwithPotential} with no potential to incorporate the effect of the potential $V$ into the dynamics. Note that this is by no means trivial, since the potential alters considerably the linearized equation and therefore modifies the resonant structures that enhance the transfer of energy. Let us summarize  the  scheme developed in  \cite{CKSTT} and later explain the novelties that we must bring into the proof to handle the effect of the potential.

The  approach  \cite{CKSTT} for equation \eqref{def:NLSwithPotential} with $V=0$ is the following:
\begin{enumerate}
 \item The cubic NLS becomes the following equations for the Fourier coefficients,
 \[
 \im\dot \psi_n=|n|^2\psi_n+
 \sum_{n_1-n_2+n_3=n}\psi_{n_1}\overline{\psi_{n_2}}\psi_{n_3}, \qquad n\in\Z^2.
\]
Note that the nonlinear monomials satisfy the $0$-momentum condition 
\begin{equation}\label{def:momentum}
n_1-n_2+n_3-n=0\,.
\end{equation}
The resonant monomials correspond to those also satisfying
\[
 |n_1|^2-|n_2|^2+|n_3|^2-|n|^2=0,
\]
which, when all modes are different, correspond to rectangles in $\Z^2$. Then, the first step of the proof is to construct a finite set of modes $\Lambda\subset\Z^2$ formed by ``connected'' rectangles. Certain solutions essentially supported on such modes will achieve the growth of Sobolev norms. This set has a very particular combinatorial structure that enhances the resonant dynamics to push energy to high modes.
\item The second step is to perform a nonlinear transformation which corresponds to one step of Birkhoff normal form to remove non-resonant cubic terms and push them to higher order. This normal form has to be done in low regularity (the Sobolev norms explode). Both in \cite{CKSTT} and in the present paper it is done in the $\ell^1$ space for the Fourier coefficients.
\item Removing some monomials more thanks to the gauge invariance, the truncated normal form becomes
 \[
 \im\dot \psi_n=|n|^2\psi_n+
 \sum_{\substack{n_1-n_2+n_3=n, n_2\neq n_1,n_3\\|n_1|^2-|n_2|^2+|n_3|^2=|n|^2}}\psi_{n_1}\overline{\psi_{n_2}}\psi_{n_3}, \qquad n\in\Z^2.
\]
This equation has as an invariant subspace of those solutions with Fourier coefficients supported on the set $\Lambda$. Making further reductions on this model one obtains the so called \emph{toy model}
\[
	\dot{b}_j=-\im b_j^2 \overline{b_j}+2 \im \overline{b_j} (b^2_{j-1}+b^2_{j+1}), \qquad j=1, \dots, N,
	\]
	where $N\in\mathbb{N}$ is large and depends on the prescribed growth of Sobolev norms factor. Solutions drifting energy from $b_1$ to $b_N$ correspond to growth of Sobolev norm solutions of the truncated normal form. To achieve such drifting orbits one relies on the dynamics of this model. Indeed, the toy model has a sequence of periodic orbits supported  only on one site $b_j$, which are connected to its neighboring periodic orbits by (non-transverse) heteroclinic orbits. Orbits shadowing the sequence of heteroclinics  are the  drifting orbits.

\item The final step is an approximation argument. Show that there
  exists a solution of the original PDE (equation \eqref{def:NLSwithPotential} with $V=0$)
  that follows closely that of the truncated normal form and that
  therefore also undergoes growth of Sobolev norms. As happened with
  the normal form, this approximation argument must be done in low
  regularity, here (as in \cite{CKSTT}) in Fourier $\ell^1$
  norm. 
\end{enumerate}
The main difficulties to implement this approach to
\eqref{def:NLSwithPotential} are the following. First, 
 one has to perform a spectral analysis of the linear
operator $\mathcal{L}=-\Delta+V(x)$ and to understand 
which resonances it creates in the nonlinear terms. This is a particularly delicate point, since neither the spectrum of $\LL$ nor its eigenfunctions can be treated perturbatively with respect to the ones of the free Laplacian operator $-\Delta$. Indeed, on the one hand one has $\mu_n - |n|^2 \not \to 0$ as $|n| \to \infty$, where $\mu_n$ are the eigenvalues of $\LL$, and on the other hand the eigenfunctions of $\LL$ do not have good localization properties when written in the Fourier basis.

Second, the
presence of the potential makes the equation not invariant under
translations, which leads to the absence of momentum conservation.

To analyze the linear operator we rely on the recent analysis in
\cite{BLM22,BL25}, which provides asymptotics of the eigenvalues and
block diagonalizes the linear operator up to a smoothing
remainder. The theory of \cite{BLM22,BL25} ensures also that most
	of the blocks are 1 dimensional. To each one of these 1-d blocks one
	can associate an approximate eigenvalue which is close to
	$\left|n\right|^2$. In order to be able to take advantage of these properties in Step 1, we need to construct a $\Lambda$ set which is localized only on these ``simple" sites corresponding to 1-d blocks. Note that this requires to modify the original construction of the $\Lambda$ set as in \cite{CKSTT}, which would be actually entirely localized in the unstable region outside the 1-d blocks.

Then, in order to perform Step 4 we need to prove an estimate
	equivalent to
	\begin{equation}
		\label{linfou1}
		\left\|e^{-\im(\Delta+V)t}\psi\right\|_{\fl}\leq
		C_\epsilon\left\|\psi\right\|_{\fl}\langle t\rangle^\epsilon\ ,
	\end{equation}
	where $\fl$ denotes the Fourier $\ell^1$ norm. We believe that this estimate could have some interest in itself. To this end we
have to further transform the linear operator to obtain
\[
L=\cU^{-1}\mathcal{L}\cU\qquad \text{with}\qquad L=\mathrm{diag}\{\lambda_{\bj}\}+ R, 
\]
where $R$ is a smoothing remainder.

Once one applies the linear transformation $\cU$ that
almost-diagonalizes the linear operator to the full equation
\eqref{def:NLSwithPotential}, the zero momentum condition
\eqref{def:momentum} of the cubic monomials is lost. This requires
further analysis to perform the normal form (Step 2 above) and the
reduction to the toy model (Step 3). In particular, since now the
eigenvalues are not $\pm |n|^2$ but have corrections due to the
potential one has to analyze with more detail the small divisors. To
overcome the lack of condition \eqref{def:momentum}, roughly speaking,
we establish a dichotomy. Either the non-resonant monomials have low
momentum, and therefore can be removed as in the 0 momentum case, or
have large momentum, and therefore they are negligible thanks to the
smoothing properties of the operator $\cU$ (and then there is no need
to remove them). {This analysis is rather intricate since the operator $\mathcal{U}$ is not smoothing and therefore one has to delve into its particular structure to analyze every monomial and the associated momentum. Moreover, this taylor made normal form leads to a remainder with several more terms compared to the equation with no
potential, which requires more care to perform the approximation
argument (Step 4)}.

To summarize, these are the main steps of the proof.
\begin{itemize}
\item The linear transformation: The first step is to perform a 
normal form for the  linear equations which  diagonalizes it up to smoothing errors. This is done in Section  \ref{sec:linear}.
\item The set $\Lambda$: We construct the finite set of modes
  $\Lambda\in\Z^2$ adapting the  approach in \cite{CKSTT} in
  order to localize it as described above. The combinatorial properties of $\Lambda$ make the mode interaction in the cubic terms in \eqref{def:NLSwithPotential} (after the linear transformation of Step 1) very ``structured''.  This is done in Section \ref{sec:LambdaSet}
\item The quartic Hamiltonian: We express the quartic Hamiltonian in the coordinates given by Step 1  and analyze how modes in $\Lambda$ and modes outside of $\Lambda$ interact. This is done in Section \ref{sec:QuarticHam}.
\item Partial normal form: We carry out a partial normal form for the quartic Hamiltonian. This is done in Section \ref{sec:NormalForm}.
\item The toy model: We derive a toy model for the truncated normal form Hamiltonian on the set $\Lambda$ and we analyze its dynamics. This is done in Section \ref{sec:toymodeldynamics}.
\item From the toy model to the PDE: We show that suitable solutions of the original equation \eqref{def:NLSwithPotential} follows closely those of the toy model. This is done in Section \ref{sec:approximation}.
\item The Sobolev norm evolution: We compute the initial and final Sobolev norms of the solutions of equation \eqref{def:NLSwithPotential} provided by the previous step. This is done in Section \ref{sec:growthSobolev}.
\end{itemize}

\section*{Acknowledgements}
\addcontentsline{toc}{section}{\protect\numberline{}Acknowledgements}
This work was partially supported by the grant PID-2021-122954NB-100  funded by MCIN/AEI/10.13039/
501100011033 and “ERDF A way of making Europe and  by the grant PID2025-174015NB-I00 funded by MICIU/AEI/10.13039/501100011033". 
This work was supported by the Agència de Gestió d'Ajuts Universitaris i de Recerca (AGAUR) of the Generalitat de Catalunya grant number 2025 SGR 00322.  M. G. is supported by the Catalan Institution for Research and Advanced Studies via an ICREA Academia Prize
2018 and 2023. This work is also supported by the Spanish State Research Agency through the Severo Ochoa and
Mar\'ia de Maeztu Program for Centers and Units of Excellence in R\&D(CEX2020-001084-M).

Part of this work was done while D. B. was visting the Centre de
Recerca Matem\`atica (CRM) and the Institut de Matem\`atiques de la
Universitat de Barcelona (IMUB) under a Research in pairs program. We
warmly thank both institutions for their hospitality.

DB acknowledges the partial support of GNFM. BL acknowledges the partial support of GNAMPA.

\section*{AI Use Declaration}
\addcontentsline{toc}{section}{\protect\numberline{}AI Use Declaration}
The authors declare that no artificial intelligence (AI) tools or AI-assisted technologies were used in the research, writing, or preparation of this manuscript.

\section{Hamiltonian formalism}

Given $\psi_1,\psi_2\in L^2(\T^2;\C)$ we define their complex and
their real scalar products by
\begin{align}
  \label{scal}
\langle\psi_1;\psi_2\rangle:=
\frac{1}{(2\pi)^2}\int_{\T^2}\psi_1(x)\bar\psi_2(x) dx
\\
\langle\psi_1;\psi_2\rangle_{\R}:=2\Re\langle\psi_1;\psi_2\rangle\ ,
\end{align}
then the gradient of a function $H$ is defined by
\begin{equation}
  \label{grad}
\langle\nabla H;X\rangle_{\R}=dH X\ ,\quad \forall X\in H^\infty(\T^2;\C)\ .
  \end{equation}
If $\left\{\bu_n\right\}_{n\in \Z^2}$ is an orthonormal basis of $L^2(\T^2,\C)$, namely it is a basis with
the property that
$$
\langle\bu_n;\bu_m\rangle=\delta_{n,m}\ ,
$$
one can introduce real or complex coordinates by 
\begin{equation}
  \label{coordi}
\psi=\sum_{n\in\Z^2}(q_n+\im p_n)\bu_n=\sum_{n\in\Z^2}\psi_n\bu_n\ ,
  \end{equation}
then one has
\begin{equation}
  \label{grad.1}
\nabla H=\frac{1}{2}\sum_{n} \left(\frac{\partial H}{\partial q_n}+\im
\frac{\partial H}{\partial p_n} \right)\bu_n=\sum_{n} \frac{\partial
  H}{\partial \bar\psi_n} \bu_n\ .
\end{equation}

Concerning the Hamiltonian structure it is defined by the symplectic
form
\begin{equation}\label{omeg.1}
\Omega(\psi_1;\psi_2):=\langle \im\psi_1;\psi_2\rangle_{\R}=-\Im\langle \psi_1;\psi_2\rangle\ ,
\end{equation}
so that in particular one has that defining the Hamiltonian vector
field $X_H$ by
\begin{equation}
  \label{grad.12}
\Omega(X_H;Y)=dH Y\ ,\quad \forall Y\in H^\infty(\T^2;\C)\ ,
\end{equation}
one gets $X_H=-\im\nabla H$ so that the Hamilton equations of a
Hamiltonian $H$ are given by
\begin{equation}
  \label{vector.field}
\im \dot \psi=\nabla H(\psi)\ .
\end{equation}
Introducing the coordinates \eqref{coordi} one thus gets that
\eqref{vector.field} is equivalent to
\begin{equation}
  \label{in.coord}
\im\dot \psi_n=\frac{\partial H}{\partial \bar\psi_n}\ .
\end{equation}
In particular one has the following important remark.
\begin{remark}
  \label{unitary}
Let $\cU$ be a unitary operator in $L^2(\T^2;\C)$ as a complex
Hilbert space, then it defines a
canonical transformation. Indeed, for any $\psi_1,\psi_2$, one has
\begin{equation}
  \label{canonico}
\Omega(\cU\psi_1;\cU\psi_2)=-\Im
\langle\cU\psi_1;\cU\psi_2\rangle=-\Im
\langle\psi_1;\psi_2\rangle =\Omega(\psi_1;\psi_2)  \ . 
\end{equation}
\end{remark}

The NLS \eqref{def:NLSwithPotential} is Hamiltonian
with Hamiltonian function
\begin{equation}
  \label{hamiNLS}
H(\psi):=\frac{1}{(2\pi)^2}\int_{\T^2}\left(\bar\psi
\left(-\Delta+V\right)\psi+\frac{1}{2}\left|\psi\right|^4\right)dx\ . 
\end{equation}
To fix notation, we write this Hamiltonian as $H=H_2+H_4$, with 
\begin{equation}\label{def:H2H4}
	\begin{split}
H_2(\psi)&=\frac{1}{(2\pi)^2}\int_{\T^2}\left(\bar\psi
\left(-\Delta+V\right)\psi\right)dx=\sum_{n\in\ZZ^2}|n|^2\psi_n\bar\psi_n+\sum_{n_1,n_2\in\ZZ^2} V_{n_2-n_1}\psi_{n_1}\bar\psi_{n_2}\\ 
H_4(\psi)&=	\frac{1}{(2\pi)^2}\int_{\T^2}\left|\psi\right|^4dx=\frac{1}{2}\sum_{\substack{n_1,n_2,n_3,n_4\in\ZZ^2\\n_1-n_2+n_3-n_4=0}}\psi_{n_1}\bar\psi_{n_2}\psi_{n_3}\bar\psi_{n_4} \  
\end{split}
\end{equation}
(see \eqref{def:Fourier}).


First of all we assume without loss of generality that $$
\hat V_0:=\frac{1}{4\pi^2}\int_{\T^2}V(x)dx=0\ .
$$

\subsection{Notations}

Given a sublattice $\Gamma \subset \Z^2$, we denote
\begin{equation*}
\ell^{s}(\Gamma):=\left\{{z=\sum_{j \in \Gamma} z_j e^{\im j \cdot x}} \ \Big|\ \left\|z\right\|^2:=
\sum_{j\in\Gamma}\langle 
j\rangle^{2s}|z_j|^2<\infty \right\}\ .
\end{equation*}
{When $\Gamma = \Z^2$, we will simply omit the label $\Gamma$ and use the notation $\ell^s(\Z^2) = \ell^2$. Furthermore, we denote }
\begin{equation}\label{def:Fourierells}
{\fl^s} :=\left\{ {z=\sum_{j \in \Z^2} z_j e^{\im j \cdot x}} \ \Big|\ \left\|z\right\|_{\fl^s}:=
\sum_{j\in\Z^2}\langle 
j\rangle^{s}|z_j|<\infty \right\},\ \qquad  \fl:=\fl^0\,.
\end{equation}

For $\tR>0$ we denote by $B^{d}_{\tR}\subset \R^d$ the ball of radius $\tR$
centered at $0$. 

We denote by $\cB(H_1;H_2)$ the set of linear bounded operators from a
Banach space $H_1$ to a Banach space $H_2$.

\section{The analysis of the linear operator}\label{sec:linear}

\subsection{The Partition and the Pseudodifferential normal form}\label{part.sub}

Following \cite{BLM22,BL25}, we define a partition of $\Z^2$
essentially left invariant by  $-\Delta+V$. It depends on two
parameters $\frac12<\delta<1$ and $0<\mu<(1-\delta)/2$ on which we shall
make some assumptions below. 

To start with we define the set $\Z^2_{CP}$ of the
$\bm=(m_1,m_2)\in\Z^2$ with the property that $m_1$ and $m_2$ are
coprimes. To define the set of sites resonant with $\bm$, we follow the
construction of Section 5 of \cite{BL25}. Given $n\in\Z^2$, we
  decompose it in a component on $\bm$ and one on $\bm^\perp$, but in
  a way compatible with the lattice structure. Thus, for all $\bm\in \Z^2_{CP}$ and
$n\in\Z^2$ one defines
\begin{align}
  \label{beta}
\beta\equiv\beta(n,\bm)&:=n-\frac{n\cdot\bm}{\left|\bm\right|^2}\bm\ ,
\\
\label{kappa}
k(n,\bm)&:=\left\lfloor \frac{n\cdot\bm}{\left|\bm\right|^2}\right\rfloor\ ,\quad 
\kappa:= \left\{\frac{n\cdot\bm}{\left|\bm\right|^2}\right\}\ ,
\end{align}
where $\lfloor.\rfloor$ denotes the integer part and
$\left\{. \right\}$ the fractional part. It was proved in \cite{BLM22}
(Sect. 5.3) that if two points $n_1$, $n_2$ are
s.t. $\beta(n_1,\bm)=\beta(n_2,\bm)$ the number $\kappa$ is the same
for $n_1$ and $n_2$. For this reason, in order to emphasize this
dependence, we will denote $\kappa=\kappa_\beta$. So we write
  \begin{equation}
    \label{enne}
n_\bm(k,\beta)=(k+\kappa_\beta)\bm+\beta\ .
  \end{equation}
  For $\bm\in\Z^2_{CP}$ we define
  \begin{equation}
    \label{cb}
\cB_\bm:=\bigcup_{n\in\Z^2}\left\{n-\frac{n\cdot\bm}{\left|\bm\right|^2}\bm
\right\}\ ,
  \end{equation}
namely the collection of all the possible vectors $\beta$ arising from
\eqref{kappa}.

Take $\bm\in\Z^2_{CP}$, then we define
\begin{equation}
  \label{sm}
        {\para}_\bm:= \left\{
        n\in\Z^2\ :\ |k(n,\bm)|\left|\bm\right|\leq 2 \left|\beta(n,\bm)\right|^\delta\right\}\equiv        \left\{n=n_{\bm}(k,\beta)\ :\ |k|\left|\bm\right|\leq
2\left|\beta\right|^{\delta}
 \right\}\ ,
\end{equation}
which is a paraboloid with axis parallel to $\bm^\perp$ composed by the
  points on which, as we will prove, $-\Delta+V$ acts in a nontrivial
  way. Precisely,
these are the points of $\Z^2$ resonant with $\bm$. Next, in order to
keep into account the fact that resonances with large integers do not
matter, for $\bm\in\Z^2_{CP}$, we define the sets
\begin{align}
  \label{setn}
  \cS_\bm:=&\left\{\beta\in\cB_\bm\ :\ \left|\bm\right|\leq2\left|\beta\right|^\mu\right\}\ ,
  \\
  \label{setn.1}
  \cS'_\bm:=&\left\{n\in\Z^2\ :\ \left|\bm\right|\leq2\left|\beta(n,\bm)\right|^\mu\right\}\ .
\end{align}
We are now ready to define the invariant partition. 

\begin{definition}
  \label{part} Let $\tR>0$ be a (large) parameter, define 
  \begin{align}
    \label{E0}
    E^{(2)}:=\Z^2\cap B_{\tR}.
\end{align}
Then, $
\forall \bm\in\Z^2_{CP}\ ,\ \beta\in\cS_{\bm}$ define
\begin{equation}
  \label{Em}
    E_{\bm,\beta}:=\left\{n_{\bm}(k,\beta)    \ ,\ |k|\left|\bm\right|\leq
2\left|\beta\right|^{\delta}  \right\}\setminus E^{(2)}
  \end{equation}
and
\begin{align}
  \label{E1}
E^{(1)}&:=\bigcup_{\bm\in\Z^2_{CP}}\bigcup_{\beta\in\cS_{\bm}}E_{\bm,\beta}\equiv \bigcup_{\bm\in\Z^2_{CP}}(\para_\bm\cap\cS'_{\bm})
\\
\label{Ej}
    E^{(0)}&:=\Z^2\setminus\left(E^{(2)}\cup E^{(1)}
    \right) \ ,
    \\
    \label{Ej.1}
E_{j}&:=\left\{j\right\}\ ,\quad \forall j\in\ E^{(0)}\ .
\end{align}
\end{definition}

\begin{lemma}
  \label{angoli}
Let $\bm,\bm'\in\Z^2_{CP}$ be two independent vectors, then the angle
$\phi$ between them fulfills
\begin{equation}
  \label{angoli.1}
|\sin\phi|\geq\frac{1}{\left|\bm\right|\left|\bm'\right|}\ .
  \end{equation}
\end{lemma}
\proof Remark that the
area of the parallelogram with sides $\bm$ and $\bm'$  is given by
$$
\left|\bm\right|\left|\bm'\right|\sin\phi =
\left|
\begin{matrix}
  m_1&m'_1
  \\
  m_2&m'_2
\end{matrix}
\right|\ .
$$
Since the vectors are independent, $$
\left|
\begin{matrix}
  m_1&m'_1
  \\
  m_2&m'_2
\end{matrix}
\right|=\left|m_1m_2'-m_2m_1'\right|\geq 1\ ,
$$
so the thesis follows.\qed

The following lemma is a simplified version of a result proved in
\cite{BLM22,BLMgrowth}.

\begin{lemma}
  \label{partition.1}
Provided $\mu<(1-\delta)/2$ and $\tR$ is large enough the sets
$E_{\bm, \beta}$, $E_{j}$ and $E^{(2)}$ form a partition of $\Z^2$.
\end{lemma}
\proof First we have that, by construction the above sets form a
covering of $\Z^2$. Then the sets $E_{\bj}$ and $E^{(2)}$ are clearly
disjoint among them and do not intersect any of the sets
$E_{\bm,\beta}$. Furthermore, for fixed $\bm$ the sets $E_{\bm,\beta}$ do
not intersect, since all points in $E_{\bm, \beta}$ have distance exactly equal to $\beta$ from the line passing through $0$ and parallel to $\bm$ (see \eqref{beta}). So it is enough to prove that under the assumptions of
the lemma, for $\bm,\bm'\in\Z^2_{CP}$ with $\bm\not=\bm'$, the
sets $\para_{\bm}\cap\cS_{\bm}$ and
$\para_{\bm'}\cap\cS_{\bm'}$ are disjoint. To this end remark that
$\para_{\bm}$ is a paraboloid with axis $\beta\perp\bm$ and width
$4\left\|\beta\right\|^\delta$. The
angle $\phi$ between the axes of the two paraboloids, which coincides with
the angle between $\bm$ and $\bm'$ is estimated by \eqref{angoli.1}.
Now, at a distance $d:= \left\|\beta\right\|$ from the
origin, two parabolas $\para_\bm$ and $\para_{\bm'}$ are present only if $\left\|\bm\right\|\leq 2
d^{\mu}$ and $\left\|\bm'\right\|\leq 2
d^{\mu}$, so the distance between the two axes, at such a distance
from the origin is at least of order $d|\phi|\geq d^{1-2\mu}$, which is
larger than the width of the parabolae which is of order $d^\delta$,
provided $1-2\mu<\delta$ as assumed in the statement. \qed

\begin{definition}[Partition]
  \label{partition}
In the following we will denote by $\cP$ the partition formed by the
sets $E_{\bm,\beta}$, $E_j$, $E^{(2)}$. 
\end{definition}

The main result of this section are Theorem \ref{diag}
and Corollary \ref{stimefl1} below. In particular, Theorem \ref{diag}
constructs a unitary transformation diagonalizing the operator
$-\Delta+V$ up to a smoothing operator.

We remark that in Theorem \ref{diag} some of the properties of
the diagonalizing operator are stated in terms of pseudodifferential
operators: the main terminology and properties of these operators are
recalled in Appendix \ref{pseudo}.

\begin{theorem}
  \label{diag}
Let $V\in\OPS^0\cap\cB(\fl,\fl)$
  Fix $\delta \in (\frac{1}{2},1)$ and $0<\mu < (1-\delta)/2$. For any $N \in \N$,
	there exist a unitary in $L^2$ operator
        ${\cU} \in \cB(\fl,\fl)\cap \cB(H^s,H^s)$, for all $s\in\R$ and a self-adjoint operator $R \in \OPS^{-2\delta N}$
	such that
	\begin{equation}\label{lin.new.coord}
	 ({\cU})^{-1} \left(-\Delta + V \right){\cU}= D+ R \,,
	\end{equation}
	where $D = \mathrm{diag}\{\lambda_{\bj}\}$ is a diagonal operator on the Fourier basis and the following properties hold:
        \begin{itemize}
        \item $\cU =(\Id+U) \cV $, with
          \begin{itemize}
                \item  $U  \in \OPS^{-\delta}\cap
            \cB(\fl;\fl^{\delta})\cap\cB(\fl^{-\delta};\fl)$. 
          \item $\forall s\in\R$ one has
            $\cV\in\cB(\fl;\fl)\cap\cB(H^s;H^s)$, furthermore it
            is unitary on $L^2$, acts as the identity on $E^{(0)}$,
                  leaves invariant all the blocks of the partition
                  $\cP$ of Definition
                  \ref{partition} and further decomposes as
                  $\cV=\cV_1\cV_2$ with the following properties:
                  \begin{itemize}
                  \item   Denoting by $(\cV_1)_{n_1,n_2}:=\langle e^{\im n_1 x};\cV_1 e^{\im n_2
              x}\rangle$ its matrix elements, one has that $\forall
                    N'$ there exists $C_{N'}$ such that
            one has
            \begin{equation}
              \label{psido}
\left|(\cV_1)_{n_1,n_2}\right|\leq\frac{C_{N'}}{1+|n_1-n_2|^{N'}}\ .
              \end{equation}
\item $\cV_2$  couples at most couples of sites. Namely denoting
  by $(\cV_2)_{n_1,n_2}:=\langle e^{\im n_1 x};\cV_2 e^{\im n_2 x}\rangle$
  its matrix elements, one has that
                  \begin{equation}
                    \label{elementiV}
\forall n_1\in \Z^2 \ \text{exists\ at\ most\ one}
  \ n_2\not=n_1\ s.t.\ 
(\cV_2)_{n_1,n_2}
\not=0.
                    \end{equation}
                  Furthermore one has
                  \begin{equation}
                    \label{uguali}
\left| |n_1|-|n_2|\right|\leq 2.
                    \end{equation}
           \end{itemize}
          \end{itemize}
        \item  For any $j\in E^{(0)}$, one has
          \begin{equation}
            \label{fuori}
\lambda_j=|j|^2+\cO\left(\frac{1}{|j|^{2\delta}}\right)\ .
                     \end{equation}
                \item There exists $C$ depending only on $V$, $\delta$, $\mu$ such that $\forall \bj\in \Z^2$ one has
                  \begin{equation}
                    \label{lambda.speck}
\left|\lambda_{\bj}-|\bj|^2\right|\leq C\ .
                    \end{equation}
        \end{itemize}
\end{theorem}

Given a large $K$, denote $\Pi_{K}$ the projector on the linear span
of the modes with $|j|\leq K$ and $\Pi^{> K}:=\Id-\Pi_K$. Then we
have
\begin{corollary}
  \label{stimefl1}
  Let $L:={D}+R$ 
  {with $D$ and $R$ the operators in Theorem \ref{diag}}. For all $N \in \N$ there exists
  $\tN \in \N$ such that, if $R\in\OPS^{-\tN}$ then 
  there exists a positive $C$, s.t. for all $K$ one has
  \begin{align}
    \label{maggiore}
\left\|\Pi^{> K}e^{\im Lt}z\right\|_{\fl}\leq C
(1+\frac{t}{K^N})\left\|z\right\|_{\fl} 
\\
    \label{minore}
\left\|\Pi_{K}e^{\im Lt}z\right\|_{\fl}\leq C
{K}\left\|z\right\|_{\fl} 
  \end{align}
and therefore, $\forall \epsilon>0$ there exists $\tN$ such that,  if $R\in\OPS^{-\tN}$, then 
there exists a positive $C$, such that
\begin{equation}
  \label{tutte}
\left\|e^{\im Lt}z\right\|_{\fl}\leq C
\langle t\rangle^{\epsilon}\left\|z\right\|_{\fl}  \ .
  \end{equation}
\end{corollary}

From this the following result immediately follows.

\begin{corollary}
  \label{sturm}
  Let $V\in C^\infty(\T^2)$, then for any $\epsilon>0$ there exists
  $C_\epsilon$ such that one has
  \begin{equation}
    \label{sturm.1}
\left\|e^{-\im(-\Delta+V)t}\psi\right\|_{\fl}\leq C_\epsilon \langle 
t\rangle^\epsilon\left\|\psi\right\|_{\fl}.  
  \end{equation}
\end{corollary}

\subsection{Proof of Theorem \ref{diag} and Corollary \ref{stimefl1}.}\label{proof.linear}

The first step of the proof is the following Theorem \ref{thm:linear}, which is a
corollary of Theorem 4.6 of \cite{BL25}. 

For $\bm\in\Z^2_{CP}$ {we denote}
$$
M_{\bm}:=\mathrm{span}_{\Z}\left\{\bm\right\}\ ,
$$
and we fix a symmetric $C^\infty$ cutoff function $\chi:\R\to\R^+$
with support contained in $[-1,1]$ and equal to $1$ in the interval
$\left[-\frac{1}{2},\frac{1}{2}\right]$. 

\begin{theorem}\label{thm:linear}
Let $V\in C^\infty(\T)$ be a potential. Fix (as above) $\delta
\in (\frac12 ,1)$ and
$0<\mu \leq (1-\delta)/2$. For any $\tN \in \N$ there exist an invertible
{canonical transformation} ${\cU_1} \in
\OPS^0\cap\cB(\fl,\fl)$ and self-adjoint operators $R_1 \in
\OPS^{{-2\delta \tN}}$ and $Z_1 \in \OPS^0\cap\cB(\fl,\fl)$ such that
	\begin{equation}\label{lin.new.coord.1}
	-\Delta + V = {\cU_1}^{-1} \left(-\Delta+Z_1 + R_1\right) {\cU_1}\,,
	\end{equation}
	and the following properties hold:
	\begin{enumerate}
		\item $\cU_1 = \Id + U_1$, with $U_1  \in
                  \OPS^{-\delta}\cap\cB(\fl,\fl^{\delta})\cap\cB(\fl^{-\delta},\fl)$, and ${\cU}_1$ is
                  unitary in $L^2(\T^2)$. The same properties hold for
 $\cU_1^{-1}$.
                \item The operator $Z_1$ leaves invariant the
                  partition $\cP$ of Definition
  \ref{partition}. 
Furthermore
  \begin{enumerate}
	\item[2.1]  $\forall \bj\in E^{(0)}$, $Z_1\big|_{E_{\bj}}$ is
          a Fourier multiplier of order\footnote{Recall that we are assuming that the potential $V$ has zero average.} $\cO(\left|\bj\right|^{-2\delta})$.
	\item[2.2] \label{lowerdim} $\forall \bm\in\Z^2_{CP}$,
          $\beta\in\cB_{\bm}$ one has that $Z_1\big|_{E_{\bm,\beta}}$
          is a {periodic} pseudo-differential operator
          of order $0$ in dimension 1, {according to Definition \ref{def:ops.1d}}.
          One also has
          $Z_1\big|_{E_{\bm,\beta}}=Z_\bm+\OPS_{1d}^{-(2\delta)}$ with
          $Z_\bm=Z_{\bm,0}+Z_{\bm,0}^*$. Let $a,b\in E_{\bm,\beta}$, then $Z_{\bm,0}$ has matrix elements
          \begin{align}
                        \label{matrix_elements}
                        \langle Z_{\bm,0} e^{\im a\cdot x};e^{\im b\cdot x}\rangle&=
                         \frac{1}{2}\left(1-\chi\left(\frac{\left|b\right|}{\tR}\right)\right)
                         \chi\left(\frac{\left|b-a\right|}{\left|b\right|^\mu}\right)
                         \\
                       \times  &
                        \chi\left(\frac{b\cdot(b-a)}{\left|b\right|^\delta\left|b-a\right|}\right)\hat
                        V_{b-a}\ ,\quad \text{if}\quad b-a\in M_{\bm}\setminus\left\{0\right\}\ 
          \end{align}
          and $0$ otherwise.
\end{enumerate}
	\end{enumerate}
\end{theorem}
We remark that   the seminorms of\ $U_1$, $Z_1$, $R_1$ as
pseudodifferential operators only depend on $\delta$, $\mu$, $N$, and on the supremum
norms of the derivatives of $V$.

\proof To obtain this theorem from Theorem 3.6 of \cite {BL25}, one
has first to prove that the ``resonant sets''
of our problem, namely $\para_{\bm}\cap\cS_{\bm}$ contain the resonant
set $\cZ^{(1)}_{M_{\bm}}$ defined in Definition 5.7 of
\cite{BL25}. This is proved in detail in Appendix
\ref{stupid}.

The fact that the normalizing transformation $\cU_1$ and the normal form $Z_1$ are bounded transformations from $\fl$ to itself, and that $U_1 \in \cB(\fl, \fl^\delta) \cap \cB(\fl^{-\delta}, \fl)$ follow applying Lemma \ref{ops_fl1} with $m = 0$ and $m = \delta$.
The explicit formula for $Z_1$ is given by Eq. (4.28) of \cite{BL25}.
\qed

The next step consists in diagonalizing the operators 
\begin{equation}
  \label{2.1}
(-\Delta+Z_1)_{E_{\bm,\beta}} {:= \Pi_{E_{\mathbf{m}, \beta}} (-\Delta + Z_1) \Pi_{E_{\mathbf{m}, \beta}} }\ ,
  \end{equation}
where $\Pi_{E_{\mathbf{m}, \beta}}$ denotes the linear
  operator acting on $L^2(\T^2)$ as the orthogonal projection on
  $\overline{\textrm{span}\{e^{\im n \cdot x}\ |\ n \in E_{\mathbf{m},
      \beta} \}}$. First we remark that
$-\Delta\big|_{E_{\bm,\beta}}$ acts as a Fourier
multiplier by
$$\lambda_{\bm,k,\beta}^{(0)}:=\left|n_{\bm}(k,\beta)\right|^2=(k+\kappa_\beta)^{2}|\bm|^2+\left|\beta\right|^2\ .$$

Before proceeding {\bf we fix the order $\tN$ } of pseudo-differential
normal form reduction.

{We apply again Theorem 4.6 of \cite{BL25} to the operator
  \eqref{2.1}, which is a $1d$ pseudo-differential operator according to the definitions of Appendix \ref{pseudo} (see in particular Definition \ref{def:ops.1d} ). } We thus get the following
proposition. 


\begin{proposition}\label{pro:linear} 
For all $\bm\in \Z^2_{CP}$ and all $\beta\in\cS_{\bm}$, for any $N \in
\N$ there exist an invertible {canonical transformation}
$\cU_2^{(\bm,\beta)} \in \OPS_{1d}^0\cap\cB(\fl,\fl)$ and self-adjoint
operators $R^{(\bm,\beta)}_2 \in \OPS_{1d}^{{-2\delta N}}$ and $Z_2^{(\bm,\beta)} \in
\OPS_{1d}^0\cap\cB(\fl,\fl)$ such that
	\begin{equation}\label{lin.new.coord1}
(-\Delta+Z_1)_{E_{\bm,\beta}}=(\cU_2^{(\bm,\beta)})^{-1} \left(-\Delta\big|_{E_{\bm,\beta}} + Z^{(\bm,\beta)}_2 + R^{(\bm,\beta)}_2\right) \cU_2^{(\bm,\beta)}\,,
	\end{equation}
	and the following properties hold:
	\begin{enumerate}
		\item $\cU_2^{(\bm,\beta)} = \Id + U_2^{(\bm,\beta)}$, with $U_2^{(\bm,\beta)}  \in
                  \OPS_{1d}^{-\delta}\cap\cB(\fl,\fl)$, and $\cU_2^{(\bm,\beta)}$ is
                  unitary in $\ell^2(E_{\bm,\beta})$. The same properties hold for
 $(\cU_2^{(\bm,\beta)})^{-1}$.
                \item There exists $\tR_2$ large enough, such that decomposing $E_{\bm,\beta}$ as
                   $E^1_{\bm,\beta}=E_{\bm,\beta}\cap \left\{|k|>
                  \tR_2\right\}$  plus its complementary, these sets are
                  invariant for $Z_2^{(\bm,\beta)}$. Furthermore
                  $Z_2^{(\bm,\beta)}\big|_{E^1_{\bm,\beta} }$ is a Fourier
                  multiplier acting as
                  \begin{equation}
                    \label{fouriermulti}
 Z_2^{(\bm,\beta)}\big|_{E^1_{\bm,\beta} } e^{\im k \cdot x} =z_2^{(\bm,\beta)}(k) e^{\im k \cdot x}\ ,\quad
\left|z_2^{(\bm,\beta)}(k)\right|\leq \frac{C(V)}{|k|^{2\delta}}\,, \quad \forall k \in E^{1}_{\bm, \beta}\,.
                  \end{equation}  
\end{enumerate}
\end{proposition}

{Next we diagonalize  $ \Pi_{\tilde{\tR}} \big(-\Delta\big|_{E_{\bm,\beta}} + Z^{(\bm,\beta)}_2
 + R^{(\bm,\beta)}_2 \big) \Pi_{\tilde{\tR}}$, with $\Pi_{\tilde \tR}$ the projector on the modes $n_\bm(k, \beta) \in E_{\bm, \beta}$ with index $|k|\leq \tilde \tR$ (recall definitions \eqref{enne}, \eqref{Em}).}

\begin{lemma}
  \label{diag.43}
For any $\tilde \tR>2C(V)$, where $C(V)$ is the constant in
\eqref{fouriermulti}, the following holds true: for all $\bm\in
\Z^2_{CP}$ and all $\beta\in\cS_{\bm}$, there exists a unitary in
$\ell^2(E_{\bm,\beta})$ 
transformation $\cU_3^{(\bm,\beta)}$ s.t.
$U_3^{(\bm,\beta)}:=\cU_3^{(\bm,\beta)}-\Id\in\OPS_{1d}^{-\infty}$ such that 
\begin{equation}
  \label{diag.44}
(\cU^{(\bm,\beta)}_3)^{-1}\left(-\Delta\big|_{E_{\bm,\beta}} + Z^{(\bm,\beta)}_2
  + R^{(\bm,\beta)}_2\right)\cU_3^{(\bm,\beta)} =\mathrm{diag}(\lambda_{3,k}^{(\bm,\beta)})
+R_{3,K}^{(\bm,\beta)}  \end{equation}
with
\begin{align}
\label{diag.46.1}
\lambda_{3,k}^{(\bm,\beta)}=\left|\bm\right|\left|k+\kappa_{\beta}\right|^2+\left|\beta\right|^2 +\nu_3^{(\bm,\beta)}(k)
  \\
\label{diag.48.1}
|\nu_3^{(\bm,\beta)}(k)|\leq \left\{
\begin{matrix}
C(V) & \text{for} & |k|\leq \tilde \tR
\\
\frac{C(V)}{|k|} & \text{for} & |k|> \tilde \tR
\end{matrix}
\right.
\end{align}
and
\begin{equation}
  \label{RK}
R_{3,\tilde \tR}^{(\bm,\beta)}:=R_2^{(\bm,\beta)}-\Pi_{\tilde \tR}R_2^{(\bm,\beta)}\Pi_{\tilde \tR}\ 
\end{equation}
{satisfies $\Pi_{\tilde{\tR}} R_{3, \tilde{\tR}}^{(\bm, \beta)} \Pi_{\tilde{\tR}} = 0$.} 
 Furthermore
$\cU^{(\bm,\beta)}_3$ leaves invariant the $E_{\bm,\beta}\cap B_{\tilde \tR}$ and
$E_{\bm,\beta}\cap B_{\tilde \tR}^c$ and fulfills the following estimates
$\left\|\cU^{(\bm,\beta)}_3\right\|_{\cB(\fl;\fl)}\leq C\sqrt{\tilde \tR}$ and 
$\left\|\cU^{(\bm,\beta)}_3\right\|_{\cB(H^s;H^s)}\leq C$.

\end{lemma}
\proof 
Consider  the operator
$$
A:=\Pi_{\tilde \tR} \left( -\Delta\big|_{E_{\bm,\beta}} +
Z^{(\bm,\beta)}_2 + R^{(\bm,\beta)}_2 \right) \Pi_{\tilde \tR} \,.
$$
One has 
\begin{equation}\label{eq.square.bra}
	\begin{split}
-\Delta\big|_{E_{\bm,\beta}} &+ Z^{(\bm,\beta)}_2
+ R^{(\bm,\beta)}_2\\
&=A+
R_{3,\tilde \tR}^{(\bm,\beta)}+\left[-\Delta\big|_{E_{\bm,\beta}} +
Z^{(\bm,\beta)}_2-\Pi_{\tilde \tR}\left(-\Delta\big|_{E_{\bm,\beta}} +
Z^{(\bm,\beta)}_2\right)\Pi_{\tilde \tR}\right]\ .
	\end{split}  
\end{equation}

  By Proposition \ref{pro:linear}, the operator in square bracket is
  diagonal, so we include it in diag$(\lambda_{3,k}^{(\bm,\beta)}
  )$. Now, $A$ is a self-adjoint operator and is also a perturbation of
$-{\Pi_{\tilde{\tR}}} \Delta\big|_{E_{\bm,\beta}} {\Pi_{\tilde{\tR}}}$ with norm bounded by a constant
depending on $V$ only. It follows that its eigenvalues fulfill the
first estimate in  \eqref{diag.48.1}. Furthermore there exists a unitary (in $L^2$)
transformation diagonalizing such  operator $A$ and acting as the identity on $\Pi_{\tilde{\tR}}^\bot L^2$. This unitary
transformation is $\cU_3^{(\bm,\beta)}$. We remark that since it acts
in a nontrivial way only on a finite dimensional block, it {leaves invariant the operator in square brackets in \eqref{eq.square.bra} and it} has the
property that $\cU_3^{(\bm,\beta)}-\Id\in\OPS^{-\infty}$.
The bound on the $\fl$ norm is a consequence of the fact that the
space $\R^{\tilde \tR}$ has dimension proportional to $\tilde \tR$.

The bound on the Sobolev norms is
based on the fact that the Sobolev norms are equivalent to the norms
given by
$$
\left\|z\right\|^2_{A^n}:=\langle z;A^{n}z\rangle_{\ell^0{(E_{\bm, \beta})}} {+ \| \Pi_{\tilde{\tR}}^\bot z\|^2_{\ell^s(E_{\bm, \beta})} }
$$
with integer $n$ and interpolation theory.
We now prove that such an equivalence implies the bound on the Sobolev
norms of $\cU_3^{(\bm,\beta)}$. Indeed, denote by $\Lambda$ the
diagonal matrix with the eigenvalues of $A$ on the diagonal, then we
have (by the fact that $A$ is a bounded perturbation of the
Laplacian),
$$
\langle z;\Lambda^sz\rangle_{\ell^0{(E_{\bm, \beta})}}\simeq \left\|{\Pi_{\tilde{\tR}}} z\right\|^2_{\ell^s{(E_{\bm, \beta})}}\ .
$$
Remark also that one has
$(\cU_3^{(\bm,\beta)})^*A^s\cU_3^{(\bm,\beta)}=\Lambda^s$, so that 
$$
\begin{aligned}
	\left\| z\right\|^2_{\ell^s} & \simeq \langle z;\Lambda^s z \rangle_{\ell^0{(E_{\bm, \beta})}} {+ \|\Pi_{\tilde{\tR} } z\|^2_{\ell^s(E_{\bm, \beta})}}\\
	& =\langle
	\umkd_3 z;A^s\umkd_3 z\rangle_{\ell^0} {+ \|\Pi_{\tilde{\tR} } z\|^2_{\ell^s(E_{\bm, \beta})}} \\
	&=\left\| \umkd_3 z \right\|^2_{A^s}
	\simeq \left\| \umkd_3 z\right\|^2_{\ell^s{(E_{\bm, \beta})} } \ ,
\end{aligned}
$$
from which one sees that $\left\| \umkd_3 z\right\|_{\ell^s{(E_{\bm, \beta})}}\lesssim
\left\| z\right\|_{\ell^s{(E_{\bm, \beta})}}$ and also that the inverse of $\umkd_3$ is
bounded as a map from $\ell^s{(E_{\bm, \beta})}$ to itself.
\qed

In order to first block and then diagonalize the 1-d operators
\eqref{diag.44}, we apply the results of the Appendix \ref{block.diagonalizzo}.

First, for $s\geq 0$, {$\bm \in \Z^2_{CP}$ and $\beta \in \cS_\bm$} we define the space $\HS {= \HS_{\bm, \beta}}$ of the Hilbert Schmidt operators
from $\ell^{-s}(E_{\bm, \beta})$ to $\ell^s(E_{\bm, \beta})$, namely the operators $ R$ such that $$ \left\| R\right\|^2_{\HS }:=\sum_{i,j \in \Z }\langle
i  {+ \kappa_\beta} \rangle^{2s}|R_{{n_{\bm}(i, \beta)\, n_{\bm}(j, \beta)} }|^2\langle j {+ \kappa_\beta} \rangle^{2s}<\infty\ .
$$
Then remark that, by the definition of
$R_{3,\tilde \tR}^{(\bm,\beta)}$ and Corollary \ref{cor.smo}, one has 
\begin{equation}
  \label{diag.47}
\left\| R_{3,\tilde \tR}^{(\bm,\beta)}\right\|_{\HS }\leq\frac{C}{{\tilde \tR}^{N-1}}
  \end{equation}
for some constant $C$ independent of $\bm,\beta$. Then we have to
define the clusters in such a way that the condition \eqref{block.7}
is satisfied.

We define $\cC_0:=\left\{k\ :\ |k|\leq \tilde \tR \right\}$ and
\begin{equation}
  \label{block.10}
  \cC_n:=
\left\{
\begin{matrix}
  \left\{ n\right\}\cup\{-n\} &\text{if} &\kappa_\beta\in[0,1/2)
    \\
    \left\{n \right\}\cap\left\{-(n+1)\right\} &\text{if} &\kappa_\beta\in[1/2,1)).
\end{matrix}
\right.
\end{equation}

\begin{lemma}
  \label{diag.43.1}
There exists $\tilde \tR_*$ independent of $\bm,\beta$ s.t., for $\tilde \tR\geq \tilde \tR_*$ and
for all $\bm\in
\Z^2_{CP}$ and all $\beta\in\cS_{\bm}$, there exists a unitary in
$\ell^2(E_{\bm,\beta})$ 
transformation $\cU^{(\bm,\beta)}_4$ such that 
\begin{equation}
  \label{diag.44.1}
({\cU_4^{(\bm,\beta)}})^{-1}\left(\mathrm{diag}(\lambda_{3,k}^{(\bm,\beta)})
  + R_{3,\tilde \tR}^{(\bm,\beta)}\right){\cU_3^{(\bm,\beta)}} =\mathrm{diag}(\lambda_{3,k}^{(\bm,\beta)})+D^{(\bm,\beta)},
 \end{equation}
where
$D^{(\bm,\beta)}\in \HS$, is block diagonal with respect to the partition $\cC_n$,
the operator ${\cU_4^{(\bm,\beta)}}=\Id+U_4^{(\bm,\beta)}$
and $U_4^{(\bm,\beta)}\in\HS$ and 
\begin{equation}
  \label{stimaHS}
\left\| D^{(\bm,\beta)}\right\|_{\HS}\lesssim \frac{1}{{\tilde \tR}^{N-1}}\ ,\quad \left\|
U_4^{(\bm,\beta)}\right\|_{\HS}\lesssim \frac{1}{{\tilde \tR}^{N-1}}\ .
\end{equation}
\end{lemma}
\proof 
Just apply the Lemma \ref{block.4} to reduce to a block
diagonal matrix. One has just to remark that, by the definition of the
spectrum \eqref{diag.46.1}, the spectral separation among the clusters
is ensured. \qed

\begin{remark}
  \label{HS.s}
In the above statement the parameter $s$ is arbitrary, therefore one
gets that for any $N'$ the matrix elements
$(U_4^{(\bm,\beta)})_{k_1,k_2}$ of $U_4^{(\bm,\beta)}$ fulfill
$$
\left|(U_4^{(\bm,\beta)})_{k_1,k_2}\right|\lesssim
\frac{1}{|k|^{N'}|k_1|^{N'}}\ \Longrightarrow \ \left|(U_4^{(\bm,\beta)})_{k_1,k_2}\right|\lesssim
\frac{1}{|k-k_1|^{N''}}\ .
$$
In particular it follows that, if one defines an operator $U_4$ as
the direct product of the operators $U_4^{(\bm,\beta)}$, one has that
its matrix elements $(U_4)_{n_1,n_2}:=\langle e^{\im
  n_1x};U_4e^{\im n_2x}\rangle$ satisfy
\begin{equation}
  \label{U4.cecade}
\left|(U_4)_{n_1,n_2}\right|\lesssim
\frac{1}{1+\left|n_1-n_2\right|^{N''}}\ .
  \end{equation}
\end{remark}

Finally we diagonalize $D$. {\it This is the only transformation which
breaks the pseudodifferential structure of the diagonalizing
transformation.} This is due to the fact that, for $n\not=0$ the
elements of the block $\cC_n$ (see \eqref{block.10}) are arbitrarily far from each other.

\begin{corollary}
  \label{FD}
There exists a block diagonal (with respect to the partition $\cC_n$) unitary transformation
$\cV^{(\bm,\beta)}_5$ with the property that
\begin{equation}
  \label{diag.44.2}
({\cV_5^{(\bm,\beta)}})^{-1}\left(\mathrm{diag}(\lambda_{3,k}^{(\bm,\beta)})
  + D^{(\bm,\beta)}\right){\cV_5^{(\bm,\beta)}} =\mathrm{diag}(\lambda_{5,k}^{(\bm,\beta)}),
 \end{equation}
where
\begin{align}
\label{diag.46.2}
\lambda_{5,k}^{(\bm,\beta)}&=\left|\bm\right|^2\left|k+\kappa_{\beta}\right|^2+\left|\beta\right|^2 +\nu_5^{(\bm.\beta)}(k)
  \\
\label{diag.48}
|\nu_5^{(\bm,\beta)}(k)|&\leq \left\{
\begin{matrix}
2C(V) & \text{for} & |k|\leq {\tilde \tR}
\\
\frac{2C(V)}{|k|} & \text{for} & |k|> {\tilde \tR}.
\end{matrix}
\right.
\end{align}
Furthermore one has $\left\|\cV^{(\bm,\beta)}_5
\right\|_{\cB(\fl,\fl)}\lesssim \sqrt{{\tilde \tR}}$, $\left\|\cV^{(\bm,\beta)}_5
\right\|_{\cB(H^s,H^s)}\lesssim 1$.  
\end{corollary}
\proof We diagonalize the blocks of $\mathrm{diag}(\lambda_{3,k}^{(\bm,\beta)})
  + D^{(\bm,\beta)}$. Remark that the first block has dimension $\tilde \tR$
while all the others have dimension 2. Therefore one can use a unitary
$L^2$ matrix to diagonalize each block and then proceed as in the
proof of Lemma \ref{diag.43} to get the estimates on the norm of
$\cV^{(\bm,\beta)}_5 $.  \qed 

\begin{remark}
  \label{v5}
The operator $\cV^{(\bm,\beta)}_5$ decomposes as the product of two
operators  $\cV^{(\bm,\beta)}_{5,1}$ and $\cV^{(\bm,\beta)}_{5,2}$. The operator $\cV_{5,1}^{(\bm, \beta)}$ acts non-trivially only on a finite dimensional block and
thus satisfies $\cV^{(\bm,\beta)}_{5,1}-\Id\in\OPS^{-\infty}$, and
$\cV^{(\bm, \beta)}_{5,2}$ only couples pairs of different sites. 
\end{remark}

Thus, using the above unitary operators to define operators on
$\ell^2(\Z^2)$ which act in a diagonal way with respect to the
partition $\cP$ (cf. Definition \ref{partition}), we get Theorem \ref{diag}.

Finally we give the proof of Corollary \ref{stimefl1}.

\begin{proof}[Proof of Corollary \ref{stimefl1}] First remark that, since $R$ is bounded, $L$ is selfadjoint,
therefore $e^{\im Lt}$ is unitary and conserves the $L^2$ norm. In a
space of dimension of order $K^2$ like $\Pi_{K}L^2$ the $\ell^1$ norm
is controlled by a constant times $K$ the $\ell^2$ norm, therefore
\eqref{minore} holds. To prove \eqref{maggiore}, we first use
Corollary \ref{cor.smo} to ensure that
provided $N'$ is large enough, one has that
$$
\left\|\Pi^{>K}R\right\|_{\HS }\ ,\
\left\|R\Pi^{>K}\right\|_{\HS }\lesssim\frac{1}{K^N}    \ . 
$$
Thus using the Duhamel formula, we get
\begin{equation*}
\Pi^{> K}e^{\im Lt}z=\Pi^{> K}e^{\im{D} t}z+\int _0^t\Pi^{>
  K}e^{\im{D}(t-s)} R e^{\im Ls}z ds,
  \end{equation*}
from which
\begin{align*}
\left\|\Pi^{> K}e^{\im Lt}z\right\|_{\fl}&\lesssim \left\|\Pi^{>K}z\right\|_{\fl}+
\int_0^t\left\|\Pi^{>K}R\right\|_{\HS }\left\|e^{\im Ls}z \right\|_{L^2}ds
\\
&\lesssim
\left\|\Pi^{>K}z\right\|_{\fl}+
\int_0^t\frac{1}{K^N}\left\|z \right\|_{\fl}ds\lesssim
\left(1+\frac{t}{K^N}\right)\left\|z\right\|_{\fl} \ .
\end{align*}
To prove \eqref{tutte} simply, for any $t$ choose $K:=t^{1/N}$ {with $N = \lceil \epsilon^{-1} \rceil$} and use
the estimate \eqref{minore} for low modes and the estimate
\eqref{maggiore} for the others. \end{proof}

\section{Construction of the set $\Lambda$}
\label{sec:LambdaSet}

The second step in the proofs of Theorems \ref{thm:main} and
\ref{thm:main:smalllarge} consists in constructing a set
$\Lambda\subset\ZZ^2$ of a very particular form which allows to
capture resonant interactions which lead to growth of Sobolev norms.

To construct this set we follow \cite{CKSTT}. However we have to
modify the construction to get  $\Lambda\subset E^{(0)}$, where
$E^{(0)}$ is the set of the nonresonant modes in partition $\cP$
(cf. Definition \ref{partition}). We recall that $E^{0}$ is
constructed by eliminating from $\Z^2$ a ball centered at the origin and
the parabolae $\para_\bm$ (c.f. \eqref{sm}) intersected with the points
such that \eqref{setn} holds. 

To describe $\Lambda$, we  first explain the combinatorial properties that we require it to satisfy. The set $\Lambda\subset\ZZ^2$ can be decomposed as the disjoint union of generations $\Lambda_i$ as
\[
{\Lambda}={\Lambda}_1\cup\dots\cup {\Lambda}_N.
\]
We say that a quartet $({n}_1, {n}_2, {n}_3, {n}_4)$ is a
\emph{nuclear family} if ${n}_1, {n}_3\in {\Lambda}_i$ and ${n}_2,
     {n}_4\in {\Lambda}_{i+1}$ for some $i=1, \dots, N-1$ and they
     form a non-degenerate rectangle, namely a rectangle for which all
     sides have positive length. We shall first construct a set with the following properties, which were considered in \cite{CKSTT}:
\begin{itemize}
\item[$(P1)$] (Closure): If ${n}_1, {n}_2, {n}_3\in{\Lambda}$ are three vertices of a rectangle then the fourth vertex belongs to ${\Lambda}$ too.
\item[$(P2)$] (Existence and uniqueness of spouse and children): For each $1\le i\le N-1$  and every ${n}_1\in{\Lambda}_i$ there exists a unique spouse ${n}_3\in {\Lambda}_i$ and unique (up to trivial permutations) children ${n}_2, {n}_4\in{\Lambda}_{i+1}$ such that $({n}_1, {n}_2, {n}_3, {n}_4)$ is a nuclear family in ${\Lambda}$.
\item[$(P3)$] (Existence and uniqueness of parents and sibling): For each $1\le i\le N-1$  and every ${n}_2\in{\Lambda}_{i+1}$ there exists a unique sibling ${n}_4\in{\Lambda}_{i+1}$ and unique (up to trivial permutations) parents ${n}_1, {n}_3\in{\Lambda}_{i}$ such that $({n}_1, {n}_2, {n}_3, {n}_4)$ is a nuclear family in ${\Lambda}$.
\item[$(P4)$] (Non-degeneracy): A sibling of any mode $n$ is never equal to its spouse.
\item[$(P5)$] (Faithfulness): Apart from nuclear families, ${\Lambda}$ contains no other rectangles.
\item[$(P6)$] If four points in ${\Lambda}$ satisfy
  ${n}_1-{n}_2+{n}_3-{n}_4=0$ either they are a nuclear family or the relation is trivial
  (namely  $n_1=n_2$ or $n_1=n_4$). 
\end{itemize}

The next theorem provides a set $\Lambda$ which satisfies these combinatorial properties and also  more quantitative ones.

We introduce the following notation,
\begin{equation}\label{def:annulus}
 \cD(r,R)=\{n\in \ZZ^2:r\leq|n|\leq R\}.
\end{equation}


\begin{theorem}\label{thm:LambdaSet}
Fix any $s\neq 1$, $\de\in (0,1)$, $\mu\in (0,1)$ such that $\mu\leq (1-\de)/2$ and  ${\nu}>0$ small. Then, there exists $M_0\gg1$,  $A_0\gg 1$  such that, for any $M\geq M_0$ and $A\geq A_0$, the following is true.

For any $N\gg 1$,  there exists a set  $\Lambda\subset \Z^2$ with
\[
\Lambda:={\Lambda}_1\cup\dots\cup{\Lambda}_N,
\]
which satisfies $(P1)$-$(P6)$ and also
\begin{equation}\label{def:GrowthLambda}
\begin{split}
	\frac{\sum_{n\in\Lambda_{N-1}}|{n}|^{2s}}{\sum_{n\in\Lambda_3} |{n}|^{2s}}&\geq \frac{1}{4}\,2^{(s-1)(N-4)}\qquad \text{for}\,\, s>1\\
	\frac{\sum_{n\in\Lambda_{N-1}}|{n}|^{2s}}{\sum_{n\in\Lambda_3} |{n}|^{2s}}&\geq\frac{1}{4}\,2^{(1-s)(N-4)}\qquad \text{for}\,\, s\in(0,1).
\end{split}
\end{equation}
and
\begin{equation}
  \label{4.3}
  \frac{\sum_{{n}\in\Lambda_{j}}|{n}|^{2s}}{\sum_{{n}\in\Lambda_i} |{n}|^{2s}}\lesssim\,e^{sN}\qquad \text{for any}\quad 1\le i, j\le N.
\end{equation}
Moreover, it has the following properties.
\begin{itemize}
\item[(i)] There exists  $C=C(\eta,\zeta)$ independent of $N$ and  $q=q(N,\eta,\zeta)\in\mathbb{N}$   satisfying
\begin{equation}\label{def:q}
 e^{A^N}\leq q \leq e^{2(1+{\nu})A^N}
\end{equation}
 such that
 \begin{equation}\label{def:AnnulusLambda}
  \Lambda\subset \cD\left(C^{-1} q^{1+M},C3^N q^{1+M} \right),
 \end{equation}
namely $\Lambda$ is contained in an annulus of minor radius
   $C^{-1} q^{1+M}$ and major radius $C3^N q^{1+M}$.
 
\item[(ii)] There exists a vector  $v\in\ZZ^2$  satisfying
\[
 |v|\leq C q^{\de(1+M)}
\]
such that
 \begin{equation}\label{def:LambdaLattice}
  n-v\in q^M\ZZ\times q^M\ZZ \qquad \text{for all} \quad n\in \Lambda.
\end{equation}
\item[(iii)]  $\Lambda\subset E^{(0)}$ where $E^{(0)}$ is the  sets of
  nonresonant modes introduced in \eqref{Ej}.
\item[(iv)]  For any $n_1,n_2,n_3\in\Lambda$,
\[
 |n_1+n_2-n_3|\gtrsim q^{1+M}.
\]
\item[(v)] For any $n_1\not=n_2\in\Lambda$,
	\[
	|(n_1-n_2)\cdot n_1|\gtrsim q^{2(1+M)}
	\]
	and
	\[
	|n_1\cdot n_2|=\left||n_1+n_2|^2-|n_1-n_2|^2\right|\gtrsim q^{2(1+M)}.
	\]
\item[(vi)] For any $n_1\not=n_2\in\Lambda$,
\[
\left||n_1|^2-|n_2|^2\right|\gtrsim q^{2(1+M)}.
\]
\end{itemize}
\end{theorem}

We devote Section \ref{sec:LambdaIteam:2} to prove this theorem.
\begin{remark}
The set $\Lambda$ with $s\in (0,1)$ is significantly different from
that of the case  $s>1$, since in latter case one has forward cascade
(energy will be pushed to high modes) whereas in the former
one has to prove a backward cascade (energy is pushed to lower modes).
\end{remark}

\begin{remark}
The condition $(v)$ above can be rephrased as follows. Take any rectangle $n_1,n_2,n_3,n_4\in\ZZ^2$ such that two of those modes are in $\Lambda$ and two modes do not belong to $\Lambda$. Then, all four satisfy
\[
|n_i|\gtrsim 3^{-N} q^{1+M},\quad i=1,2,3,4.
\]
\end{remark}

We devote the rest of this section to prove this theorem.
\subsection{Proof of Theorem \ref{thm:LambdaSet}}\label{sec:LambdaIteam:2}

We construct the  set $\Lambda$ suitably modifying the construction in  \cite{CKSTT}, \cite{Guardia14}, \cite{GuardiaHP16} and \cite{guardia2018strong}.

We first state the theorem in \cite{GuardiaHP16} (with some additional statements from \cite{Guardia14}), which is more quantitative than the original one in \cite{CKSTT}. Then, we show how to modify (by dilation and translation) the obtained set so that we can ensure that the modified one does not intersect the resonant parabolas.

To state the result and  throughout this section, we identify $\ZZ^2$ with $\ZZ[\im]$. We also define the ball
\[
 \cB(z,r)=\{n\in \ZZ^2:|n-z|\leq r\}.
\]

\begin{theorem}\label{thm:Iteam}
Fix any $s\neq 1$, ${\nu}>0$ small and $0\ll\zeta\ll \eta\ll 1$. Then,
there exists $A\gg 1$  such that for any $N\gg 1$,  there exists
a set  $\Lambda^{(0)}\subset \Z^2$
with
\[
\Lambda^{(0)}:={\Lambda}_1^{(0)}\cup\dots\cup{\Lambda}_N^{(0)}
\]
which satisfies $(P1)$-$(P6)$ and also {\eqref{def:GrowthLambda}, \eqref{4.3}}.

Moreover there exists  $C=C(\eta,\zeta)$ independent of $N$ and  $q=q(N,\eta,\zeta)\in\N$   satisfying
\[
 e^{A^N}\leq q \leq e^{2(1+{\nu})A^N}
\]
 such that
 \begin{equation}\label{def:LambdaLocation}
  \Lambda\subset \cD\left(C^{-1} q,C3^N q \right).
 \end{equation}
  Furthermore, we can ensure the following.
  Consider the balls
\begin{equation}\label{def:balls:Lambda}
 \begin{split}
  B_0&=\cB(q \eta,q\zeta)\\
  B_{n,m}&=\cB(q\eta+q \im ^n(1+\im)^m,q\zeta),\qquad 0\leq n+m \leq N.
 \end{split}
\end{equation}
Then,
\begin{equation}\label{def:Lambda:BallInclusion}
 \Lambda^{(0)}\subset B_0\cup\bigcup_{0\leq n+m \leq N}B_{n,m}
\end{equation}
and the modes in $\Lambda^{(0)}$ satisfy the following properties
which are just the properties (iii)-(vi) of Theorem
  \ref{thm:LambdaSet} with $q^{1+M}$ replaced by $q$,
\begin{itemize}
\item[(A)] For any $n_1,n_2,n_3\in\Lambda^{(0)}$,
\[
 |n_1+n_2-n_3|\gtrsim q.
\]
\item[(B)] For any $n_1,n_2\in\Lambda^{(0)}$,
\[
|(n_1-n_2)\cdot n_1|\gtrsim q^2
\]
and
\[
|n_1\cdot n_2|=\left||n_1+n_2|-|n_1-n_2|^2\right|\gtrsim q^2.
\]
\item[(C)] For any $n_1,n_2\in\Lambda^{(0)}$,
\[
\left||n_1|^2-|n_2|^2\right|\gtrsim q^{2}.
\]

\end{itemize}
\end{theorem}

The proof of this theorem is given in \cite{GuardiaHP16} for $s>1$
(see also \cite{guardia2018strong}, which includes the case
$s\in(0,1)$). Note that the properties
\eqref{def:Lambda:BallInclusion} and $(B)$ are not stated in these
papers. However, \eqref{def:Lambda:BallInclusion} is a direct
consequence of the proof and \cite{Guardia14} contains the proof that
one can also impose that $\Lambda$ satisfies $(B)$. The proof for
$(C)$ is completely analogous.

The set $\Lambda^{(0)}$ constructed in Theorem \ref{thm:Iteam} may
intersect the set $E^{(1)}$ formed by the parabolas $\para_\bm$
defined in \eqref{E1} (with
sufficiently small $\bm$).
Now we
modify it to avoid them. We do that in two
steps. First we dilate $\Lambda^{(0)}$. This dilation will be crucial to estimate certain small divisors in Lemma \ref{lemma:smalldivisors}. Then, we translate the so obtained set
in order to leave the parabolas $\cP_\bm$. Since the modes are chosen large enough,
by construction, $\Lambda$ does not intersect the set $E^{(2)}$ in
\eqref{E0}.

First we remark that, by \eqref{def:Lambda:BallInclusion} the
arguments of the points in $\Lambda^{(0)}$ are close to the angles
$k\frac{\pi}{4}$, $k=0,...,7$. Precisely one has the following.

\begin{lemma}\label{lemma:LambdaArguments}
There exists $C,\eta_0,\zeta_0>0$ such that, for $0<\eta<\eta_0$ and $0<\zeta<\zeta_0\eta$, 
the points in the set  $\Lambda^{(0)}$ satisfy
\[
 \arg(n)\in \II\subset\TT
\]
where
\begin{equation}\label{def:angleintervals}
\II=\bigcup_{k=0\ldots 7}\left[k\frac{\pi}{4}-C\left(\eta+\zeta+
 \frac{\zeta}{\eta}\right), k\frac{\pi}{4}+C\left(\eta+\zeta+
 \frac{\zeta}{\eta}\right)\right].
\end{equation}
\end{lemma}

Then we have the following.
\begin{remark}
 \label{lemmelemme}
Let $n=(n_1,n_2)\in\Z^2$ then there exists $\bm\in \Z^2_{CP}$ with
$\left|\bm\right|\leq \left| n\right|$ such that {one has
  $n\cdot \bm=0$} and defining $n'=q^M n$, $M\in\NN$, one {also }has
\begin{equation}
  \label{lemmegiusto}
n'\cdot\bm=0\ .
  \end{equation}
Indeed, if $n_1$ and $n_2$ are coprimes one simply defines
$\bm:=(-n_2,n_1)$, otherwise one defines $\bm$ as the corresponding
simplified 
vector in $\Z^2_{CP}$.

In particular, recalling \eqref{def:LambdaLocation}, it follows that defining
\[
\Lambda^{(1)}:=\left\{q^Mn:n\in\Lambda^{(0)}\right\},
\]
one has
\begin{equation}
	\label{1dentro}
	\Lambda^{(1)}\subset \bigcup_{\bm\in \cM}\para_{\bm}\ ,\quad
	\cM:=\left\{\bm\in\Z^2_{CP}\ :\ \left|\bm\right|\leq
	C3^Nq\ ,\ \arg\bm\in \cI\right\}.
\end{equation}
\end{remark}

We now want to translate the set $\Lambda^{(0)}$ along 
{ a direction $\alpha$} which is transverse to all the parabolae $ {\para}_\bm$ in  \eqref{sm}, in
order to move its points outside the resonant set $E^{(1)}$. {We need to determine both in what direction $\alpha$ we want to translate $\Lambda^{(0)}$, and by what amount. Concerning the direction, we can choose any angle $\alpha$ that corresponds to a line spanned by integers and is not contained in the set $\cI$ in \eqref{def:angleintervals}. We choose $\alpha = \arctan{2}$.  To make precise by what amount we want to translate $\Lambda^{(0)}$}, given $\bm\in\Z^2_{CP}$ and $\bx\in\R^2$ we define
\begin{align*}
\bx^{\parallel}:=\frac{\bx\cdot\bm}{\left|\bm\right|^2}\bm \ ,\quad
\bx^{\perp}:=\bx-\bx^{\parallel}\ .
\\
\para_\bm^E:=\left\{\bx\in\R^2\ :\ \left|\bx^\parallel\right|\leq
3\left|\bx^\perp\right|^{{\delta}}\right\}\ ,
\end{align*}
so that $\para_\bm\subset(\para_\bm^E\cap\Z^2)$.

\begin{lemma}\label{lemma:Parabolas:width}
There exists $C>0$ with the following property. Let $n\in\Lambda^{(1)}$ and
$\bm\in\Z^2_{CP}$ be such that $\bm\cdot n=0$. 
  Then, the intersection between $\para_\bm^E$ and the line with slope $\beta=\pi/8$ containing $n$ is a segment $\la$ with length
  \begin{equation}
    \label{length}
 \mathrm{length}(\la)\leq C\left| n\right|^\delta\ .
    \end{equation}
\end{lemma}
\proof First remark that by \eqref{def:angleintervals} $\arg n$ is
close to $k\pi/4$ for some $k$. Thus also $\arg\bm$ is close to
$k\pi/4$ for some $k$. Let {$\check\alpha:=\alpha-\arg \bm$}. Then
$|\check\alpha|>\check\alpha_0$ for some positive $\check\alpha_0$ independent of
$n\in\Lambda^{(0)}$. Since the inequality defining $\para_\bm^E$ and
\eqref{length} are invariant by rotation, we rotate the axes in such a
way that $\bm$ coincides with the $x$ axis. Denote $\bx=(x,y)$ then
$\bx\in\para_\bm^E$ is equivalent to $|x|\leq 3|y|^\delta$, while the
equation of the segment $\lambda$ becomes $(\left|
n\right|+t\cos\check\alpha,t\sin\check\alpha)$ with
$$
|t\sin\check\alpha|\leq 3(\left|n\right|+|t\cos\check\alpha|)^\delta\ ,
$$
which, as far as $\left|n\right|\geq|t\cos\check\alpha|$, is implied by
$$
|t\sin\check\alpha|\leq 3(2\left|n\right|)^\delta\ .
$$
Since $\check\alpha$ is bounded away from zero this implies $|t|\leq C|n|^\delta$
and the thesis.\qed

Since $\Lambda^{(1)}\subset B_{C3^Nq^{1+M}}$, we are now interested in
studying the structure of $E^{(1)}\cap B_{C'3^Nq^{1+M}}$ with some
$C'\geq C$. Since $\left|\beta(n,\bm)\right|\leq\left|n\right|$, we have
\begin{equation}
  \label{le conto}
E^{(1)}\cap B_{C'3^Nq^{1+M}}\subset \bigcup_{{\bm\in\Z^2_{CP}}\atop
  |\bm|\leq (C'3^Nq^{1+M})^\mu}  \para_\bm\ .
  \end{equation}

\begin{lemma}\label{lemma:Parabolas:gaps}
There
exists a constant $C''>0$ with the following properties. Take
$n\in\Lambda^{(1)}$ and let $\bm\in\Z^2_{CP}$ be the vector
constructed in Remark \ref{lemmelemme} namely such that $\bm\cdot n=0$. Let
$\ell$ be the line  with slope {$\alpha = \arctan{2}$} passing through
$n$. Then, the distance $d$ between $n$ and the intersection of $\ell$
with the axis of any of the parabolas intersecting the set
\begin{equation}
  \label{extended}
(E^{(1)}\cap B_{C'3^Nq^{1+M}})\setminus \para_\bm
  \end{equation}
is bounded below from
\begin{equation}
  \label{distanze}
d\geq \frac{|n|}{C''3^{2N\mu}q^{2(1+M)\mu}}\ .
  \end{equation}
Therefore, if $q$ is large enough, the distance
along $\ell$ between $\para_\bm^E$ and any extended parabola of the
set \eqref{extended} is bounded below by $(2C'' 3^{N\mu}q^{2(1+M)\mu})^{-1}$.
\end{lemma}
\begin{proof} Just remark that the triangle formed by the origin $O$, $n$
and the intersection above has an angle $\phi$ at the origin which is
estimated from below by equation \eqref{angoli.1} which gives
$$
|\sin\phi|\geq \frac{1}{(C'3^Nq^{1+M})^{2\mu}}\ .
$$ The angle $\check\alpha$ between $\bm^\perp$ and $\ell$ is strictly
positive as proved in the proof of Lemma
\ref{lemma:Parabolas:width}. So we can apply the Law of  sines
to this triangle getting
$$
d=\left|n\right|\frac{\sin\phi}{\sin(\phi+\check\alpha)}\simeq
\left|n\right| \frac{\phi}{\sin\check\alpha}\geq
\frac{\left|n\right|}{C''3^{2N\mu}q^{2(1+M)\mu}}\ . 
$$
To prove the estimate of the distance between the parabolas remark
that, since Lemma \ref{lemma:Parabolas:width} also applies to parabolas with
$\bm'$ close to $\bm$ which are those in which we are interested, the
distance between two nearby parabolas is bounded by $d-
C\left|n\right|^\delta$, which is of the order of $d$ provided $\mu<(1-\delta)/2$.
\end{proof}

\begin{proof}[End of the proof of Theorem \ref{thm:LambdaSet}]
We now want to translate $\Lambda^{(1)}$ by a vector $v$ with
direction close to $\pi/8$, so long that $\forall n\in\Lambda^{(1)}$,
$n+v$ exit the parabola to which $n$ belongs, but does not enter any
other parabola. Quantitatively it must fulfill
\begin{equation}
  \label{scelgo.v}
\left| v\right|\geq
C\sup_{n\in\Lambda^{(1)}}\left|n\right|^\delta\ ,\quad
\left|v\right|\leq
\frac{1}{C''}\inf_{n\in\Lambda^{(1)}}\frac{\left|n\right|}{3^{2N\mu}q^{2(1+M)\mu}}\ , 
\end{equation}
which are compatible if
\begin{equation}
  \label{ricordami}
3^{N(\delta+2\mu)}\lesssim q^{(1+M)(1-(2\mu+\delta))}\ ,
\end{equation}
which in turn are true provided $\mu<(1-\delta)/2$ and $q$ is large
enough. So we choose such a $v$ and define
\[
 \Lambda=\left\{n+v:n\in\Lambda^{(1)}\right\}
\]
which satisfies all hypotheses of Theorem \ref{thm:LambdaSet}. Indeed,
by construction now the points in $\Lambda$ do not belong to
parabolas. The conditions $(P1)-(P6)$ are invariant by dilation and
translation so the fact that were satisfied by $\Lambda^{(0)}$ (see
Theorem \ref{thm:Iteam}) implies that they are satisfied by
$\Lambda$. The condition \eqref{def:GrowthLambda}
is invariant under scaling but not invariant by translation. However,
since the size of the translation vector is much smaller than the
modes in $\La^{(1)}$, it is still satisfied by the translated set.
Conditions \eqref{def:Lambda:BallInclusion} and $(A)$, $(B)$ and $(C)$
 scale in a trivial way and remain true (up to modifying
universal constants) after translation (since the translation vector
is small compared to the size of the modes in $\Lambda^{(1)}$). This
implies that $\Lambda$ satisfies \eqref{def:AnnulusLambda} and
properties $(iv)$, $(v)$ and $(vi)$. The property $(iii)$, as already
explained, is satisfied by construction. This completes the proof of
Theorem \ref{thm:LambdaSet}.
\end{proof}


\section{Analysis of the quartic terms in the Hamiltonian}\label{sec:QuarticHam}

We now analyze 
\begin{equation}\label{def:H4cal}
\HH_4(\psi) :=H_4(\cU\psi)\,,
\end{equation}
 where $H_4$ is the Hamiltonian
introduced in \eqref{def:H2H4} and $\cU$ the linear transformation
introduced in Theorem \ref{diag}.

We start by a detailed analysis of the structure of the
transformed Hamiltonian.

First we introduce a splitting
between modes in $\Lambda$ and modes outside $\Lambda$.
We  define the projector $\Pi_\Lambda$ as the projector on modes with
index in $\Lambda$ and $\Pi^\bot:=\Id-\Pi_\Lambda$.
We also define
\begin{equation}
  \label{def:HighLowQuartic}
\psi_\Lambda :=\Pi_{\Lambda}\psi\qquad\text{ and }\qquad\psi^\bot :=\Pi^\bot\psi\ 
\end{equation}
and remark that the operator $\cV$ introduced in Theorem \ref{diag} is the identity on $\psi_\Lambda$.

First we prove the following lemma.

\begin{lemma}
  \label{alto-basso}
  One has
  \begin{equation}
    \label{alto1}
\cH_4(\psi)=H_4(\cU\psi)=H_4(\Pi^\bot \cU\psi^\bot +\psi_\Lambda)+H_{4,OPS}(\psi)\ ,
  \end{equation}
  where $H_{4,OPS}$ is such that
  \begin{equation}
    \label{62}
\left\|X_{H_{4,OPS}}(\psi)\right\|_{\fl}\lesssim
\frac{\left\|\psi\right\|^3_{\fl}}{q^{(1+M)\delta}}\ . 
  \end{equation}
\end{lemma}
\proof Write $H_4(\cU\psi)=H_4(\cU\psi^\bot+\cU\psi_\Lambda)$; since
$X_H=-\im\nabla H$ for any function $H$, we compute
\begin{align}
  \nonumber
\Pi_\Lambda \nabla H_4(\cU\psi)&=\Pi_\Lambda \nabla_{\psi_\Lambda }
\left[H_4(\cU\psi^\bot +\cU\psi_\Lambda )\right]= \Pi_\Lambda  \cU^*\left[\nabla H_4
  \right] (\cU\psi^\bot +\cU\psi_\Lambda )
\\
\nonumber
&=\Pi_\Lambda  (\cV^*+\cV^*U^*)   \left[\nabla H_4
  \right] (\cU\psi^\bot +\cV\psi_\Lambda +U\cV\psi_\Lambda )
\\
\label{65}
&=\Pi_\Lambda   \left[\nabla H_4
  \right] (\cU\psi^\bot +\psi_\Lambda +U\psi_\Lambda )+  \Pi_\Lambda U^*   \left[\nabla H_4
  \right] (\cU\psi^\bot +\psi_\Lambda +U\psi_\Lambda )\ .
\end{align}
To estimate the last term remark that 
we have
\begin{align*}
  \left\|\Pi_\Lambda U^* \right\|_{B(\fl;\fl)}
\lesssim \frac{1}{q^{(1+M)\delta}}\left\|U^*
\right\|_{B(\fl;\fl^\delta)}
\lesssim\frac{1}{q^{(1+M)\delta}},
\end{align*}
where we used the property that $U$ (and thus also $U^*$) is $\delta$
smoothing in the scale of spaces $\fl^s$ (see Theorem \ref{diag}), then one immediately has
that the last term of \eqref{65} fulfills the estimate
\eqref{62}.

We now analyze the first term of \eqref{65}. We exploit the fact that
$\nabla H_4$ is a polynomial of third order, so that there exists a
trilinear {symmetric} map $X$ such that $\nabla H_4(\psi)=X(\psi,\psi,\psi)$. One has
\begin{align*}
[\nabla H_4](\cU\psi^\bot + \psi_\Lambda + U \psi_\Lambda)=& [\nabla
  H_4](\cU\psi^\bot +\psi_\Lambda )+
[\nabla
  H_4](U\psi_\Lambda )
\\
&+3X(\cU\psi^\bot +\psi_\Lambda ,
U\psi_\Lambda ,U\psi_\Lambda ) \\
& +3X(\cU\psi^\bot +\psi_\Lambda ,\cU\psi^\bot +\psi_\Lambda 
,U\psi_\Lambda )\ .
\end{align*}
We estimate the last term. One has
\begin{align*}
\left\|X(\cU\psi^\bot +\psi_\Lambda ,\cU\psi^\bot +\psi_\Lambda 
,U\psi_\Lambda )\right\|_{\fl}& \lesssim
\left\|\cU\psi^\bot +\psi_\Lambda \right\|_{\fl}^2  \left\|U\psi_\Lambda \right\|_{\fl}
\\
&\lesssim
\left\|\psi\right\|^2_{\fl}\left\|\psi_\Lambda \right\|_{\fl^{-\delta}}\lesssim\frac{1}{q^{(1+M)\delta}}\left\|\psi\right\|^2_{\fl}\left\|\psi_\Lambda \right\|_{\fl}
\ .
\end{align*}
Proceeding in the same way for the other terms, we have that
$$
\Pi_\Lambda \left(\nabla H_4(\cU\psi)\right)=\Pi_\Lambda [\nabla H_4](\cU\psi^\bot+\psi_\Lambda )+\mathrm{h.o.t.}
$$
where we denote by $\mathrm{h.o.t.}$ terms fulfilling the estimate \eqref{62}.

We still have to approximate $\cU\psi^\bot$ with $\Pi^\bot\cU\psi^\bot$. This
is done by remarking that
\[
\cU\psi^\bot-\Pi^\bot\cU\psi^\bot=\Pi_\Lambda (\Id+U)\cV\psi^\bot=\Pi_\Lambda U\cV\psi^\bot,
\]
which is estimated as follows
\[
\left\|\Pi_\Lambda U\cV\psi^\bot \right\|_{\fl}\leq
\frac{1}{q^{(1+M)\delta}}\left\|U\cV\psi^\bot\right\|_{\fl^{-\delta}}\lesssim \frac{1}{q^{(1+M)\delta}}\left\|\cV\psi^\bot\right\|_{\fl} \lesssim\frac{1}{q^{(1+M)\delta}}\left\|\psi^\bot\right\|_{\fl}.
\]
Now
we remark that
$$
\Pi_\Lambda\left(\nabla
H_4(\Pi^\bot\cU \psi^\bot+\psi_\Lambda  )\right)=\nabla_{\psi_\Lambda }\left[H_4(\Pi^\bot\cU\psi^\bot+\psi_\Lambda )\right]
.
$$
Proceeding in the same way for the $\psi^\bot$ component one gets the
thesis.
 \qed

We now decompose $H_4$ in terms of different degree of  homogeneity in
$\psi_\Lambda$. We write the corresponding result in the form of lemma
to which we will make reference. The proof is just Lagrange estimate
of the remainder of the Taylor expansion.

\begin{lemma}
	\label{opsresto.4}
Let $\cU$ be as in Theorem \ref{diag}.
	Then, $\cH_4$ in \eqref{def:H4cal} can be written as 
	\[
\cH_4(\psi)= H_{4,0}(\psi)+H_{3,1}(\psi)+H_{2,2}(\psi)+H_{\geq
  3}(\psi)+H_{4,OPS}(\psi)\ , 
	\]
where
\begin{itemize}
\item  $H_{4,0}(\psi)=H_{4}(\psi_\Lambda)$,
\item  $H_{4,OPS}$ is the Hamiltonian introduced in Lemma \ref{alto-basso} and satisfies \eqref{62}, \item  $H_{3,1}$ and $H_{2,2}$ are defined as
\begin{equation}\label{h31.h22}
\begin{split}
H_{3,1}(\psi)&=	d_{\psi}H_4(\psi_{\Lambda})
\Pi^\bot\cU\psi^\bot
\\
H_{2,2}&= \frac{1}{2}d^2_{\psi}H_4(\psi_{\Lambda})
[\Pi^\bot\cU\psi^\bot ,\Pi^\bot\cU\psi^\bot],
\end{split}
\end{equation}
\item  $H_{\geq3}$ satisfies
\[
		\left\|X_{H_{\geq3}}(\psi)\right\|_{\fl}\lesssim\left\|\psi\right\|_{\fl}\left\|\psi^\bot\right\|_{\fl}^2.
\]
\end{itemize}
\end{lemma}
We remark that, in view of the explicit expression of $H_4$,
c.f. \eqref{def:H2H4}, one has that $H_{2,2}$ (which is the most delicate
term) has the structure

\begin{equation}\label{H22}
\begin{aligned}
	H_{2,2}(\psi) &= 2 \Re \sum_{m_3,m_4\in \Lambda^c\ ,\  n\in
		S^{+,-}_2}\psi_{n_1}\bar\psi_{n_2}\cU_{n_3,m_3}\psi_{m_3}\overline{
		\cU_{n_4,m_4}\psi_{m_4}}\\
		& + \Re \sum_{m_3,m_4\in \Lambda^c\ ,\  n\in
		S_2^{+,+}}\psi_{n_1} \psi_{n_2}\overline{\cU_{n_3,m_3}\psi_{m_3}}\overline{
		\cU_{n_4,m_4}\psi_{m_4}}\,,
\end{aligned}
\end{equation}
where the sets $S_2^{+,+}, S_2^{+,-}$ are defined by
\begin{equation}
	\label{s2.pm}
	\begin{gathered}
	S^{+,-}_2:=\left\{n=(n_1,n_2,n_3,n_4) : n_1,n_2\in\Lambda\ , \ n_3,n_4\in\Lambda^c \ , \
	n_1-n_2+n_3-n_4=0\right\}\,,\\
	S^{+,+}_2:=\left\{n=(n_1,n_2,n_3,n_4) : n_1,n_2\in\Lambda\ , \ n_3,n_4\in\Lambda^c\ , \
	n_1+n_2-n_3-n_4=0\right\}\,.
	\end{gathered}
	\end{equation}

Actually we need a further decomposition of the remainder term.  To
this end {\bf we fix $\alpha\in(0,1)$} and decompose
$$
\psi^\bot=\psi_\low+\psi_\high
$$
where $\psi_\low$ has only modes with
$\left|n\right|\leq q^\alpha$ ($\low$ stands for low modes) and $\psi_\high$ has only modes with
$\left|n\right|> q^\alpha$ ($\high$ stands for high modes). Let $\Pi_\low$ and $\Pi_\high$ be the
corresponding projectors. Then we have the following simple lemma.

\begin{lemma}
  \label{decomponi}
 Take $\alpha\in (0,1)$. One has
\begin{equation}
  \label{separo}
  \Pi^\bot\cU\Pi^\bot=T+
  \Pi_\high\cV\Pi_\high+\cO\left(\frac{1}{q^{\alpha\delta}}\right)\ ,
\end{equation}
where
\begin{equation}\label{def:T}  T=\Pi_\low\cU\Pi_\low+\Pi_\low\cV\Pi_\high+\Pi_\high\cV\Pi_\low
\end{equation}
and the $\cO$ term is meant as a linear bounded operator on $\fl$.
\end{lemma}
\proof  Remark that
$$
\Pi^\bot\cU\Pi^\bot=\Pi_\low\cU\Pi_\low+\Pi_\low(1+U)\cV\Pi_\high+\Pi_\high(1+U)\cV\Pi_\low
+\Pi_\high(1+U)\cV\Pi_\high \ .
$$
Then
exploiting that, by Theorem \ref{diag},
$$
\left\|U\cV\Pi_\high\right\|_{B(\fl,\fl)},\left\|\Pi_\high U\right\|_{B(\fl,\fl)}\lesssim\frac{1}{q^{\alpha\delta}}\ , 
$$
the thesis immediately follows.

\begin{remark}
  \label{deco.imp}
The matrix elements $T_{n_1,n_2}$ of $T$ are non-vanishing only if both
$|n_1|,|n_2|\lesssim q^\alpha$. This is obvious for the first term, for
the other two recall that $\cV$ is diagonal with respect to the
partition in Definition \ref{partition} whose elements contain indexes all of the
same order of magnitude. Similarly the matrix elements of
$\Pi_\high\cV\Pi_\high$ are non vanishing only if both $|n_1|,|n_2|\gtrsim
q^\alpha$.
\end{remark}

Lemma \ref{decomponi} (together with Theorem \ref{diag}) allows to rewrite $\cH_4$ in \eqref{def:H4cal} as 
\[
\cH_4(\psi)= H_{4,0}(\psi)+H_{3,1}(\psi)+H_{2,2}^0(\psi)+H_{2,2}^1(\psi)+H_{\geq
	3}(\psi)+H_{4,OPS}(\psi)\ , 
\]
where $H_4$ and  $H_{3,1}$ is the Hamiltonian introduced in \eqref{def:H2H4} and Lemma \ref{opsresto.4}, $H_{4,OPS}(\psi)$ satisfies \eqref{62} (although is different from that in Lemma \ref{alto-basso}) and $H_{2,2}^0(\psi)$ and $H_{2,2}^1$ are defined as 
\begin{equation}\label{def:H2210}
	\begin{aligned}
		H^0_{2,2} &= \frac{1}{2}d^2_{\psi}H_4(\psi_{\Lambda})
		[\cV\psi_\high ,\cV\psi_\high]\\
		& = 2 \Re \sum_{\substack{m_3,m_4\in \Lambda^c\ ,\  n\in
				S^{+,-}_2\\ |m_3|,|m_4|,|n_3|,|n_4|>q^\alpha}}\psi_{n_1}\bar\psi_{n_2}\VV_{n_3,m_3}\psi_{m_3}\overline{
			\VV_{n_4,m_4}\psi_{m_4}}\\
		& \quad + \Re \sum_{\substack{m_3,m_4\in \Lambda^c\ ,\  n\in
				S^{+,+}_2\\ |m_3|,|m_4|,|n_3|,|n_4|>q^\alpha}}\psi_{n_1} \psi_{n_2}\overline{\VV_{n_3,m_3}\psi_{m_3}} \overline{
			\VV_{n_4,m_4}\psi_{m_4}}\,,\\
			H_{2,2}^1&= \frac{1}{2}d^2_{\psi}H_4(\psi_{\Lambda})
			[ T \psi, \VV\psi_{\high}]+\frac{1}{2}d^2_{\psi}H_4(\psi_{\Lambda})
			[ \VV\psi_{\high}, T\psi] +\frac{1}{2}d^2_{\psi}H_4(\psi_{\Lambda})
			[T \psi, T\psi ]\,,
	\end{aligned}
\end{equation}
where $S_2^{+,\pm}$ are the sets in \eqref{s2.pm}.
The Hamiltonian $H^1_{2,2}$ consists of the part of $H_{2,2}$
  whose nonresonant part can be eliminated via normal form theory (the
  corresponding denominators will be proved to be large), while
  $H^0_{2,2}$ cannot be eliminated by normal form theory since the
  corresponding denominators can be small.

  We also remark that the Hamiltonian  $H_{2,2}^1$ can certainly be also written in terms of Fourier coefficients, but it will be not needed. On the contrary, the particular form of $H_{2,2}^0$ will play a more significant role in Section \ref{sec:NormalForm}.

\section{Birkhoff normal form and Gauge transform}\label{sec:NormalForm}

\subsection{Statement of the normal form lemma.}
Consider the Hamiltonian {\eqref{eq:energy}}  after the linear
transformation provided by Theorem \ref{diag} and the analysis of the
quartic terms stated in Lemma \ref{opsresto.4}. It is of the form
\begin{equation}\label{def:HafterLinearChange}
\HH=\LL+\RRR_0+\HH_4,
\end{equation}
where $\LL$ is the quadratic Hamiltonian 
\[
\LL(\psi)=\sum_{n\in\mathbb Z^2}\lambda_n |\psi_n|^2,
\]
$\RRR_0$ is the Hamiltonian with Hamiltonian vector field $X_{\RRR_0}=R$ (see Theorem \ref{diag}) and $\HH_4=H_4\circ\UU$ (see Lemma \ref{opsresto.4}) .

We devote this section to perform a partial Birkhoff normal form of
the Hamiltonian $\HH$ and a Gauge transformation in order to obtain a
Hamiltonian in which the dynamics on $\Lambda$ is essentially
decoupled from the dynamics outside $\Lambda$. We remark that the
Gauge transformation can be avoided by passing to the Hamiltonian
system obtained by reducing the phase space taking into account Gauge
invariance.

We carry out the normal form procedure in the space $\fl$ (see \eqref{def:Fourierells}).
For $\eta>0$ we denote by
\[
B(\eta):=\left\{  \psi\colon \Z^2\to \mathbb{C} : \| \psi\|_{\fl}<\eta \right\}.
\]
Moreover, recalling the definition of the Hamiltonian $H^{0}_{2,2}$ in \eqref{def:H2210} and of the sets $S_2^{+, \pm}$ in \eqref{s2.pm}, the average of the Hamiltonian $ H_{2,2}^0$ is given by
$$
\langle H_{2,2}^0 \rangle = \sum_{n \in S_2^{+,-}, n_1 = n_2, \atop   m_3, m_4 \in \Lambda^c, |m_3|,|m_4|,|n_3| >q^\alpha } |\psi_{n_1}|^2 \cV_{n_3, m_3} \psi_{m_3} \overline{\cV_{n_3, m_4} \psi_{m_4}}\,.
$$
while
we define
\begin{align}
	\label{H20}
	\tilde  H_{2,2}^0(\psi):= & H_{2,2}^0(\psi)-\langle  H_{2,2}^0\rangle(\psi)\\
	=&\sum_{\substack{m_3,m_4\in \Lambda^c\ ,\  n\in
			S_2^{+, -}, n_1\neq n_2\\ |m_3|,|m_4|,|n_3|,|n_4|>q^\alpha}}\psi_{n_1}\bar\psi_{n_2}\VV_{n_3,m_3}\psi_{m_3}\overline{
		\VV_{n_4,m_4}\psi_{m_4}}\,,  \nonumber\\
		& + \Re \sum_{\substack{m_3,m_4\in \Lambda^c\ ,\  n\in
				S^{+,+}_2\\ |m_3|,|m_4|,|n_3|,|n_4|>q^\alpha}}\psi_{n_1} \psi_{n_2}\overline{\VV_{n_3,m_3}\psi_{m_3}} \overline{
			\VV_{n_4,m_4}\psi_{m_4}}\,, \nonumber
\end{align}
Note that $\tilde{H}^0_{2,2}$, as $H^{0}_{2,2}$, is independent of $\psi_\low$ and  it is a quadratic
form both in $\psi_\high$ and in $\psi_\Lambda$ with a smooth vector
field, therefore it satisfies
\begin{align}
	\label{pilambda}
	\left\|\Pi_\Lambda \nabla \tilde{H}^0_{2,2}(\psi)\right\|_{\fl}\lesssim
	\left\|\psi_\Lambda\right\|_{\fl}\left\|\psi_\high\right\|_{\fl}^2\ ,
	\\
	\label{pi2}
	\left\|\Pi_\high \nabla \tilde{H}^0_{2,2}(\psi)\right\|_{\fl}\lesssim
	\left\|\psi_\Lambda\right\|^2_{\fl}\left\|\psi_\high\right\|_{\fl}\ .
\end{align}
\begin{theorem}\label{theo:BNF}
	There exists $\eta_*>0$ and, for any $\eta\in (0,\eta_*)$,
	an analytic canonical transformation $\cT: B(\eta)\to B(2\eta)$ satisfying
	\begin{equation}
		\label{cano}
		\|\cT(\psi)-\psi\|_{\fl}\lesssim \frac{1}{q^{2}}\|\psi\|_{\fl}^3,
	\end{equation}
	and a Gauge transformation $\cG$ with the following properties.\\
	
	$(i)$ There exists a Hamiltonian of the form 
	\begin{equation}
		\label{Hfinale}
		\widehat{\HH}=\LL+\RRR_0+H_\Lambda+ \tilde{H}^0_{2,2}
		+\RRR_1\ ,
	\end{equation}
	where
	\begin{align}
		\label{HLambda}
		H_\Lambda (\psi) := H_4(\psi_\Lambda)-\left\|\psi_{\Lambda}\right\|^4_{L^2}\,,
	\end{align}
 $\tilde{H}^0_{2,2}$ is the Hamiltonian defined in \eqref{H20}, and 
	\begin{equation}
		\label{sti.r1}
		\left\|X_{\RRR_1}(\psi)\right\|_{\fl}\lesssim \frac{\|\psi\|_{\fl}^3}{q^{\alpha\delta }}+\|\psi\|_{\fl}^5\,
	\end{equation}
	such that, if $\psi(t)\in\ B(\eta)$ is a solution of
	the Hamilton equations of \eqref{Hfinale}, then
	$$
	\tilde \psi(t):=\cT(\cG(\psi(t)))
	$$
	solves the Hamilton equations of \eqref{def:HafterLinearChange}.\\
	$(ii)$ One
	has
	\begin{equation}
		\label{gauge.eq.1}
		\cG(\psi(t)):=e^{-\im\int_0^t\|\psi_{\Lambda}(s)\|^2 ds} \psi(t) \ ,
	\end{equation}
	so that, in particular the Fourier coefficients fulfill
	\begin{equation}
		\label{fou.equal}
		\left|\left(  \cG(\psi(t))\right)_{n}\right|^2:=\left|\psi_n(t)\right|^2
		\ ,\qquad\forall n\in\Z^2\ .
	\end{equation}
\end{theorem}

\begin{remark}
  \label{inverto}
The inverse of $\cT$ also fulfills the estimate \eqref{cano} and the
inverse of $\cG$ has the same structure.    
\end{remark}

\begin{remark}
  \label{gauge.no}
The Gauge transformation is equivalent to the restriction to the
surface of constant $L^2$ norm which is possible due to the Gauge
invariance of the system.
\end{remark}

\begin{remark}
  \label{proof.BNF}
{The main difficulty in proving this theorem is due to the fact
  that after the linear normalizing transformation, the Hamiltonian
  contains monomials with non\-va\-nishing momentum. Nevertheless, due to
  the pseudodifferential nature of $U$ (see Theorem \ref{diag}), the Hamiltonian still has some
  localization property. A similar property was already exploited in
  several papers in this field, starting from \cite{Bambusi031}. Here, the
  situation is slightly different since actually due to the presence
  of the transformation $\cV$ there are also some monomials with large
  momentum and large coefficients. However, this is not a problem, since the
  number of such monomials is always under control. Concretely we
  do this by introducing suitable classes of functions and a norm for
  functions of these classes that also allows to control the norm of
  their vector field (see \eqref{poly.nonhomo},
  \eqref{def:normVF} below).}
\end{remark}

The rest of the section is devoted to the proof of this theorem. It has two steps. First in Section \ref{BNF.subsect} we perform the Birkhoff Normal Form and, then, in Section \ref{sec:gauge}, we carry out the gauge transformation.

\subsection{The Birkhoff normal form}\label{BNF.subsect}

First we state the Birkhoff normal form theorem. 

\begin{proposition}\label{prop:BNF} 
There exists $\eta>0$ and a change of coordinates $\cT: B(\eta)\to
B(2\eta)$ satisfying \eqref{cano}
such that the Hamiltonian  $ \wt\HH=\HH\circ\cT$
is of the form
\begin{equation}\label{def:Htilde}
  \wt\HH=\LL+\RRR_0+H_{4,0}+\tilde H^0_{2,2}+\left\langle H_{2,2}\right\rangle+\RRR_1
\end{equation}
where $\tilde{H}^0_{2,2}$ is defined in \eqref{H20},
\begin{equation}
    \label{media}
\left\langle H_{2,2}\right\rangle(\psi):= \sum_{n_1\in\Lambda, n_2,m_3,m_4\in \Lambda^c}\psi_{n_1}\bar\psi_{n_1}\cU_{n_2,m_3}\psi_{m_3}\overline{
	\cU_{n_2,m_4}\psi_{m_4}},
  \end{equation}
and $\RRR_1$ satisfies \eqref{sti.r1}.
\end{proposition}
Note that, as already done for $H^0_{2,2}$, by average of the Hamiltonian $ H_{2,2}$  we denote the monomials such that the two modes in $\Lambda$ are equal. We devote the rest of the subsection to prove Proposition \ref{prop:BNF}.

\subsubsection{Analytical properties}

First we need to analyze further the analytic structure of the Hamiltonian after the
pseudodifferential transformation. We first introduce some notations.

For $n\in\Z^2$, we denote by $\psi_n^+:=\psi_n$ the components of
$\psi$ and by $\psi_n^-:=\bar \psi_n$ the components of $\bar\psi$. We
will also write $(\psi,\bar\psi)=(\psi_n^\sigma)_{{n\in\Z^2\atop
    \sigma\in\pm1}}$. Then, given a homogeneous polynomial of degree
$d+1$, we write
\begin{equation}
  \label{poly.homo}
F(\psi)=\sum_{{n\in(\Z^2)^{d+1}\atop \sigma\in(\pm)^{d+1}}}F_{n,\sigma}\psi_n^\sigma
  \end{equation}
where, if $n=(n_1,\ldots,n_{d+1})$ and
$\sigma=(\sigma_1,...,\sigma_{d+1})$, we denote
$$
\psi_n^\sigma:=\prod_{i=1}^{d+1}\psi_{n_i}^{\sigma_i}\ .
$$
We define the norm
\begin{equation}
	\label{poly.nonhomo}
|F|_N:=\sup_{n,\sigma}|F_{n,\sigma}| \langle\sigma\cdot n\rangle^{N}\ , \qquad \langle \sigma\cdot n\rangle=1+|\sigma\cdot n|,
\end{equation}
where $\Z^2\ni\sigma\cdot n:=\sum_{i=1}^{d+1}\sigma_in_i$.

\begin{lemma}
\label{primadiV2}
Let $F$ be a polynomial of zero momentum, namely such that   
$$
F(\psi)=\sum_{(n,\sigma):\sigma\cdot n=0}F_{n,\sigma}\psi_n^\sigma\ ,
$$
and define
\begin{equation}
  \label{Gpsi}
G(\psi):=F((\Id+U)\cV_1\psi)\ ,
\end{equation}
with $U$ and $\cV_1$ defined in Lemma \ref{diag}. Then, for all $N>2$ one has $|G|_N<\infty$.
\end{lemma}
\proof Denote by $A:= (\Id+U)\cV_1$. Remark its matrix elements
fulfill
\begin{equation}
  \label{decado.A}
\left|A_{n_1,n_2}\right|\leq\frac{C_{N}}{1+|n_1-n_2|^{N}}\ ,
\end{equation}
and then one has that the coefficients $G_{m,\sigma}$ of $G$ are given by
\begin{equation}
  \label{coefG}
G_{m,\sigma}=\sum_{n:\sigma\cdot
  n=0}F_{n,\sigma}\sum_{m_1,...,m_{d+1}}A^{\sigma_1}_{n_1,m_1}...A^{\sigma_{d+1}}_{n_{d+1},m_{d+1}}\ ,
\end{equation}
where $A^{+}_{n_i,m_i}:=A_{n_i,m_i}$, while $A^{-}_{n_i,m_i}:=\bar
A_{n_i,m_i}$.  Now we have
\begin{equation}
\left|G_{m,\sigma}\right|\leq \left|F\right|_{{\ell^\infty}}\sum_{\sigma\cdot
  n=0}\sum_{m_1,...,m_{d+1}}\frac{1}{\langle n_1-m_1
  \rangle^N...\langle n_{d+1}-m_{d+1} \rangle^N}\ ,
\end{equation}
where $\left|F\right|_{{\ell^\infty}}$ denotes the sup of the
  coefficients $F_{n,\sigma}$.  Moreover,
$$
\left|\sigma\cdot m\right|\leq \left|\sigma\cdot
n\right|+\left|\sigma\cdot (m-n)\right|=\left|\sigma\cdot
(m-n)\right|\leq
\left|n_1-m_1\right|+...+\left|n_{d+1}-m_{d+1}\right|\ .
$$
Therefore,
\begin{align*}
&\left|G_{m,\sigma}\right|\langle\sigma\cdot m\rangle^N\lesssim \left|F\right|_{\ell^\infty}
\sum_{\sigma\cdot n=0} \frac{\langle\sigma\cdot m\rangle^{N}}{ \langle n_1-m_1
  \rangle^N...\langle n_{d+1}-m_{d+1} \rangle^N }
\\
&\lesssim\left|F\right|_{\ell^\infty} \sum_{\sigma\cdot n=0} \frac{\langle
  n_1-m_1\rangle^{N}+...+ \langle
  n_{d+1}-m_{d+1}\rangle^{N}}{ \langle n_1-m_1
  \rangle^N...\langle n_{d+1}-m_{d+1} \rangle^N }
\\
&\lesssim\left|F\right|_{\ell^\infty} \left(\sum_{\sigma\cdot n=0} \frac{1}{ \langle n_2-m_2
  \rangle^N...\langle n_{d+1}-m_{d+1} \rangle^N }+...+\sum_{\sigma\cdot n=0} \frac{1}{ \langle n_1-m_1
  \rangle^N...\langle n_{d}-m_{d} \rangle^N }     \right)\ .
\end{align*}
Now, by the restriction $\sigma\cdot n=0$ each sum is only over $d$
indexes, for example the first one is over $n_2$, $n_3$,...,$n_{d+1}$
and thus it converges provided $N> 2$. \qed

The last transformation $\cV_2$ pushes the Hamiltonian out of this class
of polynomials with coefficients decreasing with momentum. For this
reason we have to define a new class. To this end we first define an
equivalence class in $\Z^2$: we say that
\begin{equation}\label{another.partition}
 n_1\sim n_2 \qquad \Longleftrightarrow \qquad (\cV_2)_{n_1,n_2}\not=0\,.
\end{equation}
Each equivalence class is composed
by at most two elements satisfying \eqref{uguali}.
We denote by $[n]\equiv E_n$ the equivalence
class of $n$ induced by $\sim $.

Now, for a homogeneous polynomial of degree $d+1$ of the form \eqref{poly.homo},
we define the norm
\begin{equation}\label{def:normVF}
\bral F\brar=\sup_{n,\sigma}\left\{|F_{n,\sigma}| \inf_{n_1'\in [n_1],\ldots,n_{d+1}'\in [n_{d+1}]}\langle\sigma\cdot n'\rangle^{N}\right\}.
\end{equation}

In Lemma \ref{lem:vfestimate} below we will show that each Hamiltonian
function belonging to this class has a smooth vector field.

As a consequence of Lemma \ref{primadiV2} we immediately have the following
result.
\begin{lemma}
  \label{dopoV2}
  Let $\cH_4(\psi):= H_4(\cU\psi)$, where $H_4$ is the Hamiltonian introduced in \eqref{def:H2H4} and $\cU$ the linear transformation introduced in Theorem \ref{diag}. Then one has
  \begin{equation}
    \label{sonobella}
\bral \cH_4\brar\lesssim 1\ .
    \end{equation}
\end{lemma}

In order to prove Proposition \ref{prop:BNF} it is enough to deal with
Hamiltonian functions of the form
\begin{equation}
  \label{son.quattro}
F(\psi)=\sum_{n_1,n_2,n_3,n_4 \in\ZZ^2}
F_{n_1,n_2,n_3,n_4}\psi_{n_1}\bar\psi_{n_2}\psi_{n_3}\bar\psi_{n_4}\ ,
\end{equation}
for which $\sigma\cdot n=n_1-n_2+n_3-n_4$, {namely polynomials
  of degree 4}. 

We now state and prove the following  lemma.
\begin{lemma}\label{lem:vfestimate}
There exists a constant $C$ such that for any homogeneous  polynomial
$F$ of the form \eqref{son.quattro}, one has 
\[
\| X_F(\psi) \|_{\fl }\leq C   \bral F \brar \| \psi\|_{\fl }^3\ .
\]
\end{lemma}
\begin{proof}
Let us denote $X=X_F$. The $m$ component of the vector field is given
by 
\[
X_m =2\sum_{n_1,n_2, n_3\in\ZZ^2}F_{n_1,n_2, n_3,m }\psi_{n_1}\bar\psi_{n_2}\psi_{n_3}
\]
(the coefficients are invariant under permutations).
Then,
\[
 \|X(\psi)\|_{\fl }\leq 2\sum_{n_1,n_2,n_3,n_4\in\ZZ^2}|F_{n_1,n_2,n_3,n_4}||\psi_{n_1}||\psi_{n_2}| |\psi_{n_3}|.
\]
By the definition of the norm
\[
 \|X(\psi)\|_{\fl }\leq 2\bral F\brar \sum_{n_1,n_2,n_3, n_{4}\in\ZZ^2}\frac{1}{\langle\sigma\cdot n^*\rangle^N}|\psi_{n_1}||\psi_{n_2}||\psi_{n_{3}}|,
\]
where $n^*=(n_1^*,n_2^*, n_3^*,n_{4}^*)$  is the value where the infimum in the definition of the norm \eqref{def:normVF} is attained. Note that $n_i^*=n_i^*(n_1,n_2, n_3,n_4)$ {and that each $n_i$ varies in the equivalence class $E_{n_i}$ defined by \eqref{another.partition}}.

Now we prove that, for fixed $n_1,n_2,n_3$,
\[
Y=\sum_{n_4} \frac{1}{\langle\sigma\cdot n^*\rangle^N}\leq C,
\]
for some universal constant $C>0$. To this end, we split the sum in
$n_4$ as sum over the different elements of the partition induced by the equivalence classes $\{ E_k\}_{k \in \Z^2}$ of
\eqref{another.partition}, and the sum of $n_4\in E_k$. {Since all
the terms of the sum are positive we have}
\[
\sum_{n_4} =\sum_{E_k}\sum_{n_4\in E_k}\leq {\sum_{E_k}}\sum_{n_4\in E_k}\sum_{n_1'\in [n_1],\ldots,n_3'\in [n_3]}
\]
Now, 
\[
\sum_{n_1'\in [n_1],\ldots,n_3'\in [n_3], n_4\in E_k}\frac{1}{\langle\sigma\cdot n^*\rangle^N}\leq \frac{2^{4}}{\langle\sigma\cdot n^*\rangle^N},
\]
where we have used that each equivalence class in the partition has at most $2$ elements.

Then, we can conclude
\[
Y\leq 2^{4}\sum_{E_k}\frac{1}{\langle\sigma\cdot n^*\rangle^N}\leq 2^{4}\sum_{n_4^*\in \ZZ^2}\frac{1}{\langle\sigma\cdot n^*)\rangle^N}\leq C
\]
for a suitable universal constant.
\end{proof}

\subsubsection{Small denominators}

To perform the normal form we also estimate the small divisors associated to the monomials in $H_{3,1}$ and $H^{{1}}_{2,2}-\langle H^{{1}}_{2,2}\rangle $ that will removed through the normal form.

\begin{lemma}\label{lemma:smalldivisors}
The Hamiltonians $H_{3,1}$ and $H_{2,2}^1-\langle H_{2,2}^1\rangle$ can be written as
\begin{gather}
	H_{3,1}(\psi) = \sum_{j_1, j_2, j_3, j_4 \in \Z^2} A_{j_1, j_2, j_3, j_4} \psi_{j_1} \bar{\psi}_{j_2} \psi_{j_3} \bar{\psi}_{j_4} + \mathcal{R}_{3,1}(\psi)\,, \\
	H_{2,2}^1 - \langle H_{2,2}^1 \rangle = \sum_{j_1, j_2, j_3, j_4} B_{j_1, j_2, j_3, j_4}  \psi_{j_1} \bar{\psi}_{j_2} \psi_{j_3} \bar{\psi}_{j_4}\,,
\end{gather}
where $\mathcal{R}_{3,1}$ has a Hamiltonian vector field satisfying
\begin{equation}\label{stima.3.1}
	\|X_{\mathcal{R}_{3,1}}(\psi)\|_{\fl} \lesssim \frac{\|\psi\|_{\fl}^3}{q^{\alpha \delta}}
\end{equation}
and the small divisors
\[
C_{j_1 j_2 j_3 j_4}:=\left|\lambda_{j_1}-\lambda_{j_2}+\lambda_{j_3}-\lambda_{j_4}\right|
\]
satisfy
\[
 C_{j_1 j_2 j_3 j_4}\gtrsim  q^{2M}.
\]
for all $(j_1, j_2, j_3, j_4)$ such that $A_{j_1, j_2, j_3, j_4} \neq
0$ or $B_{j_1, j_2, j_3, j_4} \neq 0$, with a non written constant
independent of $j_1,j_2,j_3,j_4$.
\end{lemma}
\proof We begin by analyzing $H_{3,1}$. Recalling the definition \eqref{h31.h22} of $H_{3,1}$ and using the decomposition \eqref{separo}, one gets
$$
H_{3,1}(\psi)=dH_4(\psi_\Lambda) \Pi_\high\cV\Pi_\high\psi+ dH_4(\psi_\Lambda) T\psi+\cR_{3,1}(\psi)\,,
$$
where $T$ is the operator introduced in \eqref{def:T} and $\cR_{3,1}$ satisfies \eqref{stima.3.1}.
Then we remark that actually $dH_4(\psi_\Lambda) T\equiv 0$: this is a consequence of the property
$(iv)$ of Theorem \ref{thm:LambdaSet} of the set $\Lambda$. Indeed, consider
the matrix elements $T_{n_1, n_2}$ of $T$: as observed in Remark \ref{deco.imp}, $T_{n_1, n_2}$ is different
from zero only if $|n_1| + |n_2| \lesssim q^\alpha$, but by $(iv)$ the corresponding
term in the Hamiltonian $dH_4(\psi_\Lambda) T \psi$ is different from zero only if $|n_1|\gtrsim q^{(1+M)}\gg
q^\alpha$  (recall that $\alpha\in (0,1)$, see Lemma \ref{decomponi}).

We are now ready to analyze the denominators involved in the remaining
term $dH_4(\psi_\Lambda) \Pi_\high\cV\Pi_\high\psi$. As a first step we,  analyze
\[
C^0_{n_1n_2n_3n_4}=\left||n_1|^2-|n_2|^2+|n_3|^2-|n_4|^2\right|.
\]

 Without loss of generality we can assume that $n_1,n_2,n_3\in
 \Lambda$ and $n_4\not\in\Lambda$. Moreover, by the above discussion $n_4$ satisfies $|n_4|\gtrsim q^\alpha$.

Recall that the operator $\VV$ introduced in Theorem \ref{diag} is block diagonal with respect to the partition introduced in Definition~\ref{part}. We consider two cases, depending on which block in the partition belongs $n_4$.

If $n_4\in E^{(0)}$ (see \eqref{Ej}), the operator $\VV$ is just the identity and therefore the indices $n_1, n_2, n_3, n_4$ satisfy the zero momentum condition
\begin{equation}\label{def:zeromomentum}
n_1-n_2+n_3-n_4=0\,.
\end{equation} 
Note that, by \eqref{def:LambdaLattice}, \eqref{def:zeromomentum} implies that also $n_4$ satisfies
\begin{equation}\label{n4.lattice}
	n_4 - v \in q^M \Z \times q^M \Z.
\end{equation}
Moreover, again by \eqref{def:zeromomentum} and the closure property $(P1)$ of $\Lambda$ (see Theorem \ref{thm:LambdaSet}), we know that the indices $n_1, n_2, n_3, n_4$ cannot form a rectangle, therefore 
$C^0_{n_1n_2n_3n_4}\neq 0$. This implies, by \eqref{def:LambdaLattice} and \eqref{n4.lattice}, that
\[
C^0_{n_1n_2n_3n_4} = |n_1-v|^2 - |n_2 -v|^2 + |n_3 -v|^2 - |n_4 -v|^2 \geq q^{2M}\,.
\]

Now we deal with the case  when $n_4$ belongs to $E^{(1)}$ (see \eqref{E1}).
Let us define
\[
\tilde n_4= n_1-n_2+n_3.
\]
By Theorem \ref{diag}, since $n_4$ and $\tilde n_4$ belong to the same block, they satisfy
\[
|n_4-\tilde n_4|\lesssim |n_4|^\delta.
\]
In particular, since
\[
|\tilde n_4|\lesssim 3^Nq^{1+M},
\]
and $\delta\in (0,1)$, we have that
\[
|n_4|\lesssim 3^Nq^{1+M}.
\]
Now, reasoning as before, the closure property $(P1)$ of $\Lambda$ and \eqref{def:zeromomentum} implies $C^0_{n_1n_2n_3\tilde n_4}\neq 0$, and therefore
\[
C^0_{n_1n_2n_3\tilde n_4}\gtrsim q^{2M}.
\]
Thus,
\[
C^0_{n_1n_2n_3 n_4}\gtrsim C^0_{n_1n_2n_3\tilde n_4}-\left||n_4|^2-|\tilde n_4|^2\right|\gtrsim q^{2M}-3^{2\delta N}q^{2\delta(1+M) }
\]
and we can conclude that $|C^0_{n_1n_2n_3 n_4}|\gtrsim q^{2M}$, which recalling that, by Theorem \ref{diag},
\begin{equation}\label{def:evexp}
	\lambda_{n}=|n|^2+\mathcal{O}(1),
\end{equation}
implies
\[
|C_{n_1n_2n_3 n_4}|\gtrsim  q^{2M}.
\]

Now we estimate the small divisors of the  monomials in
$H_{2,2}^1-\langle H_{2,2}^1\rangle$. To this end, we decompose it as 
$H_{2,2}^1-\langle H_{2,2}^1\rangle=F_1+F_2$
with
\begin{gather*}
	\begin{aligned}
		F_1 & =\frac{1}{2}d^2_{\psi}H_4(\psi_{\Lambda})
	[T\psi, T\psi]\\
	& =2 \Re \sum_{\substack{m_3,m_4\in \Lambda^c\ ,\  n\in
			S_2^{+,+}, n_1\neq n_2\\ |m_3|,|m_4|,|n_3|,|n_4|\lesssim q^\alpha}}\psi_{n_1}\bar\psi_{n_2}T_{n_3,m_3}\psi_{m_3}\overline{
		T_{n_4,m_4}\psi_{m_4}}\\
	&\quad + 2 \Re \sum_{\substack{m_3,m_4\in \Lambda^c\ ,\  n\in
			S_2^{+,-}, n_1\neq n_2\\ |m_3|,|m_4|,|n_3|,|n_4|\lesssim q^\alpha}}\psi_{n_1}\psi_{n_2} \overline{T_{n_3,m_3}\psi_{m_3}} \overline{
		T_{n_4,m_4}\psi_{m_4}}\,,
	\end{aligned}\\
	\begin{aligned}
		F_2=&\frac{1}{2}d^2_{\psi}H_4(\psi_{\Lambda})
	[T\psi, \VV\psi_{\high}]+\frac{1}{2}d^2_{\psi}H_4(\psi_{\Lambda})
	[ \VV\psi_{\high}, T\psi]\\
	=& \,2 \Re \sum_{\substack{m_3,m_4\in \Lambda^c,  n\in
			S_2^{+,+}, n_1\neq n_2\\ |m_3|,|n_3|\lesssim q^\alpha,|n_4|,|m_4|>q^\alpha}}\psi_{n_1}\bar\psi_{n_2}T_{n_3,m_3}\psi_{m_3}\overline{
		\VV_{n_4,m_4}\psi_{m_4}}\\
		&\, + 2 \Re \sum_{\substack{m_3,m_4\in \Lambda^c,  n\in
				S_2^{+,-}, n_1\neq n_2\\ |m_3|,|n_3|\lesssim q^\alpha,|n_4|,|m_4|>q^\alpha}}\psi_{n_1} \psi_{n_2} \overline{T_{n_3,m_3}\psi_{m_3}} \overline{
			\VV_{n_4,m_4}\psi_{m_4}}\\
	&\,+ 2 \Re \sum_{\substack{m_3,m_4\in \Lambda^c,  n\in
			S_2^{+,+}, n_1\neq n_2\\ |m_3|,|n_3|> q^\alpha,|m_4|,|n_4|\lesssim q^\alpha}}\psi_{n_1}\bar\psi_{n_2}\VV_{n_3,m_3}\psi_{m_3}\overline{
		T_{n_4,m_4}\psi_{m_4}}\\
	&\, + 2 \Re \sum_{\substack{m_3,m_4\in \Lambda^c,  n\in
				S_2^{+,-}, n_1\neq n_2\\ |m_3|,|n_3|> q^\alpha,|m_4|,|n_4|\lesssim q^\alpha}}\psi_{n_1} \psi_{n_2} \overline{\VV_{n_3,m_3}\psi_{m_3}}\overline{
			T_{n_4,m_4}\psi_{m_4}}
	\end{aligned}
\end{gather*}
(recall the definition of the sets $S_2^{+, \pm}$ in \eqref{s2.pm}). That is, recalling Remark \ref{deco.imp}, $F_1$ contains the monomials with two low modes out of the set $\Lambda$ and $F_2$ contains one high and one low mode out of $\Lambda$.
We estimate the small divisors $C_{n_1n_2m_3m_4}$ of each of the modes in $F_1$ and $F_2$. 

We take $n_1,n_2\in \Lambda$, which by the very definition of $\langle
H_{2,2}\rangle$ satisfy $n_1\neq n_2$.
By the  properties \eqref{def:AnnulusLambda}
and $(vi)$ of the set $\Lambda$ given in Theorem \ref{thm:LambdaSet}, we have that
\[
\left|\lambda_{n_1}\pm \lambda_{n_2}\right|\gtrsim q^{2M}.
\]

Then, to estimate the small divisors associated to all the monomials
in $F_1$, it is enough to recall that the other two modes in the
monomial are low, namely and $m_3,m_4\not\in \Lambda$ fulfill $|m_3|,|m_4|\lesssim q^\alpha$ and therefore,
\[
C_{n_1,n_2,m_3,m_4} = \left|\lambda_{n_1}\pm \lambda_{n_2}- \lambda_{m_3}\mp  \lambda_{m_4}\right|\gtrsim q^{2M}.
\]

Now, we analyze the small divisors $C_{n_1, n_2, m_3, m_4}$ related to monomials in $F_2$. Let us assume without loss of generality that $n_1,n_2\in
\Lambda$ and $m_3,m_4\not\in \Lambda$ with $|m_3|\lesssim q^\alpha$ and $|m_4|\gtrsim q^\alpha$. 
Recall that, since the sites belong to $S^{+, \pm}$, one of the two zero momentum conditions
\[
\begin{split}
n_1- n_2 + n_3 - n_4&=0\\
n_1+ n_2 - n_3 -  n_4&=0
\end{split}
\]
holds,
and that $ n_3$ also satisfies $|n_3| \lesssim q^\alpha$. Moreover, if $n_4$ is not in a parabola, it satisfies $n_4= m_4$, while if it is in a parabola, the modes may be different but they satisfy $|n_4-m_4|\lesssim |m_4|^\delta$.

As a first step, we look for lower bounds on $C^0_{n_1 n_2 n_3 n_4}$. Using the zero momentum conditions, they can be written as
\[
C^0_{n_1n_2 n_3 n_4}=2\left|(n_1- n_2)\cdot(n_1- n_3)\right| \quad\text{or}\quad C^0_{n_1n_2 n_3 n_4}=2\left|(n_1- n_3)\cdot(n_2- n_3)\right|,
\]
which satisfy, respectively
\[
\begin{split}
C^0_{n_1n_2 n_3  n_4}\geq 2\left|(n_1- n_2)\cdot n_1\right|-2\left|(n_1- n_2)\cdot n_3\right| \\
C^0_{n_1n_2  n_3 n_4}=2\left|n_1\cdot n_2\right|-2\left|(n_1+ n_2)\cdot  n_3\right|-2\left| n_3\cdot n_3\right|.
\end{split}
\]
Now, in either case, by the property $(v)$ that $\Lambda$ satisfies (Theorem \ref{thm:LambdaSet}) and the fact that $|n_1|,|n_2|\lesssim 3^Nq$ and $|n_4|\lesssim q^\alpha$, we have that
\[
C^0_{n_1n_2 n_3  n_4}\gtrsim q^{2M}.
\]
Now, since
\[
|m_3- n_3| \leq |m_3| + |n_3| \lesssim q^\alpha \qquad \text{and}\qquad |m_4- n_4|\lesssim |m_4|^\delta \lesssim 3^{\delta N}q^{\de(1+M)},
\]
we can deduce that
\[
C^0_{n_1n_2n_3n_4}\gtrsim q^{2M}.
\]
Finally, by \eqref{lambda.speck},
\[
C_{n_1n_2n_3n_4}\gtrsim q^{2M}.
\]
\qed

\subsubsection{End of the proof of Proposition \ref{prop:BNF}}
Lemmas \ref{lem:vfestimate}, \ref{opsresto.4} and \ref{lemma:smalldivisors} allow us to perform the partial normal form by the usual Lie method.

By Lemma \ref{lemma:smalldivisors}, we can write the Hamiltonian $H_{3,1} + H_{2,2}^1 - \langle H_{2,2}^1 \rangle$ as
\[
	H_{3,1}(\psi) +	H_{2,2}^1(\psi) - \langle H_{2,2}^1 \rangle (\psi) =\sum_{n_1,\ldots,
		n_4}F_{n}\psi_{n_1}\bar\psi_{n_2}\psi_{n_3}\bar \psi_{n_4} + \mathcal{R}_{3,1}(\psi)\,,
\]
with $F_{n_1,n_2,n_3,n_4} =  A_{n_1,n_2,n_3, n_4}+ B_{n_1,n_2,n_3, n_4}$ and the vector field of $\mathcal{R}_{3,1}$ satisfying \eqref{stima.3.1}.
 Then, defining the Hamiltonian
\[
G(\psi)=\sum_{n_1,\ldots, n_4}\frac{F_{n_1, n_2, n_3, n_4}}{\im (\lambda_{n_1}-\lambda_{n_2}+\lambda_{n_3}-\lambda_{n_4})  }\psi_{n_1}\bar\psi_{n_2}\psi_{n_3}\bar \psi_{n_4},
\]
 Lemmas \ref{opsresto.4} and \ref{lemma:smalldivisors} imply that
\[
  \bral G\brar\lesssim \frac{1}{q^{2M}}.
\]
By construction $G$ satisfies
\[
\{\LL,G\}=- \left(H_{3,1}+H^1_{2,2}-\langle H^1_{2,2}\rangle\right)+\cR_{3,1}\,.
\]
Then, if we denote by $\cT$ the time-1 map of the flow  $\Phi^t_G$ associated to the vector field $X_G$ we have that
\[
\HH\circ \Phi_G=\LL+\RRR_0+H_{4,0}+\langle H_{2,2}\rangle+\tilde H_{2,2}^0+\HH_{\geq 3} +\RRR_1
\]
with
\begin{align}
  \label{bi.20}
\RRR_1=&\LL\circ \cT-\LL-\{\LL,G\}
\\
\label{bi.21}
&+\RRR_0\circ \cT-\RRR_0
\\
\label{bi.22}
&+\sum_{j=0,1}\left(H_{4-j,j}\circ
\cT-H_{4-j,j}\right)+\left(H_{2,2}\circ
\cT-H_{2,2}\right)+\left(\HH_{\geq3}\circ \cT-\HH_{\geq3} \right)
\\
\label{bi.23}
&+H_{4,\OPS}\circ \cT+\cR_{3,1}
\end{align}

In order to estimate the vector fields of the lines
\eqref{bi.20}-\eqref{bi.23} we use the Lemmas 8.1, 8.2, 8.3, 8.5 of
\cite{Bam99} which give
\begin{align}
  \label{bi.31}
  \left\|X_{\eqref{bi.20}}(\psi)\right\|_{\fl }\lesssim \frac{\|\psi\|_{\fl }^5}{q^{2M}}\ ,
  \\
  \label{bi.32}
\left\|X_{\eqref{bi.21}}(\psi)\right\|_{\fl }\lesssim \frac{\|\psi\|_{\fl }^3}{q^{2M}},
\\
  \label{bi.33}
\left\|X_{\eqref{bi.22}}(\psi)\right\|_{\fl }\lesssim \frac{\|\psi\|_{\fl }^3}{q^{2M}}\\
\left\|X_{\eqref{bi.23}}\right\|_{\fl }\lesssim
\frac{\|\psi\|_{\fl }^3}{q^{\alpha\delta}}\ ,
 \end{align}
which immediately gives the estimate of the remainder. Still we
  have to prove the formula \eqref{media}. To this end remark that the second line of the expression of $H_{2,2}$ in \eqref{H22} does not contribute to the average, since the constraints $n_1, n_2 \in \Lambda$ and $m_3, m_4 \in \Lambda^c$ force to have $n_1 \neq m_3$ and $n_1 \neq m_4$, and similarly $n_2 \neq m_3, m_4$.\qed

\subsection{The Gauge transform}\label{sec:gauge}

\begin{lemma}
  \label{media.gauga}
The function $\langle H_{2,2}\rangle$ can be rewritten as
\begin{equation}
  \label{son.bella}
\langle
H_{2,2}\rangle(\psi)=\left\|\psi_\Lambda\right\|_{L^2}^2\left(\left\|\psi\right\|_{L^2}^2-\left\|\psi_\Lambda\right\|_{L^2}^2\right)+
\cR_2\ ,
  \end{equation}
where $\cR_2$ fulfills
\begin{equation}
  \label{resto.4}
\left\|X_{\cR_2}(\psi)\right\|_{\fl}\lesssim
\frac{\left\|\psi\right\|^3_{\fl}}{q^{\alpha\delta}}\ .
  \end{equation}
\end{lemma}

\proof By \eqref{media}, one has
\begin{align}
\langle H_{2,2}\rangle(\psi)=\left(\sum_{n\in\Lambda}\left|\psi_n\right|^2\right)
\sum_{n\in\Lambda^c}\left(\sum_{m_1\in\Lambda^c}\cU_{n,m_1}\psi_{m_1}\right)
\left(  
\sum_{m_2\in\Lambda^c}\overline{
  \cU_{n,m_2}\psi_{m_2}} \right)
\\
=\left\|\psi_\Lambda\right\|^2_{L^2}\left\|\Pi^\bot\cU\psi^\bot \right\|_{L^2}^2\ ,
\end{align}
but we have
\begin{align}
\left\|\Pi^\bot\cU\psi^\bot \right\|^2_{L^2}=\left\|\cU\psi^\bot
\right\|^2_{L^2}-\left\|\Pi_\Lambda\cU\psi^\bot \right\|_{L^2}^2=\left\|\cU\psi^\bot
\right\|^2_{L^2}-\left\|\Pi_\Lambda\psi^\bot
\right\|_{L^2}^2+\mathrm{h.o.t.}
\\
=\left\|\psi^\bot
\right\|^2_{L^2}+\mathrm{h.o.t.}\ ,
\end{align}
where we used the fact that $\cU$ is unitary and denoted by $\mathrm{h.o.t.}$ a
term fulfilling \eqref{resto.4} with the square of the $\fl$ norm instead of
the third power. 

To conclude the argument just remark
that $$\|\psi^\bot\|_{L^2}^2=\left\|\psi\right\|_{L^2}^2-\left\|\psi_\Lambda\right\|_{L^2}^2
\ .$$\qed

\begin{lemma}
  \label{gauge}
Let $F(\phi)$ be a Gauge
invariant Hamiltonian. Let $\phi(t)$ be a solution of the
corresponding Hamilton equations, then
\begin{equation}
  \label{gauge.eq.1.1}
\psi(t):=e^{-\im\int_0^t\|\phi_{\Lambda}(s)\|^2 ds} \phi(t)
\end{equation}
fulfills the Hamilton equations associated to
$F(\psi)+\|\psi_\Lambda\|_{L^2}^2\|\psi\|_{L^2}^2$. 
\end{lemma}
\proof Denote $f(t):= \int_0^t\|\phi_{\Lambda}(s)\|^2 ds$, and compute
\begin{align*}
\im\dot\psi=\im(-\im\dot fe^{-\im f}\phi+e^{-\im f}\dot\phi)=
\left\|\phi_\Lambda\right\|^2\psi +e^{-\im f}\nabla_\phi
H=\left\|\phi_\Lambda\right\|^2\psi +\nabla_\psi H \ . 
\end{align*}
\qed

So, we perform the Gauge transformation \eqref{gauge.eq.1.1} and this
concludes the proof of Theorem \ref{theo:BNF}.

\section{The resonant model}\label{sec:toymodeldynamics}
We devote this section to analyze certain orbits of
\begin{equation}
	\label{eq.HLambda}
	\im\dot\psi=\nabla H_{\Lambda}(\psi)\ ,
\end{equation}
where $H_\Lambda$ is  the Hamiltonian
introduced in \eqref{HLambda}. 
For this system, only the dynamics of $\psi_\Lambda=\Pi_\Lambda \psi$ is non
trivial, so we define the subspace
\[
\mathcal{V}_{\Lambda}:=\{ \psi\colon \ZZ^2\to\CC : \psi_{n}=0, \,\,\, n\notin \Lambda  \}.
\]

We analyze the dynamics of \eqref{eq.HLambda} on this invariant subspace. Reasoning
as in \cite{CKSTT}, one can easily see that, for a set $\Lambda$ with
the properties $(P1), $ $ (P2),$ $ (P3),$ $ (P4),$ $ (P5)$, 
equation  \eqref{eq.HLambda} restricted to the subspace
$\mathcal{V}_{\Lambda}$ is given by 
\begin{equation}\label{eq:spouse}
	-\mathrm{i} \dot{\psi}_n=-\psi_n |\psi_n|^2+2 \psi_{n_{\mathrm{child}_1}}\,\psi_{n_{\mathrm{child}_2}} \,\overline{\psi_{n_{\mathrm{spouse}}}} +2 \psi_{n_{\mathrm{parent}_1}}\,\psi_{n_{\mathrm{parent}_2}}\overline{\psi_{n_{\mathrm{sibling}}}},
\end{equation}
where the ``parental relations'' are those explained in Section \ref{sec:LambdaSet}.

\begin{lemma}[Intragenerational equality. See Property $VII_\Lambda$ in  \cite{CKSTT}]
	Consider the subspace $\widetilde{\mathcal{V}}_{\Lambda}\subset \mathcal{V}_{\Lambda}$ defined as
	\[
	\widetilde{\mathcal{V}}_{\Lambda}:=\left\{\psi\in \mathcal{V}_{\Lambda} : \psi_{n}=\psi_{n'}\,\,\,\forall n, n'\in \Lambda_j\,\,\text{for some}\,\,j\in \{ 1, \dots, N \} \right\}
	\]
	where all the members of a generation take the same value. Then, $\widetilde{\mathcal{V}}_{\Lambda}$ is invariant under the flow of \eqref{eq:spouse}.
\end{lemma}
To determine the restriction of \eqref{eq:spouse} to $\widetilde{\mathcal{V}_{\Lambda}}$ we set
\begin{equation*}
	b_i=\psi_n \qquad \text{for any}\qquad n\in \Lambda_i.
\end{equation*}

Then, the equation \eqref{eq:spouse} restricted on $\widetilde{\mathcal{V}}_{\Lambda}$ reads as
\begin{equation}\label{eq:toy}
	\dot{b}_i=-\mathrm{i} b_i^2 \overline{b_i}+2\mathrm{i} \overline{b_i} (b^2_{i-1}+b^2_{i+1}), \qquad i=1, \dots, N.
\end{equation}
The following result was proven in \cite{GuardiaK12}.
\begin{theorem}\label{thm:orbit}
	Fix a large $\gamma\gg 1$. Then for any large enough $N$ and $\zeta=\exp(-\gamma N)$, there exists a trajectory $b(t)$ of the system \eqref{eq:toy}, $\sigma>0$ independent of $\gamma$ and $N$ and $T_0>0$ such that
	\begin{align*}
		|b_3(0)|>1-\zeta^{\sigma},& \qquad |b_j(0)|<\zeta^{\sigma} \quad\,\,\, \mathrm{for}\,\,j\neq 3,\\
		|b_{N-1}(T_0)|>1-\zeta^{\sigma},& \qquad |b_j(T_0)|<\zeta^{\sigma} \quad  \mathrm{for}\,\,j\neq N-1.
	\end{align*}
	Moreover, there exists a constant $\mathbb{K}>0$ independent of $N$ such that $T_0$ satisfies
	\begin{equation}\label{bound:timeT0}
		0<T_0\leq  \mathbb{K}\,N\,\log(\zeta^{-1})=\mathbb{K} \gamma N^2.
	\end{equation}
\end{theorem}

Since \eqref{eq:toy} is  homogeneous  of degree $3$, we can consider the scaled solution
\begin{equation}\label{lambda}
	b^{\lambda}(t)=\lambda^{-1} b(\lambda^{-2} t),
\end{equation}
where $b(t)$ is the trajectory given by Theorem \ref{thm:orbit}. 

Then $\psi^\lambda$ defined by 
\begin{equation}\label{def:alambda}
	 \psi^{\lambda}_n(t):=\begin{cases}
		b_i^{\lambda}(t)
		\qquad n\in\Lambda_i, \quad i=1, \dots, N,\\
		0 \qquad \,\, \,\, \quad n\notin \Lambda
	\end{cases}
\end{equation}
is a solution of \eqref{eq.HLambda}.
The life-span of $\psi^{\lambda}(t)$ is 
\begin{equation}\label{def:timeT}
	T:=\lambda^{2} T_0\sim \lambda^2 \gamma N^2.
\end{equation}
By Theorem \ref{thm:orbit}, arguing as in Lemma $9.2$ in \cite{GuardiaHP16}, we have
\begin{equation}\label{bound:base}
	\sup_{t\in [0, T]} \| \psi^{\lambda}(t) \|_{\fl }\lesssim |\Lambda| \lambda^{-1}, \qquad |\Lambda|=N 2^{N-1}.
\end{equation}
Since we want the solution to be in the domain of the Birkhoff normal form given by Proposition \ref{prop:BNF}, we have to ask 
\[
\lambda^{-1}N 2^{N-1}\ll 1.
\]
In the next section, we show that after a suitable transformation,
$\psi^\lambda$ in \eqref{def:alambda} is the first order of suitable
trajectories of the Hamiltonian $\widehat{\mathcal H}$ in
\eqref{Hfinale} in the time scale $t\in [0,T]$ with $T$ as in
\eqref{def:timeT}.

\section{Approximation argument}\label{sec:approximation}

In this section we estimate the difference between the solution of the
 resonant model constructed in the previous section (see
\eqref{def:alambda}) and a true solution of the equations associated
to the Hamiltonian \eqref{def:Htilde} with the initial datum which
differs from that of the Toy model due to the Birkhoff
normalization.

Before starting the estimates it is useful to establish some
convenient relations among the parameters, in order to be able to
follow the order of magnitude.

First, the scaling parameter $\lambda$ controls the size of the $\fl$
norm of the datum. For this reason we choose
\begin{equation}\label{def:etalambda}
\eta=10\lambda^{-1}N2^{N-1}.
\end{equation}
Furthermore we will have to link the parameter $\lambda$ to the other
parameters: fix $\sigmat>$0 small then the convenient choice is a $\lambda$ such that
\begin{equation}\label{def:lambda-q}
 \frac{1}{2}q^{(1+M)(1-\sigmat)}\leq \lambda\leq q^{(1+M)(1-\sigmat)}.
\end{equation}
Then we remark that in order to achieve growth of Sobolev norms we
will have to control the error up to times of order
\eqref{def:timeT}. For future reference, we remark that these times
are such that
\begin{equation}
  \label{eta2T}
\eta^2t\simeq N^4 2^{2(N-1)},
\end{equation}
which diverge as $N\to\infty$.

We are now ready to start with the estimates. 

We write the equations as a system for the variables
$\psi_\Lambda$, $\psi_\high$ and $\psi_\low$.  We denote here by $D$ the
operator diag$(\lambda_n)$. Such a system is given by
\begin{align}
  \label{eqLambda}
\im\dot\psi_\Lambda&= D\psi_\Lambda+\Pi_\Lambda R\psi_\Lambda+\Pi_\Lambda
R(\psi_\low + \psi_\high) +\nabla H_{\Lambda}(\psi_\Lambda)+
\nabla_{\psi_\Lambda}H^{0}_{22}+\Pi_\Lambda X_{\cR_1}
\\
\label{eqR1}
\im\dot\psi_\low&= D\psi_\low+\Pi_\low
R\psi_\low+\Pi_\low R\psi_\Lambda+\Pi_\low
R\psi_{\high} +\Pi_\low X_{\cR_1}
\\
\label{eqR2}
\im\dot\psi_\high&= D\psi_\high+\nabla_{\psi_{\high}}H^{0}_{22}+
\Pi_\high R\psi_\Lambda+\Pi_\high
R\psi_{\high} +\Pi_\high X_{\cR_1}\ .
\end{align}
We make now the a priori assumption that the solution we are studying
fulfills
\begin{equation}
  \label{a.priori}
\left\|\psi(t)\right\|_{\fl} \leq\frac{\eta}{2}\ ,
\end{equation}
for all the times we will be considering. Furthermore we make the
following ordering assumption (that we will eventually verify) with
$N_1$ large enough 
\begin{equation}
  \label{ordering}
\frac{\eta}{q^{N_1}}\ll \eta^5\ll \frac{\eta^3}{q^{\alpha\delta}} \ ,
\end{equation}
which clearly holds with the choices \eqref{def:etalambda},
\eqref{def:lambda-q}.

Thus we can estimate the order
of magnitude of the higher order terms of the vector field getting the
equation 
\begin{align}
  \label{eqLambda.1}
\im\dot\psi_\Lambda&= D\psi_\Lambda+\nabla H_{\Lambda}(\psi_\Lambda)+
\nabla_{\psi_\Lambda}H^{0}_{22}+\cO\left( \frac{\eta^3}{q^{\alpha\delta}}\right)
\\
\label{eqR1.1}
\im\dot\psi_\low&= D\psi_\low+\Pi_\low
R\psi_\low+\cO\left( \frac{\eta^3}{q^{\alpha\delta}}\right)
\\
\label{eqR2.1}
\im\dot\psi_\high&= D\psi_\high+\nabla_{\psi_\high}H^{0}_{22}+\cO\left( \frac{\eta^3}{q^{\alpha\delta}}\right)\ ,
\end{align}
where the various terms $\cO$ are in terms of the $\fl$ norm. 

We start by analyzing \eqref{eqR1.1}. Denote $L:=\Pi_\low(D+R)\Pi_\low$. By
Duhamel formula we have
\begin{equation*}
 \psi_\low(t)=e^{-\im Lt}\psi_\low(0)+\int_0^te^{-\im L(t-s)}  \cO\left(
 \frac{\eta^3}{q^{\alpha\delta}}\right) ds
\end{equation*}
from which, by Lemma
\ref{stimefl1} we get
\begin{equation}
  \label{stima1R}
\left\|\psi_\low(t)\right\|_{\fl}\lesssim_{N_1} \left|t\right|^{1/N_1}\left\|\psi_\low(0)\right\|_{\fl}+|t|^{1+\frac{1}{N_1}} \cO\left(
 \frac{\eta^3}{q^{\alpha\delta}}\right)\ ,\quad \forall N_1\in\N\ .
\end{equation}

We thus get the following lemma.

\begin{lemma}
  \label{lem:stima.1}
Assume \eqref{ordering}, let $0<\nut\leq 2$ and $N_1\gg1$. Then,
there exists a constant $C>0$ such that, if 
$T$ fulfills
\begin{equation}
  \label{T}
T^{1+\frac{1}{N_1}}<\frac{q^{\alpha\delta}}{C\eta^{2-\nut}},  
\end{equation}
and
\begin{align*}
\left\|\psi_\low(0)\right\|_{\fl}&\leq \frac{\eta^3}{q^2}
  \\
  \left\|\psi(t)\right\|_{\fl}&\leq \frac{\eta}{2}\ ,\quad \forall
\left|t\right|\leq T\ ,
\end{align*}
 then one has
\begin{equation}
  \label{stima.1.1}
\left\|\psi_\low(t)\right\|_{\fl}\lesssim \eta^{1+\nut}\ ,\quad \forall
\left|t\right|\leq T\ .
\end{equation}
\end{lemma}
\begin{remark}
  \label{rem.ra.1}
  With the choices with the choices \eqref{def:etalambda},
\eqref{def:lambda-q},
one can easily verify that the time \eqref{def:timeT} in which we are
interested fulfill the estimate \eqref{T} if $N$ is large enough and
furthermore
\begin{equation}
  \label{ra.1}
(1+M)(1-\sigmat)\left(\nut+\frac{1}{N_1}\right)<\alpha\delta,
\end{equation}
which clearly can be achieved choosing $\nut$ small enough and $N_1$
large enough. 
\end{remark}

We now prove a similar result for $\psi_\high$. To this end, we use
Duhamel formula considering as unperturbed linear system the one
defined by $D$, 
\begin{equation*}
 \psi_\high(t)=e^{-\im Dt}\psi_{\high}(0)+\int_0^te^{-\im D(t-s)}\left(-\im \nabla_{\psi_{\high}}H^{0}_{22}+   \cO\left(
 \frac{\eta^3}{q^{\alpha\delta}}\right)\right) ds\ ,
\end{equation*}
and recalling \eqref{pi2}, we get
\begin{equation}
  \label{perpsi2}
\left\|\psi_{\high}(t)\right\|_{\fl}\lesssim\left\|
\psi_{\high}(0)\right\|_{\fl}+\int_0^t\left(\eta^2\left\|\psi_{\high}(s)\right\|_{\fl}
+\cO\left( \frac{\eta^3}{q^{\alpha\delta}}\right) \right)ds \ ,
\end{equation}
and, by Gronwall lemma
\begin{align}
\left\|\psi_{\high}(t)\right\|_{\fl}\leq
\left\|\psi_{\high}(0)\right\|_{\fl}e^{Ct\eta^2} +C \frac{\eta}{q^{\alpha\delta}}\left(e^{C\eta^2t}-1\right)\ ,
\end{align}
for some $C>0$.

We thus get the following lemma.

\begin{lemma}
  \label{lem:stima.2}
Assume \eqref{ordering} and fix $\nut$ as above  then
there exists a constant $C$ such that, if
$T,q,a,\eta$ are such that 
\begin{equation}
  \label{8.2}
T\leq \frac{1}{C\eta^2}\ln\left(q^{\alpha\delta}\eta^{\nut}\right)\ ,
\end{equation}
and
\begin{align*}
\left\|\psi_{\high}(0)\right\|&\leq\frac{\eta^3}{q^2}
  \\
\left\|\psi(t)\right\|_{\fl}&\leq \frac{\eta}{2}\ ,\quad \forall
\left|t\right|\leq T\ ,
\end{align*}
 then one has
\begin{equation}
  \label{stima.1.2}
\left\|\psi_{\high}(t)\right\|_{\fl}\lesssim \eta^{1+\nut}\ ,\quad \forall
\left|t\right|\leq T\ .
\end{equation}
\end{lemma}
\begin{remark}
  \label{rem.ra.2}
  With the choices with the choices \eqref{def:etalambda},
\eqref{def:lambda-q},
one can easily verify that the time \eqref{def:timeT} in which we are
interested fulfill the estimate \eqref{8.2} if $N$ is large enough and
furthermore
\begin{equation}
  \label{ra.2}
(1+M)(1-\sigmat)\nut<\alpha\delta,
\end{equation}
which in particular is implied by \eqref{ra.1}.
\end{remark}

We finally come to the equation \eqref{eqLambda.1}. First, let us define
$\wh\psi^\lambda$ defined as
\begin{equation}\label{def:alambda2}
\wh\psi^\lambda_n= \psi^\lambda_n e^{\im|n|^2 t},\qquad n\in\mathbb{Z}^2
\end{equation}
where $\psi^\lambda$ is the solution
 of the resonant model introduced in \eqref{def:alambda}. We recall that $\psi^\lambda$, and therefore  $\wh\psi^\lambda$, has norm
smaller than $\eta$. Moreover, $\wh\psi^\lambda$ fulfills the
equation
\begin{equation}
  \label{quasi.stime}
\im \frac{d}{dt} \wh\psi^\lambda=-\Delta\wh\psi^\lambda+\nabla
H_{\Lambda}(\wh\psi^\lambda) \ ,
\end{equation}
where we have denoted $-\Delta:=$diag$(\left|n\right|^2)$ and also that
\begin{equation}\label{def:psilambda0}
\wh\psi^\lambda(0)=\psi^\lambda(0).
\end{equation}
Writing
$$
\psi_\Lambda:=\wh\psi^\lambda+\psi_\Lambda^1,
$$
the equation for $\psi_\Lambda^1$ takes the form 
\begin{align*}
  \im\dot\psi_\Lambda^1= D\psi_\Lambda^1+(D+\Delta)\wh\psi^\lambda+
\left(  \nabla H_{\Lambda}(\wh\psi^\lambda+\psi^1_\Lambda)-  \nabla H_{\Lambda}(\wh\psi^\lambda)\right)+
\nabla_{\psi_\Lambda}H^{0}_{22}+\cO\left(
\frac{\eta^3}{q^{\alpha\delta}}\right)\ .
\end{align*}
Taking
into account \eqref{fuori},  using Lagrange formula to estimate the
bracket and remarking that $\nabla_{\psi_\Lambda}H^0_{2,2}$ is linear
in $\wh\psi_\Lambda$, we get 
\begin{align*}
  \im\dot\psi_\Lambda^1=&
  D\psi_\Lambda^1+\cO\left(\frac{\eta}{q^{(1+M)2\delta}}
  \right)+
\cO\left(\eta^2 \left\|\psi_\Lambda^1\right\|_{\fl}  \right)
+\cO\left({\left\|\psi_\Lambda^1\right\|_{\fl}\eta^{2+2\nut}  }\right)\\
&+\cO\left({\eta^{3+2\nut}}  \right)
+\cO\left(
\frac{\eta^3}{q^{\alpha\delta}}\right)\ .
\end{align*}
Assuming 
\begin{equation}
  \label{ordering.1}
{\eta^{3+2\nut}}\, ;\,\frac{\eta^3}{q^{\alpha\delta}}\ll
\frac{\eta}{q^{(1+M)2\delta}} 
\end{equation}
which clearly holds with the choices \eqref{def:etalambda},
\eqref{def:lambda-q}, and using again Duhamel formula, we get
\begin{align}
  \label{8.18}
\left\|\psi_{\Lambda}^1(t)\right\|_{\fl}\leq
\left\|\psi_{\Lambda}^1(0)\right\|_{\fl}e^{Ct\eta^2} +C
\frac{1}{\eta q^{(1+M)2\delta}}\left(e^{C\eta^2t}-1\right)\ ,
\end{align}
 so one has the following.
\begin{lemma}
  \label{lem:stima.l1}
Assume \eqref{ordering} and \eqref{ordering.1}, fix $\nut$ as above. Then,
there exists a constant $C$ such that, if
$T,q,a,\eta$ satisfy
\begin{equation*}
\label{8.3}
T\leq \frac{1}{C\eta^2}\ln\left(q^{(1+M)2\delta}\eta^{2+\nut}\right)\ ,
\end{equation*}
and
\begin{align*}
\left\|\psi_{\Lambda}^1(0)\right\|&\leq\frac{\eta^3}{q^2}
  \\
\left\|\psi(t)\right\|_{\fl}&\leq \frac{\eta}{2}\ ,\quad \forall
\left|t\right|\leq T\ ,
\\
\left\|\psi_\high(t)\right\|_{\fl}&\lesssim {\eta^{1+\nut}}\ ,\quad \forall
\left|t\right|\leq T\ ,
\end{align*}
 then one has
\begin{equation}
  \label{stima.1.2.1}
\left\|\psi_{\Lambda}^1(t)\right\|_{\fl}\lesssim \eta^{1+\nut}\ ,\quad \forall
\left|t\right|\leq T\ .
\end{equation}
\end{lemma}
\begin{remark}
  \label{rem.ra.3}
  With the choices with the choices \eqref{def:etalambda},
\eqref{def:lambda-q},
one can easily verify that the time \eqref{def:timeT} in which we are
interested fulfills the estimate \eqref{8.3} if $N$ is large enough and
furthermore
\begin{equation}
  \label{ra.3}
2\delta>(1+\nut)(1-\sigmat).
\end{equation}
\end{remark}

By a standard bootstrap argument one thus get the following lemma.

\begin{lemma}
  \label{lem:stima.4}
Assume \eqref{ordering} and  \eqref{ordering.1}, fix $\nut>0$, and an arbitrary $N_1$. Then, there
exists a constant $C$ with the following property. Define
\begin{equation}
  \label{etaq.1}
T_*:=\min\left\{\frac{1}{C\eta^2}\ln\left(q^{\alpha\delta}\eta^{\nut}\right)\ ;\ \frac{1}{C\eta^2}\ln
\left(\eta^{2+\nut}q^{(1+M)2\delta}\right); \left(
\frac{q^{\alpha\delta}}{C\eta^{2-\nut}}   \right)^{\frac{N_1}{N_1+1}}
\right\} ,
\end{equation}
let $\wh\psi^\lambda(t)$ be a solution of
\begin{equation}\label{quasi.stime.1}
\im \frac{d}{dt}\wh\psi^\lambda=-\Delta\wh\psi^\lambda+\nabla
H_{\Lambda}(\wh\psi^\lambda) \ ,
\end{equation}
fulfilling
\begin{equation}
  \label{stima.4}
\left\|\wh\psi^\lambda(t)\right\|_{\fl}\leq\frac{\eta}{4}\ .
  \end{equation}
Let $\psi(t)$ be the solution of the Hamilton equations of
$\widehat{\cH}$ (cf. \eqref{Hfinale}) with initial datum $\psi(0)$ fulfilling
\begin{equation}
  \label{err.dato.ini}
\left\|\psi(0)-\wh\psi^\lambda(0)\right\|_{\fl}\leq \frac{\eta^3}{q^2},
  \end{equation}
then one has
\begin{equation}
  \label{stima.1.3}
\left\|\psi(t)-\wh\psi^\lambda(t)\right\|_{\fl}\lesssim \eta^{1+\nut}\ ,\quad \forall
\left|t\right|< T_*\ .
\end{equation}
\end{lemma}

By Remarks \ref{rem.ra.1}, \ref{rem.ra.2}, \ref{rem.ra.3}, we have the
following corollary.

\begin{corollary}\label{corollary:approximation}
  Fix $\nut>0$, $\sigmat>0$ and $N_1$ according to \eqref{ra.1},
  \eqref{ra.3}, choose $\eta$, $\lambda$ and $q$ satisfying
  \eqref{def:etalambda} and \eqref{def:lambda-q}.  Let
  $\psi^\lambda(t)$ be the solution of \eqref{quasi.stime.1}
  introduced in \eqref{def:alambda2} and let $\psi(t)$ be the solution
  of the Hamilton equations of $\widehat{\cH}$ (cf. \eqref{Hfinale})
  with initial datum $\psi(0)$ satisfying
\begin{equation}
	\label{err.dato.ini:coro}
	\left\|\psi(0)-\wh\psi^\lambda(0)\right\|_{\fl}\leq \frac{\eta^3}{q^2}.
\end{equation}
Then one has
\begin{equation}
	\label{stima.1.3:coro}
	\left\|\psi(t)-\wh\psi^\lambda(t)\right\|_{\fl}\lesssim\eta^{1+\nut}\ ,\quad \forall
	\left|t\right|< T,
\end{equation}	
where $T$ is the time introduced in \eqref{def:timeT}.
\end{corollary}

\section{Proof of Theorems \ref{thm:main} and \ref{thm:main:smalllarge}}\label{sec:growthSobolev}

We  prove Theorem \ref{thm:main} and Theorem
\ref{thm:main:smalllarge} for $s\in (0,1)$. For $s>1$ the proof follows the same
lines.

We start by the common part of the construction: fix $s\in (0,1)$ and
consider the Hamiltonian $\cH$ introduced in \eqref{def:HafterLinearChange}. That is, the Hamiltonian  of the NLS equation after the unitary
transformation, but before the Birkhoff normal form and the Gauge
transformation. Consider the solution $\psi^*(t)$ of its Hamilton equations with
initial datum $\psi^\lambda(0)$ (recall \eqref{def:psilambda0}).

\begin{remark}
  \label{rem.star}
  Provided
  \begin{equation}
    \label{eta.lambda}
\eta:=C\lambda^{-1}N2^{N-1}\simeq\left\|\psi^*(0)\right\|_{\fl}\ll 1
    \end{equation}
one can apply the (inverse of the) Birkhoff normal form transformation
and of the Gauge transformation and get an initial datum
$\cT^{-1}(\psi^*(0))$ for the Hamiltonian system \eqref{Hfinale} such that
\begin{equation}
  \label{err.finale}
\left\|\cT^{-1}(\psi^*(0))-\psi^\lambda(0) \right\|_{\fl}\lesssim
\frac{\left\| \psi^\lambda(0)\right\|_{\fl}^3}{q^2}\ ,
\end{equation}
which in particular fulfills the assumption \eqref{err.dato.ini:coro} and
therefore $\psi^*(t)$ also fulfills the conclusion \eqref{stima.1.3:coro}. 
\end{remark}
\begin{lemma}
  \label{lem.norme}
  Denote
\[
S_i=\sum_{n\in\Lambda_i}|n|^{2s},\qquad i=1\ldots N.
\]
then one has
\begin{equation}
  \label{S3}
\frac{1}{2}\frac{S_3}{\lambda^2}\leq\left\|\psi^*(0)\right\|^2_{H^s}\leq
\frac{2S_3}{\lambda^2}\ , 
\end{equation}
and, provided
$$
\lambda>\left(N2^{N-1}\right)^{\frac{1+\nut}{\nut}}
$$
is large enough (see \eqref{def:lambda-q} and the estimate for $q$ in Theorem \ref{thm:LambdaSet}), one has
\begin{equation}
  \label{SN}
\left\|\psi^*(T)\right\|^2_{H^s}\geq \frac{S_{N-1}}{8\lambda^2}\ ,
  \end{equation}
and thus
\begin{equation}\label{def:growth}
	\frac{\|\psi^*(T)\|^2_{H^s}}{\|\psi^*(0)\|^2_{H^s}}\gtrsim {\frac{S_{N-1}}{S_3}}\sim 2^{(1-s)N}.
\end{equation}
\end{lemma}
\begin{proof}
The initial Sobolev norm fulfills
\begin{equation}
  \label{fin.1}
\lambda^2\|\psi^*(0)\|^2_{H^s}=|b_3^{\lambda}(0)|^2S_3+\sum_{i=1,i\neq 3}^N|b_i^{\lambda}(0)|^2S_i.
  \end{equation}
Now, by Theorem \ref{thm:orbit} and \eqref{lambda}, one has
$$
\left|\eqref{fin.1}-S_3\right|\leq \zeta^{2\sigma}\sum_{i=1}^NS_i=
S_3\zeta^{2\sigma}\sum_{i=1}^N\frac{S_i}{S_3}\ ,
$$
then, using the definition of $\zeta$ in Theorem \ref{thm:orbit} and \eqref{4.3} in Theorem \ref{thm:LambdaSet}, we obtain that, for $N$ large enough,
\begin{equation}\label{def:initialnorm}
	\frac{1}{2}\lambda^{-2}S_3\leq \|\psi^*(0)\|^2_{H^s}\leq 2\lambda^{-2}S_3.
\end{equation}
To estimate the final Sobolev norm, we first get a lower estimate of
the single Fourier coefficients of $\psi^*(T)$:
\begin{align*}
\left|\psi_n^*(T)\right|&\geq\left|\psi_n^\lambda(T)\right|- \left\|
\psi^*(T)-\cG^{-1}(\cT^{-1}(\psi^*(T)))\right\|_{\fl}-\left\|\cG^{-1}(\cT^{-1}(\psi^*(T)))-\psi^\lambda(T)
\right\|_{\fl}
\\
&\geq \left|\psi_n^\lambda(T)\right|-C{\eta^{1+\nut}}\ .
\end{align*}
Then, for $n\in\Lambda_{N-1}$, by \eqref{def:etalambda} and taking $N$ large enough, one has that 
$$
\frac{1}{2\lambda}-{C\eta^{1+\nut}}\geq\frac{1}{4\lambda}
$$
which, taking into account \eqref{def:q}, gives the thesis.
\end{proof}

\begin{proof}[End of the proof of Theorem \ref{thm:main}]
By choosing $N\sim \log\KK/(1-s)$, \eqref{def:growth}  implies
\[
	\frac{\|\psi^*(T)\|^2_{H^s}}{\|\psi^*(0)\|^2_{H^s}} \gtrsim 2^{(1-s)N}\geq \KK.
\]
Then, it only remains to undo the linear change of coordinates provided by Theorem \ref{thm:linear}, which is unitary with respect to the $H^s$ norms, to obtain a solution of the original NLS equation \eqref{def:NLSwithPotential} with the prescribed growth.
\end{proof}

\begin{proof}[End of the proof of Theorem \ref{thm:main:smalllarge}]
Assume $s\in (0,1)$. By taking $\cK=\cM/\mu$, proceeding as in the proof of Theorem \ref{thm:main} above and taking $N$ large enough, one can obtain  that 
\[
\frac{\|\psi^*(T)\|^2_{H^s}}{\|\psi^*(0)\|^2_{H^s}} \gtrsim \frac{\cM}{\mu}.
\]
Now, it only remains to show that 
\begin{equation}\label{def:initalSobolev}
\|\psi^*(0)\|^2_{H^s}\leq\mu,
\end{equation}
since this would automatically imply $\|\psi^*(T)\|^2_{H^s}\geq \cM$.

By Lemma \ref{lem.norme} and Theorem \ref{thm:LambdaSet}, the initial Sobolev norm satisfies
\[
\|\psi^*(0)\|^2_{H^s}\sim \lambda^{-2}S_3\sim \lambda^{-2}2^N q^{(1+M)2s}.
\]
Now, by  \eqref{def:lambda-q}, one has that 
\[
\|\psi^*(0)\|^2_{H^s}\sim 2^N q^{-(1+M)2(1-\sigmat-s)},
\]
which is small if one chooses $\sigmat\in(0,1-s)$. Now, to make it become smaller than $\mu$ it is enough to take the parameter $A$ in Theorem \ref{thm:LambdaSet} large enough to adjust its size.

This completes the proof of the estimates of the initial (and final) Sobolev norm.
 
\end{proof}

\appendix

\section{A few elements of Pseudodifferential calculus}\label{pseudo}

Let $\delta\geq0$ be a parameter, we recall that a function $a\in
C^\infty(\T^2\times\R^2)$ is said to be a symbol of class
$\cS^m_{\delta}$ if $\forall \alpha\in \N^2$ $\forall \beta\in \N^2$,
there exists a constant $C_{\alpha,\beta}$ s.t.
\begin{equation}
  \label{pseudosymbol}
\left|\partial^\alpha_\xi\partial^\beta_x a(x,\xi)\right|\leq
C_{\alpha,\beta}\langle\xi\rangle^{m-|\alpha|\delta}\ .
\end{equation}
This is the class of symbols which in \cite{Taylor} is denoted by
$\cS^m_{\delta,0}$. The main point is that to a symbol one associates
an operator on $L^2(\T^2)$ which is defined as follows. Consider the
Fourier coefficients in the variable $x\in\T^2$ of $a$, namely
$$
\hat a_k(\xi):=\frac{1}{(2\pi)^{2}}\int_{\T^2}a(x,\xi)e^{-\im k\cdot x}d x\ ,
$$
then we define the Weyl quantization $Op^W(a)$ of $a$ by
\begin{equation}
  \label{eq.quantizzo}
(Op^W(a)u)(x):=\sum_{k\in\Z^2}\left(\sum_{j\in\Z^2}\hat
  a_{k-j}\left(\frac{k+j}{2}\right) \hat{u}_j \right) e^{\im k\cdot x}\ .
\end{equation}

An operator $A$ which is the quantization of a symbol of class
$\cS^m_\delta$ is said to be a pseudodifferential operator of class
$\cS^m_\delta$. The class of pseudodifferential operators admitting a
symbol of class $\cS^m_\delta$ will be simply denoted by $\OPS^m$.

Then one defines $\OPS^{-\infty}:=\cap_{m\in\R}\OPS^m$. We remark that
a symbol which is compactly supported as a function of $\xi$ has a
Weyl quantization which is in $\OPS^{-\infty}$.

For this paper the main property of Pseudodifferential operators is
given by Calderon Vaillencourt theorem that we now recall in a form
suitable for our applications. 

\begin{theorem}[\cite{Taylor}]
  \label{calderon}
  If $A\in\OPS^m $ then, for any $s\in\R$, one has
  \begin{equation}
    \label{calderon.1}
A\in \cB(H^{s+m},H^s)\ .
    \end{equation}
\end{theorem}

As a corollary, one has that a pseudodifferential operator of negative
order $m = -N$ is smoothing of order $N$.

We will also use the following result:
\begin{lemma}\label{ops_fl1}
	Let $m >0$, if $A \in \OPS^{-m}$, then $A \in \cB(\fl, \fl^{m}) \cap \cB(\fl^{-m}, \fl)$.
\end{lemma}

\begin{proof}
	One easily verifies that, if $A = \text{Op}(a) \in \OPS^{-m}$, then for any $N \in \N$ there exists a positive constant $C = C_N$ such that the Fourier coefficients
	$\hat{a}_k(\xi) = (4 \pi^2)^{-1} \int_{\T^2} a(x, \xi) e^{-\im k \cdot x}\, d x$ of $a$ satisfy
	\begin{equation}\label{decays}
		|\hat{a}_k(\xi)| \leq C \langle \xi \rangle^{-m} \langle k \rangle^{-N} \quad \forall k \in \Z^2\,.
	\end{equation}
	Let $u \in \fl$, then using the definition of Weyl quantization \eqref{eq.quantizzo} and the decay in \eqref{decays} one has
	$$
	\begin{aligned}
	\left\| A u \right\|_{\fl^{m}} &= \Big\| \sum_{j, k \in \Z^2}  \hat{a}_{j - k} \big(\frac{j + k}{2}\big) \hat{u}_k e^{\im j \cdot x} \Big\|_{\fl} \\
	& = \sum_{j \in \Z^2} \big| \sum_{k \in \Z^2} \hat{a}_{j - k} \big(\frac{j + k}{2}\big) \hat{u}_k \big| \langle j \rangle^{m} \\
	& \leq C \sum_{j, k \in \Z^2} \langle j - k \rangle^{-N} \big \langle \frac{j + k }{2} \big \rangle^{-m} | \hat u _k| \langle j \rangle^{m} \,.
	\end{aligned}
	$$
	Then, it is sufficient to observe that
	$$
	\langle j \rangle^{m} = \big \langle \frac{j - k}{2} + \frac{j + k}{2} \big \rangle ^{m} \lesssim \langle j -k \rangle^{m} \big \langle \frac{j+ k}{2} \big \rangle^{m}
 	$$
 	to obtain that
 	$$
 	\| A u \|_{\fl^m} \lesssim \sum_{j, k \in \Z^2} \langle j - k \rangle^{m - N} |\hat u_k| \lesssim \|u\|_{\fl}\,,
 	$$
 	provided we have chosen $N > m + 2$. This proves that $A \in \cB(\fl, \fl^{m})$. The proof that $A \in \cB(\fl^{-m}, \fl)$ is done analogously.
\end{proof}
For any $\mathbf{m} \in \Z^2_{CP}$,  we also introduce symbols of class $\cS_{\delta, \mathbf{m}}^{m}$, namely functions $b \in C^\infty(\T^2 \times \R^2)$ of the form
$$
b(x, \xi) = \sum_{k \in \Z} \hat{b}_{k \mathbf{m}} (\xi ) e^{\im k \mathbf{m} \cdot x}
$$
such that for any $\alpha_1$, $\alpha_2 \in \N^2$ there exists a constant $C_{\alpha_1, \alpha_2}>0$ such that
\begin{equation}
	|\partial_{\xi}^{\alpha_1} \partial_{x}^{\alpha_2} b(x, \xi)| \leq C_{\alpha_1, \alpha_2} \left \langle \frac{\xi \cdot \mathbf{m}}{|\mathbf{m}|} \right \rangle^{m - \delta |\alpha_1|} \quad \forall\,(x, \xi) \in \T^2 \times \R^2\,.
\end{equation}

\begin{definition}\label{def:ops.1d}
	If $B = Op^W(b)$ with $b$ a symbol of class $\cS_{\delta, \mathbf{m}}^m$ for some $\mathbf{m} \in \Z^2_{CP}$, we will refer to $B$ as a pseudo-differential operator in dimension $1$, and write $B \in \OPS^{m}_{1d}$ .
\end{definition}

A symbol in $\cS_{\delta, \mathbf{m}}^m$ can be actually identified as a function in $C^\infty(\T_\Gamma, \R)$ with $\T_\Gamma := \R/ \Gamma$ and $\Gamma = \operatorname{span}_\Z\{\bm\}$, and for any $\beta \in \cB_{\bm}$ its Weyl quantization leaves invariant the $L^2(\T^2)$-closure of $\textrm{span}\{ e^{\im	n \cdot x}\ |\ n = n_\bm(k, \beta)\,,\ k \in \Z\}$, namely the subspace of functions with Fourier support only on the affine line parallel to $\bm$ and passing through $\beta$. In particular, the theory of \cite{BLM22} applies and for any $\beta \in \cB_{\mathbf{m}}$ the class $\cS_{\delta, \bm}^\delta$ coincides with the one of symbols satisfying Definition 2.2 of \cite{BLM22}, where $g = g_{\bm, \beta}$ is the 1D metric on the torus whose dual is the restriction of the Euclidean metric on $\Z^2$ to $M_{\bm} = \operatorname{span}_\Z \{\bm\}$, and the Floquet parameter $\kappa$ is given by $\left \lbrace \frac{\beta \cdot \bm}{|\bm|^2} \right \rbrace$, according to \eqref{kappa}.
\section{The resonant parabolas}\label{stupid}

We recall that, for $\bm\in \Z^2_{CP}$ and having fixed $\delta<1$ a d
$\mu\ll1$, the set of sites resonant with
$\bm$ was defined in \cite{BLM22} (see Sect. 3.1) as 
 \begin{equation}
  \label{resonant}
\widetilde{\para}_{\bm}:=\left\{ n\in\Z^2\ : \ |n\cdot \bm|\leq |n|^{\delta}\left|\bm\right|\ \right\}\ .
 \end{equation}
 we also define
 \begin{equation}
   \label{tildesm}
\widetilde{\cS_\bm}:=\left\{\beta\in\cB_\bm\ :\ \left|\bm\right|\leq
\left|n\right|^\mu\right\}\ .
   \end{equation}
 As a first step we give a more explicit expression of this set which
is suitable for what follows.

\begin{proposition}
  \label{rep-res}
For any $\bm \in\Z^2_{CP}$  one has
  \begin{equation}
    \label{inclu}
\widetilde{\para}_{\bm}\subset{\para}_{\bm}\ .
    \end{equation}
\end{proposition}

One also has the following inclusion.

\begin{proposition}
  \label{sm.lemma}
  Provided $\beta$ is large enough one has
  $$
\left(\widetilde{\para}_\bm\cap \widetilde{\cS_\bm}        \right)\subset \cS_\bm\cap\para_\bm\ .
  $$
\end{proposition}

We prove Proposition  \ref{sm.lemma} in Section \ref{sec:proofB1}. The proof of Proposition \ref{sm.lemma} follows the same lines.

\subsection{Proof of Propositions \ref{rep-res}}\label{sec:proofB1}
The proof of this proposition consists of a few lemmas that we are now
going to state and prove. In them, we take $\bm\in\Z^2_{CP}$ and when we write that some set defined in terms of $n$
is included or includes some set defined in terms of $k$ we mean that
the image of the set of the $k$'s through the map \eqref{kappa} has
the required property.

\begin{lemma}
  \label{prime}
 Define the set
  $$
  \para_1:=\left\{ n\in\Z^2\ :\ \left|n\cdot \bm|\leq 2 |n|^\delta
  \left|\bm \right|\right|\right\}.
  $$
  Then, for $(k,\beta)\in \para_1$ one has
  \begin{equation}
    \label{4}
\frac{|k+\kappa_{\beta}||\bm|}{|\beta|} \leq
\frac{1}{|\beta| ^{1-\delta}}z_*
  \end{equation}
  where $z_*$ is the solution of the equation
  \begin{equation}
    \label{4.44}
z_*=2(1+z_*^2)^{\delta/2}\ .
    \end{equation}
\end{lemma}
\proof Denote $x:= |k+\kappa_{\beta}||\bm|$ and $y:=|\beta|
$. First we rewrite the condition defining $\para_1$ as
$$
x|\bm|=\leq 2(x^2+y^2)^{\delta/2}=
2y^\delta\left(1+\frac{x^2}{y^2} \right)^{\delta/2} 
$$
which gives
\begin{equation}
  \label{4.33}
z:=\frac{x}{y}\leq \frac{2}{y^{1-\delta}}\left(1+\frac{x^2}{y^2}
\right)^{\delta/2} <2\left(1+\frac{x^2}{y^2}
\right)^{\delta/2}=\left(1+z^2 \right)^{\delta/2} \ .
  \end{equation}
Solving the inequality given by the first and the last terms one gets
$\frac{x}{y}\leq z_*$ with $z_*$ defined in \eqref{4.44}. This gives
$$
\frac{2}{y^{1-\delta}}\left(1+\frac{x^2}{y^2}
\right)^{\delta/2} <
(1+z_*^2)^{\delta/2}={z_*}\ .
$$
Reinserting in \eqref{4.33}, this gives the thesis. \qed

The next corollary says that, in $\para_1$, $\left|n\right|$ is essentially equal to
$\left|\beta\right|$. 
\begin{corollary}
  \label{moduli}In $\para_1$ one has
  \begin{equation}
    \label{4.88}
\left|\frac{|n|}{|\beta|}-1\right|\leq
\frac{z_*^2}{|\beta|^{2(1-\delta)} }=:r\ .
    \end{equation}
\end{corollary}
\proof Just write $$|n|=\sqrt{x^2+y^2}=y\sqrt{1+\frac{x^2}{y^2}}\leq
y\left(1+\frac{x^2}{y^2} \right) \ ,
$$
and use \eqref{4}. \qed

\begin{proof}[End of the proof of Proposition \ref{rep-res}]
Since $\widetilde{\para}_\bm\subset \para_1$, in this set \eqref{4.88} holds, so
we can rewrite the inequality defining $\widetilde{\para}_\bm$ in the form
\begin{equation}
  \label{9}
x\leq y^\delta(1+r)^\delta\ ,
\end{equation}
where $r$ is the error estimated in \eqref{4.88}. If $|r|\leq 1$
\eqref{9} implies (after resubstituting the
definition of $x$ and $y$)
$$
\left|k+\kappa_{\beta}\right|\left|\bm\right|\leq 2
|\beta|^\delta\ ,
$$
which is the inequality defining $\para_\bm$. Now, $|r|\leq 1$ is true
provided $\beta$ is large enough.
\end{proof}


\subsection{Comparison with the resonant zones of \cite{BL25}}\label{zone}

We are now ready to compare the resonant zones of \cite{BL25} with the
sets we defined in Section \ref{part.sub} (see \eqref{sm}).

First we recall the definition of the resonant set
$\cZ^{(1)}_{M_{\bm}}$ of \cite{BL25}. We start by a preliminary
definition which depends on a large parameter $\tR$.

\begin{definition}
	\label{res}
	We say that a point $n\in \Z^2$ is resonant with
	$\tk\in\Z^d\setminus\{0\} $ if {$|n| \geq \tR$} and
	\begin{equation}
	\label{reso.1}
	|n\cdot \tk| \leq |n |^\delta |\tk| \quad \text{and}\quad |\tk| \leq|n |^\mu\,.
	\end{equation}
\end{definition}
Then we have the following definition

\begin{definition}\label{Z.res}
	Given $\tk \in \Z$, we define for $\sigma \in \{0, 1\}$
	\begin{equation}
	\cZ_\tk^\sigma := \left\{ n \in \Z^2 \  n + \sigma \tk\bm\ \text{ is resonant with }\bm\tk \right\}
	\end{equation}
	and
	\begin{equation}
	\cZ^{(1)}_{M_\bm} := \bigcup_{\tk \in \Z} \left(\cZ^0_\tk \cup \cZ^1_\tk\right)\,.
	\end{equation}
\end{definition}

\begin{proposition}
  \label{5.7}
  Provided $\tR$ is large enough one has
  $$
\cZ^{(1)}_{M_\bm}\subset \cS_\bm\cap\para_\bm\cap B_{\tR/2}^c\ .
  $$
\end{proposition}
\proof We take $\tk\in\Z $ and analyze separately $\cZ^0_\tk$ and
$\cZ^1_\tk$. We start by $\cZ^0_\tk$. The inequalities which define it
are
\begin{align}
  \label{1.def}
\left|n\cdot \bm\right|&\leq \left|\bm\right|\left|
n\right|^\delta\ ,
\\
\label{2.def}
\left|\bm\right|\left|\tk\right|&\leq \left|
n\right|^\mu\ \Longrightarrow\ \left|\bm\right|\leq \left|
n\right|^\mu \ ,
\\
\label{3.def}
\left| n\right|&\geq \tR
\end{align}
which coincide with the inequalities defining
$\widetilde{\para}_\bm\cap\widetilde{\cS}_\bm$, so, it follows from
Proposition \ref{sm.lemma} that
$$
\cZ^0_{M_{\bm}}\subset \cS_\bm\cap\para_\bm\cap B_{\tR/2}^c\ .
$$
We come to $\cZ^1_{M_{\bm}}$. The inequalities that define it are 
\begin{align}
  \label{4.def}
\left|(n+\tk\bm)\cdot \bm\right|&\leq \left|\bm\right|\left|
n+\tk\bm\right|^\delta\ ,
\\
\label{5.def}
\left|\bm\right|\left|\tk\right|&\leq \left|
n+\tk\bm\right|^\mu \ ,
\\
\label{6.def}
\left| n+\tk\bm\right|&\geq \tR\ .
\end{align}
First we prove that \eqref{5.def} implies
\begin{equation}
  \label{7.def}
|\tk|\left|\bm\right|\leq \frac{3}{2}\left|n\right|\ .
\end{equation}
Indeed, denoting $x:=|\tk|\left|\bm\right|$ we have
$$
\eqref{5.def}\ \Longrightarrow\ x\leq\left|n\right|^\mu+x^\mu\ \Longrightarrow\ x-x^\mu\leq\left|n\right|^\mu
\ \Longrightarrow\ x\leq x_*
$$
where $x_*$ is the solution of the equation in which the symbol $\leq$
is replaced by $=$. It is easy to verify that provided
$\left|n\right|$ is large enough then $x_*\leq 3\left|n\right|/2$
and thus \eqref{7.def} follows.

We come to \eqref{4.def}. By Proposition \ref{rep-res} one gets (by
replacing $n$ with $n\tk\bm$ and enlarging the threshold for
$\left|k+\tk\right|$)
$$
\left\{n\ :\ \left|(n+\tk\bm  )\cdot\bm\right|\leq \left|\bm\right|
\left|n+\tk\bm\right|^\delta \right\}\subset \left\{
\left|k+\tk\right|\left|\bm \right|\leq
\frac{3}{2}\left|\beta\right|^\delta \right\} \ ,
$$
which together with \eqref{7.def} implies $|k|\left|\bm\right|\leq
2\left|\beta\right|^\delta$ and this concludes the proof. \qed

\section{A block diagonalization Lemma}\label{block.diagonalizzo}

First we prove the following lemma
\begin{lemma}
  \label{smoo}
  Let {$\Gamma$ a one dimensional sub-lattice of $\Z^2$, $s_1, s_2 \geq 0$, and let $R:\ell^{-(s_1+1)}(\Gamma)\to\ell^{s_2}(\Gamma)$} be bounded, then one has
  \begin{equation}
    \label{smoo.1}
\sum_{i,j}\langle i\rangle^{2s_2}\langle
j\rangle^{2s_1}\left|R_{i,j}\right|^2 \leq
C\left\|R\right\|_{\cB(\ell^{-(s_1+{1})}{(\Gamma)},\ell^{s_2}{(\Gamma)})}^2 \ .
    \end{equation}
\end{lemma}
\proof For this proof we denote
$\left\|R\right\|:=\left\|R\right\|_{\cB(\ell^{-(s_1+1)}{(\Gamma)},\ell^{s_2}{(\Gamma)})}$. The
vector $e_j $ with components  $\langle
j\rangle^{s_1+1}\delta_{i,j}$ has norm 1 in $\ell^{-(s_1+1)}{(\Gamma)}$,
therefore one has
$\left\|Re_j\right\|_{\ell^{s_2}{(\Gamma)}}\leq\left\|R\right\|$. On the other
side one has
$$
\left\|Re_j\right\|^2_{\ell^{s_2}}=\sum_{i}\langle
i\rangle^{2s_2}|R_{i,j}|^2\langle j\rangle^{2s_1+2}
$$
and therefore
\begin{align*}
\sum_{i,j}\langle i\rangle^{2s_2}\langle
j\rangle^{2s_1}\left|R_{i,j}\right|^2
=\sum_{j}\frac{\langle
  j\rangle^{2s_1+2}}{\langle j\rangle^{2}}\sum_{i}\langle
i\rangle^{2s_2} |R_{i,j}|^2
\\
\leq
\left(\sum_{j}\frac{1}{\langle j\rangle^{2}}\right)\sup_{j }\sum_{i}\langle
i\rangle^{2s_2}|R_{i,j}|^2\langle j\rangle^{2s_1+2}\leq C\left\|
R\right\|^2\ .
\end{align*}
\qed

\begin{corollary}\label{cor.smo}
{Let $s \geq 0$ and $N, K > 1$. Let furthermore} $R:\ell^{-(s+{1}+N)}{(\Gamma)}\to\ell^{s}{(\Gamma)}$ be bounded. Assume that
$R_{ij}=0$ if $|j|\leq K$, then one has
  \begin{equation}
    \label{smoo.2}
    \left\|R\right\|_{\HS }\leq \frac{C}{K^N}
\left\|R\right\|_{\cB(\ell^{-(s+{1}+N)}{(\Gamma)},\ell^{s}{(\Gamma)})} \ ,
  \end{equation}
  with $C=C(s, N)$ {and 
  $$
  \|R\|_{HS^s} ^2 := \sum_{i, j} \langle i \rangle^{2s} |R_{ij}|^2 \langle j \rangle^{2s} <\infty\,.
  $$
  }
\end{corollary}
\proof Just remark that
\begin{align*}
K^{2N} \sum_{ij} \langle i\rangle^{2s}\left|R_{ij}\right|^2 \langle j\rangle^{2s}
\leq \sum_{ij} \langle i\rangle^{2s}\left|R_{ij}\right|^2 \langle
j\rangle^{2(s+N)} \lesssim
\left\|R\right\|_{\cB(\ell^{-(s+{1}+N)}{(\Gamma)},\ell^{s}{(\Gamma)})}\ .
\end{align*}
\qed

\begin{lemma}
  \label{algebra}
The space $\HS $ is an algebra.
\end{lemma}
\proof Just remark that given $R,S\in \HS $ one has
\begin{align*}
\left\| RS\right\|_{\HS }^2=&\sum_{i,j}\langle
i\rangle^{2s}|\sum_{l}R_{il}S_{lj}|^2\langle j\rangle^{2s}
\\ 
\leq&
\sum_{i,j}\langle
i\rangle^{2s}|\sum_{l}|R_{il}|^2\sum_{l'}|S_{l'j}|^2\langle
j\rangle^{2s}
\\
\leq&
\sum_{i,j}\langle
i\rangle^{2s}|\sum_{l}|R_{il}|^2\langle l\rangle^{2s}\sum_{l'}\langle
l' \rangle^{2s}|S_{l'j}|^2\langle
j\rangle^{2s}
=\left\|R\right\|^2_{\HS }\left\|S\right\|^2_{\HS }\ .
\end{align*}
\qed


Let 
$\left\{\cC_n\right\}_{n\geq 0}$ be a partition of  {$\Gamma$}  with the
property that there exists $C>0$ such that
\begin{align}
  \sup\left\{|j|\in \cC_n\right\}<C\inf\left\{ |j|\in\cC_{n} \right\}\ ,\quad \forall
  n\geq 0\ .
\end{align}
Denote by $e_j\in  {\R^{\Gamma}}$ the vector with components
$(e_j)_k=\delta_{jk}$ and 
$$
\Pi_n:\mathrm{Proj} \ \mathrm{span}\left\{e_j\ :\ j\in\cC_n\right\} .
$$

Let $\Lambda=\mathrm{diag}(\lambda_j)$ with $\lambda_j\in\C$.

\begin{lemma}
  \label{block.4}
  Assume $\exists C>0$ s.t
  \begin{equation}
    \label{block.7}
\inf\left\{\left|\lambda_i-\lambda_j\right|\ :\ i\in\cC_n\ \text{and}\ j\in\cC_{n'}\ ,\ n\not=n'\right\}\geq C>0.
  \end{equation}
Then  there exist two  smooth maps
  \begin{align}
    \label{diag.6}
    \HS \ni R\mapsto D=D(R)\in \HS 
    \\
    \label{diag.1}
\HS \ni R\mapsto B=B(R)\in \HS 
  \end{align}
  from a neighborhood of the origin in $\HS $ to $\HS $ with the property
  that $B(0)=0$, $D(0)=0$
  \begin{equation}
    \label{diag.4}
e^{B}(\Lambda+R)e^{-B}=\Lambda+D ,
  \end{equation}
  with $D$ such that $\Pi_{n_1}D\Pi_{n_2}=0$ for all
  $n_1\not=n_2$. Furthermore, if $\lambda_j\in \im\R$ and $R$ is self-adjoint, then the same is
  true for $D$ while $B$ is anti-self-adjoint.
\end{lemma}
\proof Actually we look for $B$ in a smaller space. We define the
subspace of $\HS $ formed by off diagonal operators, namely operators
$B$ such that $\Pi_n B\Pi_n=0$ for all $n\geq 0$. We also ask them to fulfill
the further property that $\left[B;\Lambda\right]\in\HS$. We call such
a space $\HS_\Lambda$ and we endow it by the norm
$$
\left\|B\right\|_{\HS_\Lambda}:=\left\|B\right\|_{\HS}+
\left\|\left[B;\Lambda\right]\right\|_{\HS} \ .
$$
Define
the off diagonal projector
$$
\Pi_{OD}:\HS \ni R\mapsto R-\sum_{n\geq 0}\Pi_n R\Pi_n\in  \HS \ ,
$$
and consider the map
\begin{equation}
  \label{impl}
F(B,R):=\Pi_{OD}\left[ e^{B}\left(\Lambda+R \right)e^{-B}\right],
\end{equation}
where the exponential is defined by power series.
We consider $F$ as a map
$$
F:\HS_\Lambda \times \HS \to \Pi_{OD}\HS \ .
$$
By the algebra property it is clear that the map
$$
(B,R)\mapsto \Pi_{OD} e^{B}R e^{-B}
$$ is smooth. Consider now the map 
\begin{equation}
  \label{ad}
\HS_\Lambda\ni B\mapsto \Pi_{OD} e^{B}\Lambda e^{-B}\in\HS\ ,
\end{equation}
Denoting by $ad_B$ the operator $C\mapsto ad_BC:=\left[B;C\right]$,
one has
\begin{align*}
\Pi_{OD} e^{B}\Lambda e^{-B}=\Pi_{OD} \left(e^{B}\Lambda
e^{-B}-\Lambda\right)=\Pi_{OD} \sum_{j\geq 1}\frac{ad^j_B\Lambda}{j!}
\\
=
\Pi_{OD} \left(\left[B,\Lambda\right]+\sum_{j\geq 1} \frac{ad^j_B}{(j+1)!} \left[B,\Lambda\right]\right)\ ,
\end{align*}
so that also the map \eqref{ad} is smooth. 

We want to apply the implicit function theorem to $F(B,R)=0$ in order to find
$B$ as a function of $R$. To this end remark that
$$
d_BF(0,0)h=[h;\Lambda]\ .
$$
Thus, given $Y\in \Pi_{OD}\HS$, we have to construct and estimate the
solution $h$ of $[h;\Lambda]=Y$. Since
$[h;\Lambda]_{i,j}=h_{ij}(\lambda_i-\lambda_j)$, We define
$$
h_{i,j}:=\frac{Y_{ij}}{\lambda_i-\lambda_j} \ ,\ \text{if}\quad
\left(i\in\cC_n\ \& \ j\in\cC_{n'}\ :\ n\not=n'\right) 
$$
and zero otherwise.

Concerning the norm we have that since $i$ and $j$ belong to different
clusters, one has that the denominator is bounded from below by $C$ and
therefore one gets
$$
\left\| h\right\|_{\HS }\leq\frac{1}{C}\left\| Y\right\|_{\HS }\ .
$$
Concerning the norm of $[h;\Lambda]$, this is trivial since such a
quantity is equal to $Y$.

It follows that the implicit function theorem allows to solve in an
neighborhood of the origin the equation $F(B,R)=0$. Then the operator
$D$ is simply defined by
$$
D:=e^{B}\left(\Lambda+R \right)e^{-B} -\Lambda -\Pi_{OD}\left[
  e^{B}\left(\Lambda+R \right)e^{-B}\right]\ .
$$
The symmetry properties are immediately obtained by looking at the
definition of the various objects. \qed

\bibliographystyle{alpha}
\bibliography{references}

\end{document}